\documentclass[11pt]{article}
\usepackage{amsfonts}

\usepackage{graphics}
\usepackage{indentfirst}
\usepackage{cite}
\usepackage{latexsym}
\usepackage{amsmath,amsthm}
\usepackage{amssymb}
\usepackage[dvips]{epsfig}
\usepackage{amscd}
\usepackage{mathrsfs}

\usepackage[a4paper,
  left=2.0cm,
  right=2.0cm,
  top=2.4cm,
  bottom=2.6cm,
  footskip=0.9cm
]{geometry}

\usepackage{color}

\newtheorem{theorem}{Theorem}[section]
\newtheorem{remark}{Remark}[section]

\newtheorem{definition}{Definition}[section]
\newtheorem{lemma}[theorem]{Lemma}

\newtheorem{proposition}[theorem]{Proposition}

\newcommand{\n}{\rho}

\newcommand{\lm}{\lambda}

\renewcommand{\div}{ {\rm div }  }

\newcommand{\na}{\nabla }

\newcommand{\pa}{\partial}

\newcommand{\bt}{\begin{theorem}}
\newcommand{\bl}{\begin{lemma}}
\newcommand{\el}{\end{lemma}}
\newcommand{\et}{\end{theorem}}

\newcommand{\curl}{{\rm curl} }

\newcommand{\la}{\label}

\newcommand{\bn}{\begin{eqnarray}}
\newcommand{\en}{\end{eqnarray}}
\newcommand{\bnn}{\begin{eqnarray*}}
\newcommand{\enn}{\end{eqnarray*}}

\newcommand{\bnnn}{\begin{eqnarray*}}
\newcommand{\ennn}{\end{eqnarray*}}
\newcommand{\ben}{\begin{enumerate}}
\newcommand{\een}{\end{enumerate}}

\newcommand{\ba}{\begin{aligned}}
\newcommand{\ea}{\end{aligned}}
\newcommand{\be}{\begin{equation}}
\newcommand{\ee}{\end{equation}}

\def\p{\partial}
\def\norm[#1]#2{\|#2\|_{#1}}

\def\lam{\lambda}

\def\o{\omega}

\def\rr{\mathbb{R}^2}

\makeatletter      
\@addtoreset{equation}{section}
\makeatother       

\title{Large-Time Behavior and Incompressible Limit of Global Strong Solutions to the Two-Dimensional Full Compressible Navier-Stokes Equations with Large Bulk Viscosity and Far-Field Vacuum}

\date{}

\author{Qinghao L{\small EI}$^{a,b}$, Xin S{\small{ONG}}$^{c}$ \thanks{Email addresses: leiqinghao22@mails.ucas.ac.cn (Q. H. Lei), songxin2357@email.ncu.edu.cn (X. Song)} \\
{\normalsize a. School of Mathematical Sciences,}\\
{\normalsize University of Chinese Academy of Sciences, Beijing 100049, P. R. China;} \\
{\normalsize b. Institute of Applied Mathematics,} \\
{\normalsize Academy of Mathematics and Systems Science,} \\
{\normalsize Chinese Academy of Sciences, Beijing 100190, P. R. China;} \\
{\normalsize c. School of Mathematics and Computer Sciences,}\\
{\normalsize  Nanchang University, Nanchang 330031, P. R. China.}
}

\begin{document}
\maketitle

\begin{abstract}
We consider the Cauchy problem for the two-dimensional full compressible Navier-Stokes equations with vacuum far-field density.
For arbitrarily large initial data, we establish the global existence, uniqueness, and large-time behavior of strong solutions, provided that the bulk viscosity coefficient is sufficiently large.
With the shear viscosity and the initial data fixed, we prove that, as the bulk viscosity tends to infinity, the corresponding solutions converge along a subsequence to a global solution of the inhomogeneous incompressible Navier-Stokes-Fourier equations.
If the initial velocity is divergence-free, the whole family converges to the unique global strong solution.
Finally, we establish the exponential convergence of the limiting solutions to their equilibrium states. 
\end{abstract}

\section{Introduction and main results}
The motion of a compressible, viscous, and heat-conductive polytropic fluid in $\mathbb{R}^2$ is governed by the following full compressible Navier-Stokes system:
\be\ba\la{fns}
\begin{cases}
\rho_t + \div(\rho u) = 0, \\
\n(u_t+u \cdot \na u) = \mu \Delta u + (\mu+\lm) \na \div u - \na P, \\
c_v\n(\theta_t + u \cdot \na \theta) - \kappa \Delta \theta = 2\mu |D(u)|^2 + \lambda(\div u)^2 - P \div u.
\end{cases}
\ea\ee
where $t \ge 0$ is time, $x \in \rr$ is the spatial coordinate,
$\n$, $u=(u^1,u^2)$, $P$, and $\theta$ represent the fluid density, velocity, pressure, and absolute temperature, respectively.
Here
\be\la{}\ba
P = R \rho \theta, \quad D(u) = \frac{1}{2} \left[ \na u + (\na u)^{T} \right].
\ea\ee
The shear viscosity coefficient $\mu$, bulk viscosity coefficient $\lam$, and the heat-conductivity coefficient satisfy the physical restrictions:
\be\la{i2}
\mu>0,\quad \mu+\lam\geq 0,\quad \kappa>0.
\ee
For later use, we define
\be\la{nu}
\nu \triangleq 2\mu + \lam,
\ee
which, together with (\ref{i2}), implies that
\be\la{numu}\nu\geq\mu.
\ee
Without loss of generality, we assume that $c_v=\kappa=1$.
The system is supplemented with the initial data
\be\la{cztj}
\n(x,0)=\n_0(x),\quad u(x,0)= u_0(x), \quad \theta(x,0) = \theta_0(x),\quad x\in \rr.
\ee
and the far-field condition
\be\la{v4:far}\ba
\n(x,t) \to 0 \ \text{ as } |x| \to \infty, \  t>0,
\ea\ee

The well-posedness of the full compressible Navier--Stokes equations has been widely studied.
The one-dimensional problem has been extensively studied; see~\cite{H4,KS,S1,S2} and the references therein.
For the multi-dimensional problem, Nash~\cite{N} and Serrin~\cite{S} proved local existence and uniqueness of classical solutions when the initial density has a positive lower bound.
In the presence of vacuum, Cho and Kim~\cite{ChoKim2006} established the local existence of strong solutions under compatibility conditions on the initial momentum and thermal energy equations.
Matsumura and Nishida~\cite{MatsumuraNishida1980} first proved the global existence and uniqueness of classical solutions in $\mathbb{R}^3$ for small $H^3$ perturbations of a constant state with positive density and temperature.
Hoff~\cite{Hoff1997} obtained global weak solutions with discontinuous initial data in two and three dimensions.
For large initial data, Feireisl~\cite{Feireisl2004} established the existence of global variational solutions for a broad class of pressure laws, and Bresch and Desjardins~\cite{BreschDesjardins2007} proved the stability of weak solutions when the density-dependent shear and bulk viscosities satisfy a structural relation.
Allowing both vacuum and large oscillations, Huang and Li~\cite{HuangLi2018} proved the global existence of classical solutions in $\mathbb{R}^3$ for smooth initial data with small initial energy and positive far-field density and temperature.
Corresponding results in bounded and exterior domains were subsequently obtained by Li, L\"u, and Wang~\cite{LLW} and Li, Li, and L\"u~\cite{LiLiLu2025}, respectively.
Under other smallness assumptions, Wen and Zhu~\cite{WenZhu2017} constructed global strong solutions for sufficiently small initial mass; Li~\cite{Li2020} proved global well-posedness under a scaling-invariant smallness condition with $2\mu>\lambda$, and Wen~\cite{Wen2025} later established global well-posedness under a different scaling-invariant condition without requiring $2\mu>\lambda$.
In three-dimensional bounded domains with Dirichlet boundary conditions, Shen, Xu, and Zhang~\cite{ShenXuZhang2025} considered density-dependent viscosity and obtained global strong solutions with initial vacuum for sufficiently small initial energy.
In two dimensions, Shang~\cite{ShangZY} proved the global existence of strong solutions with vacuum on the unit square when the initial mass is sufficiently small, and for the same problem Li and Shang~\cite{LS} established global existence and exponential decay when the shear viscosity $\mu$ is sufficiently large.
For the two-dimensional Cauchy problem with vacuum at infinity, Wang~\cite{WX} obtained local existence, uniqueness, and a blow-up criterion for strong solutions, and Fan, Song, and Wang~\cite{FSW} recently proved global existence and uniqueness of strong solutions for sufficiently small initial energy.

For the two-dimensional isentropic equations on $\mathbb{R}^2$, Danchin and Mucha~\cite{DM3} proved global existence of strong solutions in critical Besov spaces when the bulk viscosity $\nu$ is sufficiently large and $\n_0$ lies close to a positive constant.
Chen and Zhai~\cite{CZ} later extended this result from the critical $L^2$ case to the critical $L^p$ case.
On $\mathbb{T}^2$, Danchin and Mucha~\cite{DM4} verified the incompressible limit on any finite time interval assuming that the initial density is bounded away from zero.
For bounded initial density that may vanish, the same authors~\cite{DM} constructed global weak solutions when $\nu$ is sufficiently large and $\nu^{1/2}\|\div u_0\|_{L^2}$ is suitably bounded, and proved convergence as $\nu\to\infty$ to the inhomogeneous incompressible Navier--Stokes equations for divergence-free initial velocities.
Danchin and Wang~\cite{DW} subsequently showed that these global solutions decay exponentially.
For the Cauchy problem with non-vacuum density at infinity, Liao and Zodji~\cite{LZ2} imposed conditions on $\nu$ and $\nu^{1/2}\|\div u_0\|_{L^2}$ analogous to those in~\cite{DM} to prove global well-posedness for solutions with striated density, along with the incompressible limit when the initial velocity is divergence-free.
On the periodic domain, Liu and Zhang~\cite{LiuZhang} derived an explicit convergence rate for this limit.
Lei and Xiong~\cite{LeXi1,LeXi2,LeXi3} obtained the global existence, large-time behavior, and incompressible limit of weak, strong, and classical solutions for arbitrarily large initial data when $\nu$ is sufficiently large.
They treated the torus, general bounded simply connected domains, and the whole space with either vacuum or non-vacuum density at infinity; in particular, for weak solutions they proved the incompressible limit without requiring $\div u_0=0$.
For related work on the half-plane, we refer to Wang, Wu, and Zhong~\cite{WWZ} and Lei and Liang~\cite{LL}.

For the two-dimensional full compressible Navier--Stokes equations, Lei and Song~\cite{LSbulk} established the global existence, large-time behavior, and incompressible limit of strong solutions for arbitrarily large initial data, provided that the bulk viscosity coefficient is sufficiently large.
The results in~\cite{LSbulk} cover the periodic domain, general bounded simply connected domains, and the whole space with non-vacuum density.
In the present paper, we investigate the Cauchy problem with vacuum at infinity.

Before stating the main results, we first explain the notations
and conventions used throughout this paper.

We define
\be\ba\nonumber
\na^\bot \triangleq (-\p_2,\p_1),\quad
\langle x\rangle \triangleq (1+|x|^2)^{1/2},\quad
\int f dx \triangleq \int_{\rr} f dx,
\ea\ee
and
\be\ba\nonumber
 M & \triangleq \int\rho_0\,dx,\quad
 \bar u \triangleq \frac1M\int\rho_0u_0\,dx,\quad
 X_c(t) \triangleq \frac1M\int x\rho_0\,dx+t\bar u,\\
 E_0 & \triangleq \int\rho_0\left(\theta_0+\frac12|u_0-\bar u|^2\right)dx,
 \quad \theta_\infty \triangleq \frac{E_0}{M},\\
 m(t) & \triangleq \frac{1}{M} \int \rho \theta dx, \quad
 K(t) \triangleq \frac{1}{2} \int \rho |u - \bar u|^2 dx.
\ea\ee

For a positive integer $s$ and $1\leq r\leq \infty$, we denote the standard Lebesgue and Sobolev spaces as follows:
\be\ba\nonumber
\begin{cases}
L^r =L^r(\rr),\quad W^{s,r} =W^{s,r}(\rr),\quad H^s =W^{s,2}, \\
D^{s,r}=D^{s,r}(\rr )=\{v\in L^1_\mathrm{loc}(\rr )| \nabla^s v\in L^r(\rr )\}, \quad D^1=D^{1,2}.
\end{cases}
\ea\ee
The material derivative is defined by
\be\ba\nonumber
\frac{D}{Dt}f=\dot{f} \triangleq f_t + u\cdot\na f.
\ea\ee
We define the effective viscous flux $G$ and the vorticity $\o$ as
\be\ba\la{gw}
G \triangleq (2\mu + \lam)\div u - P, \quad \o \triangleq \na^\bot \cdot u = \pa_1 u^2 - \pa_2 u^1.
\ea\ee

We now give the definition of strong solutions to (\ref{fns}).
\begin{definition}
If all derivatives involved in \eqref{fns} for $(\n,u,\theta)$ are regular distributions, and equations \eqref{fns} hold almost everywhere in 
$\rr \times(0,T)$, then $(\n,u,\theta)$ is called a strong solution.
\end{definition}

Our first result concerns the global existence and large-time
behavior of strong solutions.
\begin{theorem}\la{th:global}
Assume that for some $a_0>1$ and $q>2$,
\begin{equation}\la{v4:data}
\begin{cases}
\n_0 \ge 0, \quad \bar{x}^{a_0} \n_0 \in L^1 \cap H^1 \cap W^{1,q}, \ge 0, \\
u_0 \in D^1, \quad \theta_0 \ge 0, \quad \sqrt{\n_0} u_0, \sqrt{\n_0} \theta_0 \in L^2, \quad 0<E_0<\infty,
\end{cases}
\end{equation}
with
\be\nonumber\ba
{\bar{x}}\triangleq (e+|x|^2)^{\frac{1}{2}} \log ^{1+\eta_0} (e+|x|^2),
\quad \eta_0 > 0.
\ea\ee
Then there exists a positive constant $\nu_1$ depending only on
$a_0$, $\eta_0$, $q$, $\mu$, $E_0$, $M$, $\| \n_0 \|_{L^\infty}$, $\| \na u_0 \|_{L^2}$, $\| \sqrt{\n_0} u_0 \|_{L^2}$, and $\| \sqrt{\n_0} \theta_0 \|_{L^2}$
such that if $\nu \ge \nu_1$, the problem \eqref{fns}--\eqref{v4:far} admits a unique global strong solution $(\n,u,\theta)$ in $\rr \times (0,\infty)$ satisfying, for any $0<T<\infty$,
\begin{equation}\la{v4:spaces}
\begin{cases}
 \rho\in C([0,T];L^1\cap H^1\cap W^{1,q}),\quad
 \bar x^{a_0}\rho\in L^\infty(0,T;L^1\cap H^1\cap W^{1,q}),\\
 \rho_t\in L^\infty(0,T;L^2)\cap L^{(q+1)/q}(0,T;L^q),\\
 \sqrt\rho u,\ \nabla u,\ \sqrt\rho\theta\in L^\infty(0,T;L^2),
 \quad \nabla^2u,\ \sqrt\rho u_t,\ \nabla\theta\in L^2(0,T;L^2),\\
 \nabla^2u\in L^{(q+1)/q}(0,T;L^q),\quad
 \sqrt t\,\nabla^2 u\in L^\infty(0,T;L^2)\cap L^2(0,T;L^q),\\
 \sqrt{t} \sqrt{\rho} \,u_t,\ \sqrt t\,\nabla\theta,\ t\nabla^2\theta,\
 t\sqrt\rho\,\theta_t\in L^\infty(0,T;L^2),\\
 \sqrt t\,\nabla u_t,\ \sqrt t\,\nabla^2\theta,\
 \sqrt{t} \sqrt{\rho} \,\theta_t,\ t\nabla\theta_t,\ t\nabla^3\theta\in L^2(0,T;L^2).
\end{cases}
\end{equation}
Moreover, for each $t>0$, the velocity and temperature have the
spatial limits
\begin{equation}\label{main:far-velocity}
 u_{\text{far}}(t)\triangleq\lim_{|x|\to\infty}u(t,x)
 =\bar u+\frac1M\int
 \big(\nabla\Delta^{-1}\rho(t)\cdot\nabla\big)u(t)\,dx
\end{equation}
and
\begin{equation}\label{main:far-theta}
 \theta_{\text{far}}(t)\triangleq\lim_{|x|\to\infty}\theta(t,x)
 =m(t)+\frac1M\int
 \nabla\Delta^{-1}\rho(t)\cdot\nabla\theta(t)\,dx.
\end{equation}
Furthermore, $u(t)-u_{\text{far}}(t)$ and $\theta(t)-\theta_{\text{far}}(t)$
belong to $L^4\cap C_0(\mathbb R^2)$.

In addition, for any $1\leq p\leq\infty$, $1<\sigma<\min\{a_0,2\}$
and $t\geq1$, we have
\begin{equation}\label{main:rho-decay-1}
 \|\rho(t)\|_{L^p}\leq C\left(1+ \nu^{-1}t \right)^{-1+1/p},
\end{equation}
and
\begin{equation}\label{main:rho-decay-2}
 \int\rho(t,x)\langle x-X_c(t)\rangle^\sigma dx
 \leq C_\sigma\left(1+\nu^{-1}t\right)^{\sigma/2}.
\end{equation}
Let $\widetilde u=u-\bar u-(R\theta_\infty/\nu)\nabla\Delta^{-1}\rho$.
Then, for any $2\leq j<\infty$ and $t\geq1$,
\begin{equation}\label{main:uniform-decay-1}
 \|u(t)-\bar u\|_{L^\infty}
 +\left(1+\nu^{-1}t\right)^{\frac12-\frac1j}
      \|\nabla u(t)\|_{L^j}
 \leq Ce^{-ct}+\frac{C}{\sqrt{\nu(\nu+t)}},
\end{equation}
and
\begin{equation}\label{main:uniform-decay-2}
 \|\theta(t)-\theta_\infty\|_{L^\infty}
 +\left(1+\nu^{-1}t\right)^{\frac12-\frac1j}
      \|\nabla\theta(t)\|_{L^j}
 \leq Ce^{-ct}+\frac{C}{\nu(\nu+t)}.
\end{equation}
Moreover,
\begin{equation}\label{main:uniform-decay-3}
 |u_{\text{far}}(t)-\bar u|+\|\widetilde u(t)\|_{L^\infty}+\|\nabla \widetilde u(t)\|_{L^2}
 \leq Ce^{-ct}+\frac{C}{\sqrt{\nu}(\nu+t)^{3/2}},
\end{equation}
and
\begin{equation}\label{main:uniform-decay-4}
 \left|\theta_{\text{far}}(t)-\theta_\infty-\frac{6\mu-1}{M}K(t)\right|
 \leq Ce^{-ct}+\frac{C}{\nu(\nu+t)^2}.
\end{equation}
\end{theorem}

\begin{remark}\label{rem:algebraic}
For any fixed $\nu\geq\nu_1$, it follows immediately
from \eqref{main:rho-decay-1}--\eqref{main:uniform-decay-2} and the
conservation of mass that, for $1\leq p\leq\infty$, $2\leq j<\infty$
and $t\geq1$,
\begin{equation}\label{main:density-1}
 \|\rho(t)\|_{L^p}\leq Ct^{-1+1/p},\quad
 \|\sqrt{\rho(t)}(u(t)-\bar u)\|_{L^2}\leq Ct^{-1/2}.
\end{equation}
We also have
\begin{equation}\label{main:density-2}
 \|u(t)-\bar u\|_{L^\infty}\leq Ct^{-1/2},\quad
 \|\theta(t)-\theta_\infty\|_{L^\infty}\leq Ct^{-1}.
\end{equation}
Moreover,
\begin{equation}\label{main:density-3}
 \|\nabla u(t)\|_{L^j}\leq Ct^{-1+1/j},\quad
 \|\nabla\theta(t)\|_{L^j}\leq Ct^{-3/2+1/j}.
\end{equation}
Here $C$ may depend on $\nu$, $p$ and $j$, but is independent of $t$.
\end{remark}

We next investigate the incompressible limit of the global strong
solutions obtained in Theorem~\ref{th:global}. The corresponding
inhomogeneous incompressible Navier--Stokes--Fourier equations read
\begin{equation}\label{main:slow}
\begin{cases}
 \rho_t+\div(\rho u)=0,\\
 (\rho u)_t+\div(\rho u\otimes u)-\mu\Delta u+\nabla\pi=0,\\
 (\rho\theta)_t+\div(\rho u\theta)-\Delta\theta=2\mu|D(u)|^2,\\
 \div u=0.
\end{cases}
\end{equation}

The following result establishes the incompressible limit.

\begin{theorem}\label{th:incompressible}
Assume that the initial data satisfy the assumptions of
Theorem~\ref{th:global}. For each $\nu\geq\nu_1$, let
$(\rho^\nu,u^\nu,\theta^\nu)$ denote the global strong solution
obtained in Theorem~\ref{th:global} with the same initial data
$(\rho_0,u_0,\theta_0)$. Then, as $\nu\to\infty$, the family
$(\rho^\nu,u^\nu,\theta^\nu)$ admits a subsequence converging
to a global solution $(\rho,u,\theta)$ of \eqref{main:slow}
in $\mathbb R^2\times(0,\infty)$ with vacuum at infinity.
The pressure $\pi$ is determined up to a function of time.
The limit $(\rho,u,\theta)$ satisfies, for any $0<T<\infty$ and $1 \le p <\infty$,
\begin{equation}\label{v4:limit-reg}
\begin{cases}
 \rho\in L^\infty(0,\infty;L^\infty) \cap C([0,\infty);L^p),\quad
 \rho\theta\in L^\infty(0,T;L^1),\\
\sqrt\rho u\in L^\infty(0,T;L^2),\quad
u,\ t\theta\in L^2(0,T;H^1_{\rm loc}),\\
 \nabla u,\ \sqrt{t} \sqrt{\rho} \dot u,\ \sqrt t\nabla\pi,\
 \sqrt t\nabla^2u,\ t\nabla\dot u
 \in L^2(\mathbb R^2\times(0,T)),\\
 \sqrt t\nabla u,\ t\sqrt\rho\dot u,\ t\nabla\pi,\
 t\nabla^2u\in L^\infty(0,T;L^2),\\
 t\sqrt\rho\theta,\ t^{3/2}\nabla\theta,\
 t^2\sqrt\rho\dot\theta,\ t^2\nabla^2\theta
 \in L^\infty(0,T;L^2),\\
 t\nabla\theta,\ t^{3/2}\sqrt\rho\dot\theta,\
 t^{3/2}\nabla^2\theta,\ t^2\nabla\dot\theta
 \in L^2(\mathbb R^2\times(0,T)).
\end{cases}
\end{equation}
Furthermore, for any $0<\tau<T<\infty$, it holds that
\begin{equation}\label{v4:limit-div}
\begin{cases}
 \div u^\nu=O(\nu^{-1/2})
 \quad\text{in }L^2(\mathbb R^2\times(0,T))
 \cap L^\infty(\tau,T;L^2),\\
 \div u^\nu=O(\nu^{-1})
 \quad\text{in }L^2(\mathbb R^2\times(\tau,T)).
\end{cases}
\end{equation}
If, in addition, the initial velocity satisfies
\begin{equation}\label{v4:limit-solenoidal}
 \div u_0=0,
\end{equation}
then, as $\nu\to\infty$, the whole family
$(\rho^\nu,u^\nu,\theta^\nu)$ converges to the unique global
solution $(\rho,u,\theta)$ of \eqref{main:slow} with initial data
$(\rho_0,u_0,\theta_0)$ and vacuum at infinity.
The limit $(\rho,u,\theta)$ satisfies \eqref{v4:limit-reg} and for any $0<T<\infty$
and $2\leq p<\infty$,
\begin{equation}\label{v4:limit-reg-strong}
\begin{cases}
 \rho\in C([0,T];L^1\cap H^1\cap W^{1,q}),\quad
 \bar x^{a_0}\rho\in L^\infty(0,T;L^1\cap H^1\cap W^{1,q}),\\
 \rho_t\in L^\infty(0,T;L^2)
 \cap L^{\frac{q+1}{q}}(0,T;L^q),\\
 \nabla u\in L^\infty(0,T;L^2),\quad
 \sqrt\rho\dot u,\ \nabla^2u,\ \nabla\pi,\
 \sqrt t\nabla\dot u\in L^2(\mathbb R^2\times(0,T)),\\
 \sqrt t\nabla\pi,\ \sqrt t\nabla^2u,\ \sqrt{t} \sqrt{\rho} \dot u
 \in L^\infty(0,T;L^2)\cap L^2(0,T;L^p),\\
 \sqrt\rho\theta\in L^\infty(0,T;L^2),\quad
 \sqrt t\nabla\theta\in L^\infty(0,T;L^2)\cap L^2(0,T;H^1),\\
 t\nabla^2\theta,\ t\sqrt\rho\theta_t
 \in L^\infty(0,T;L^2),\\
 \nabla\theta,\ \sqrt{t} \sqrt{\rho} \theta_t,\ t\nabla\theta_t,\
 t\nabla^3\theta\in L^2(\mathbb R^2\times(0,T)).
\end{cases}
\end{equation}
\end{theorem}

Finally, we investigate the large-time behavior of the limiting
solution.

\begin{theorem}\label{expa:incompressible}
Let $(\rho,u,\theta)$ be any limit obtained in
Theorem~\ref{th:incompressible}. Then there exist positive constants
$C$ and $c$ depending only on the initial data and the fixed physical
parameters such that, for any $t\geq1$,
\begin{equation}\label{tr:limit}
 \|u(t)-\bar u\|_{L^\infty}+\|\nabla u(t)\|_{L^2}
 +\|\theta(t)-\theta_\infty\|_{L^\infty}
 +\|\nabla\theta(t)\|_{L^2}\leq Ce^{-ct},
\end{equation}
and
\begin{equation}\label{inc:theta-dot}
 \|\sqrt{\rho(t)}\,\dot\theta(t)\|_{L^2}\leq Ce^{-ct}.
\end{equation}
Here $\dot\theta(t)$ is determined by the temperature equation
as an element of $L^2(\rho(t)\,dx)$. Moreover,
\begin{equation}\label{expa:inc-rate}
\begin{aligned}
 &\|\sqrt{\rho(t)}(u(t)-\bar u)\|_{L^2}^2
 +\|\nabla u(t)\|_{L^2}^2
 +\|\sqrt{\rho(t)}(\theta(t)-\theta_\infty)\|_{L^2}^2\\
 &\quad+\int_t^\infty\left(\|\nabla u\|_{L^2}^2
 +\|\sqrt\rho\dot u\|_{L^2}^2
 +\|\nabla\theta\|_{L^2}^2
 +\|\sqrt\rho\dot\theta\|_{L^2}^2\right)ds
 \leq Ce^{-ct}.
\end{aligned}
\end{equation}
Furthermore, there exists a nonnegative function
$\rho_\infty\in L^1\cap L^\infty$ with $\int\rho_\infty\,dx=M$
such that, for any $1\leq p\leq\infty$ and $t\geq1$,
\begin{equation}\label{expa:inc-mass}
 \|\rho(t,\cdot+t\bar u)-\rho_\infty\|_{L^p}
 \leq Ce^{-ct}.
\end{equation}
The constants $C$ and $c$ are independent of $p$ and of the
subsequence in Theorem~\ref{th:incompressible}.
\end{theorem}

\begin{remark}\label{rem:normalization}
In our analysis, for simplicity we assume that $c_v=\kappa=1$.
Indeed, setting $\alpha=c_v/\kappa$ and
\begin{equation*}
 \widehat\rho=\alpha\rho,\quad
 \widehat u=u,\quad
 \widehat\theta=c_v\theta,\quad
 \widehat\mu=\alpha\mu,\quad
 \widehat\lambda=\alpha\lambda,\quad
 \widehat R=R/c_v,
\end{equation*}
we see that
$(\widehat\rho,\widehat u,\widehat\theta)$ satisfies
\eqref{fns} with coefficients
$(\widehat\mu,\widehat\lambda,\widehat R)$ and
$\widehat c_v=\widehat\kappa=1$.
Moreover, since $\widehat\nu=\alpha\nu$ and $\alpha$ is
independent of $\nu$, this change of variables preserves
the uniform estimates in $\nu$.
\end{remark}

\begin{remark}\la{lrk1}
If the initial data $(\n_0,u_0,\theta_0)$ further satisfy higher regularity, then the strong solution obtained in Theorem \ref{th:global} becomes a classical solution for positive time.
The detailed proofs follow from arguments analogous to those in \cite{HuangLi2018,LiLiLu2025,LLW}.
\end{remark}

\begin{remark}\la{lrk2}
It is worth noting that in Theorem \ref{th:global}, with the shear viscosity coefficient, the heat conductivity coefficient, and the initial data fixed, we only require the bulk viscosity coefficient to be sufficiently large.
In particular, no smallness conditions are imposed on the initial data, and the initial density is allowed to vanish.
\end{remark}

\section{Preliminaries}
In this section, we recall some known facts and elementary inequalities that will be used frequently later.

We begin with the local existence of strong solutions, which can be established by arguments similar to those in \cite{LZ,WX,LXZthermal}.

\begin{lemma}\label{lct}
Assume that the initial data $(\rho_0,u_0,\theta_0)$ satisfy
\eqref{v4:data} and
\begin{equation*}
 \nabla u_0\in H^1,\quad \nabla\theta_0\in L^2,
\end{equation*}
together with the compatibility condition
\begin{equation}\label{lctcomp}
 -\mu\Delta u_0-(\mu+\lambda)\nabla\div u_0
 +R\nabla(\rho_0\theta_0)=\sqrt{\rho_0}\,g
\end{equation}
for some $g\in L^2$. Then there exists a positive time $T_0$
such that the problem \eqref{fns}--\eqref{v4:far} admits a unique
strong solution $(\rho,u,\theta)$ on $\mathbb R^2\times[0,T_0]$.
\end{lemma}

To estimate $\| \na u\|_{L^{\infty}}$ and $\| \na \n\|_{L^{q}}$, we require the following Beale-Kato-Majda type inequality; its proof can be found in \cite{K,BKM}.
\begin{lemma}\la{bkm}
Let $2<q<\infty$ and $\na u \in L^2(\rr) \cap D^{1,q}(\rr)$.
There exists a positive constant $C$ depending only on $q$ such that
\be\ba\la{bkm1}
\|\na u\|_{L^\infty} \le C \left( \|\div u \|_{L^\infty}
+ \|\curl u\|_{L^\infty} \right) \log \left(e+ \|\na^2 u\|_{L^q} \right)+ C\|\na u\|_{L^2}+C.
\ea\ee
\end{lemma}

For any $r>0$, we denote by $f_{B_r}$ the average of $f$ over $B_r$, that is,
\begin{equation*}
 f_{B_r}=\frac{1}{|B_r|}\int_{B_r}f\,dx.
\end{equation*}

\begin{lemma}\label{pre:weighted-Sobolev}
For any $f\in D^{1,2}$ and $2\leq p<\infty$, we have
\begin{equation}\label{pre:ball-mean}
 \left(\int\langle x\rangle^{-4}|f-f_{B_1}|^p\,dx\right)^{1/p}
 \leq C\sqrt p\,\|\nabla f\|_{L^2},
\end{equation}
where $C$ is an absolute constant.
\end{lemma}

\begin{proof}
We first claim that, for any $r>0$ and $2\leq p<\infty$,
\begin{equation*}
 \|f-f_{B_r}\|_{L^p(B_r)}
 \leq C\sqrt p\,r^{2/p}\|\nabla f\|_{L^2(B_r)},
\end{equation*}
where $C$ is independent of $p$ and $r$.

Indeed, by scaling and a density argument, it suffices to consider
$r=1$ and $f\in C^1(\overline{B_1})$.
For any $x\in B_1$, we have
\begin{equation*}
\begin{aligned}
 |f(x)-f_{B_1}|
 &\leq\frac{1}{\pi}\int_{B_1}|f(x)-f(y)|\,dy\\
 &\leq\frac{2}{\pi}\int_0^1\int_{B_1}|\nabla f(x+t(y-x))|\,dy\,dt\\
 &\leq\frac{2}{\pi}\int_{B_1}|\nabla f(z)|\int_{|x-z|/2}^1 t^{-2}\,dt\,dz
  \leq C\int_{B_1}\frac{|\nabla f(z)|}{|x-z|}\,dz.
\end{aligned}
\end{equation*}
With $q=2p/(p+2)$, we have $1+\frac1p=\frac1q+\frac12$ and
\begin{equation*}
 \big\||x|^{-1}\big\|_{L^q(B_2)}
 =\left(\frac{2\pi\,2^{2-q}}{2-q}\right)^{1/q}
 \leq C\sqrt p.
\end{equation*}
By Young's inequality,
\begin{equation*}
 \|f-f_{B_1}\|_{L^p(B_1)}
 \leq C\big\||x|^{-1}\big\|_{L^q(B_2)}\|\nabla f\|_{L^2(B_1)}
 \leq C\sqrt p\,\|\nabla f\|_{L^2(B_1)},
\end{equation*}
establishing the claim.

For $r\geq 1$, applying this bound with $2p$ in place of $p$ yields
\begin{equation*}
 |f_{B_r}-f_{B_1}|
 \leq\frac{1}{|B_1|}\int_{B_1}|f-f_{B_r}|\,dx
 \leq C\|f-f_{B_r}\|_{L^{2p}(B_r)}
 \leq C\sqrt p\,r^{1/p}\|\nabla f\|_{L^2},
\end{equation*}
and hence
\begin{equation*}
\begin{aligned}
 \|f-f_{B_1}\|_{L^p(B_r)}
 &\leq\|f-f_{B_r}\|_{L^p(B_r)}+|B_r|^{1/p}|f_{B_r}-f_{B_1}|\\
 &\leq C\sqrt p\left(r^{2/p}+r^{3/p}\right)\|\nabla f\|_{L^2}
  \leq C\sqrt p\,r^{3/p}\|\nabla f\|_{L^2}.
\end{aligned}
\end{equation*}
Noting that
\begin{equation*}
 \langle x\rangle^{-4}
 =4\int_{\langle x\rangle}^{\infty}r^{-5}\,dr,
\end{equation*}
we deduce from Fubini's theorem that
\begin{equation*}
\begin{aligned}
 \int\langle x\rangle^{-4}|f-f_{B_1}|^p\,dx
 &=4\int_1^\infty r^{-5}
 \int_{\{\langle x\rangle<r\}}|f-f_{B_1}|^p\,dx\,dr\\
 &\leq4\int_1^\infty r^{-5}
 \|f-f_{B_1}\|_{L^p(B_r)}^p\,dr\\
 &\leq4\left(C\sqrt p\,\|\nabla f\|_{L^2}\right)^p
 \int_1^\infty r^{-2}\,dr,
\end{aligned}
\end{equation*}
which gives \eqref{pre:ball-mean} and completes the proof.
\end{proof}

\begin{lemma}\label{pre:mass}
Let $h\geq0$ satisfy, for some $\eta>0$,
\begin{equation*}
 \int h\,dx\leq C_0, \quad
 A_h=\mathrm e+\int\left(h^2+\langle x\rangle^\eta h\right)dx
 <\infty.
\end{equation*}
Then, for any $f\in D^{1,2}$ and $2\leq s<\infty$, we have
\begin{equation}\label{pre:weighted-local}
 \left(\int h|f-f_{B_1}|^s\,dx\right)^{1/s}
 \leq C\sqrt{s+\log A_h}\,\|\nabla f\|_{L^2},
\end{equation}
where $C$ depends only on $C_0$ and $\eta$.

Moreover, assume that, for some $\sigma>0$,
\begin{equation*}
 0\leq\rho\leq B,\quad
 \int\rho\,dx=M>0,\quad
 V=\int\rho\langle x\rangle^\sigma dx<\infty.
\end{equation*}
Denote
\begin{equation*}
 d\beta=\frac{\rho}{M}\,dx, \quad
 \langle f\rangle_\rho=\int f\,d\beta.
\end{equation*}
Then
\begin{equation}\label{mass-abstract}
 \left(\int h|f-\langle f\rangle_\rho|^s\,dx\right)^{1/s}
 \leq C\sqrt{s+\log(A_h+V)}\,\|\nabla f\|_{L^2},
\end{equation}
where $C$ depends also on $B$, $M$ and $\sigma$.
In particular,
\begin{equation*}
 \|f-\langle f\rangle_\rho\|_{L^s(d\beta)}
 \leq C\sqrt{s+\log(\mathrm e+V)}\,\|\nabla f\|_{L^2},
\end{equation*}
where $C$ depends only on $B$, $M$ and $\sigma$.
If $\beta(\{f=0\})\geq1/2$, then
\begin{equation*}
 \|f\|_{L^s(d\beta)}
 \leq C\sqrt{s+\log(\mathrm e+V)}\,\|\nabla f\|_{L^2}.
\end{equation*}
\end{lemma}

\begin{proof}
Taking $r=2+4/\eta$ and noting that $\eta(r-2)=4$, we have
\begin{equation*}
 h=(h^2)^{1/r}
 \left(\langle x\rangle^\eta h\right)^{1-2/r}
 \langle x\rangle^{-4/r}.
\end{equation*}
Thus, for any $p\geq s$, it follows from H\"older's inequality
and \eqref{pre:ball-mean} that
\begin{equation*}
\begin{aligned}
 \int h|f-f_{B_1}|^p\,dx
 &\leq\left(\int h^2\,dx\right)^{1/r}
 \left(\int\langle x\rangle^\eta h\,dx\right)^{1-2/r}
\left(\int\langle x\rangle^{-4}
 |f-f_{B_1}|^{pr}\,dx\right)^{1/r}\\
 &\leq A_h^{1-1/r}
 \left(C\sqrt{pr}\,\|\nabla f\|_{L^2}\right)^p.
\end{aligned}
\end{equation*}
Applying H\"older's inequality again and using
$\int h\,dx\leq C_0$, we obtain
\begin{equation*}
\begin{aligned}
 \left(\int h|f-f_{B_1}|^s\,dx\right)^{1/s}
 &\leq\left(\int h\,dx\right)^{1/s-1/p}
 \left(\int h|f-f_{B_1}|^p\,dx\right)^{1/p}\\
 &\leq CA_h^{1/p}\sqrt p\,\|\nabla f\|_{L^2}.
\end{aligned}
\end{equation*}
Choosing $p=s+\log A_h$, we have
\begin{equation*}
 A_h^{1/p}
 =\exp\left(\frac{\log A_h}{s+\log A_h}\right)
 \leq\mathrm e,
\end{equation*}
which yields \eqref{pre:weighted-local}.

Next, taking $h=\rho/M$ and $\eta=\sigma$, we have
\begin{equation*}
 A_{\rho/M}
 =\mathrm e+\frac{1}{M^2}\int\rho^2\,dx+\frac{V}{M}
 \leq\mathrm e+\frac{B+V}{M}.
\end{equation*}
It follows from \eqref{pre:weighted-local} with $s=2$ that
\begin{equation*}
\begin{aligned}
 |\langle f\rangle_\rho-f_{B_1}|
\leq\int|f-f_{B_1}|\,d\beta
\leq\left(\int|f-f_{B_1}|^2\,d\beta\right)^{1/2}
\leq C\sqrt{\log(\mathrm e+V)}\,\|\nabla f\|_{L^2}.
\end{aligned}
\end{equation*}
This, together with \eqref{pre:weighted-local}, gives
\begin{equation*}
\begin{aligned}
\left(\int h|f-\langle f\rangle_\rho|^s\,dx\right)^{1/s}
 &\leq\left(\int h|f-f_{B_1}|^s\,dx\right)^{1/s}
 +\left(\int h\,dx\right)^{1/s}
 |f_{B_1}-\langle f\rangle_\rho|\\
 &\leq C\left(\sqrt{s+\log A_h}
 +\sqrt{\log(\mathrm e+V)}\right)\|\nabla f\|_{L^2}\\
 &\leq C\sqrt{s+\log(A_h+V)}\,\|\nabla f\|_{L^2}.
\end{aligned}
\end{equation*}
Hence, \eqref{mass-abstract} follows.
Taking $h=\rho/M$ and $\eta=\sigma$ in \eqref{mass-abstract},
we obtain
\begin{equation*}
 \|f-\langle f\rangle_\rho\|_{L^s(d\beta)}
 \leq C\sqrt{s+\log(\mathrm e+V)}\,\|\nabla f\|_{L^2}.
\end{equation*}

Finally, if $\beta(\{f=0\})\geq1/2$, then
\begin{equation*}
 \frac12|\langle f\rangle_\rho|^s
 \leq\int_{\{f=0\}}|f-\langle f\rangle_\rho|^s\,d\beta
 \leq\|f-\langle f\rangle_\rho\|_{L^s(d\beta)}^s.
\end{equation*}
Consequently,
\begin{equation*}
\begin{aligned}
 \|f\|_{L^s(d\beta)}
 &\leq\|f-\langle f\rangle_\rho\|_{L^s(d\beta)}
 +|\langle f\rangle_\rho|\\
 &\leq(1+2^{1/s})
 \|f-\langle f\rangle_\rho\|_{L^s(d\beta)}
\leq C\sqrt{s+\log(\mathrm e+V)}\,\|\nabla f\|_{L^2}.
\end{aligned}
\end{equation*}
The proof is completed.
\end{proof}

\begin{lemma}\label{v4:lim-weighted}
Let $\rho$ satisfy the assumptions of Lemma~\ref{pre:mass}.
Then, for any $a>0$, $2\leq l<\infty$ with $al>2$, $L>0$
and $f\in D^{1,2}$, we have
\begin{equation}\label{v4:lim-anchor}
 \|\langle x\rangle^{-a}f\|_{L^l}+\|f\|_{H^1(B_L)}
 \leq C\left(|\langle f\rangle_\rho|
 +\sqrt{\log(\mathrm e+V)}\,\|\nabla f\|_{L^2}\right),
\end{equation}
where $C$ depends only on $B$, $M$, $\sigma$, $a$, $l$ and $L$.
\end{lemma}

\begin{proof}
Let $h=\langle x\rangle^{-al}$ and $\eta=(al-2)/2>0$. Since $al-\eta=(al+2)/2>2$,
\begin{equation*}
 \int\left(h+h^2+\langle x\rangle^\eta h\right)dx
 \leq 3\int\langle x\rangle^{-(al+2)/2}\,dx
 \leq C(a,l).
\end{equation*}
Applying \eqref{mass-abstract} with $s=l$ together with $\langle x\rangle^{-a}\in L^l$ gives
\begin{equation*}
\begin{aligned}
 \|\langle x\rangle^{-a}f\|_{L^l}
 &\leq\|\langle x\rangle^{-a}(f-\langle f\rangle_\rho)\|_{L^l}
  +\|\langle x\rangle^{-a}\|_{L^l}|\langle f\rangle_\rho|\\
 &\leq C\left(|\langle f\rangle_\rho|
  +\sqrt{\log(\mathrm e+V)}\,\|\nabla f\|_{L^2}\right).
\end{aligned}
\end{equation*}
On the other hand, by H\"older's inequality,
\begin{equation*}
 \|f\|_{L^2(B_L)}
 \leq |B_L|^{1/2-1/l}\|f\|_{L^l(B_L)}
 \leq C(a,l,L)\|\langle x\rangle^{-a}f\|_{L^l},
\end{equation*}
which together with the above estimate yields
\eqref{v4:lim-anchor}.
\end{proof}

\begin{lemma}\label{lem:solenoidal}
Let $\rho$ satisfy the assumptions of Lemma~\ref{pre:mass}.
Then, for any $v\in D^{1,2}(\mathbb R^2;\mathbb R^2)$, there exists
a sequence $\{v_n\}_{n=1}^\infty\subset C_c^\infty(\mathbb R^2;\mathbb R^2)$
such that, for any $L>0$,
\begin{equation}\label{v4:lim-sol-density}
 \lim_{n\to\infty}\left(
 \|\nabla(v_n-v)\|_{L^2}
 +\|v_n-v\|_{H^1(B_L)}
 +\|\sqrt\rho(v_n-v)\|_{L^2}\right)=0.
\end{equation}
Moreover, if $\div v=0$, then $v_n$ can be chosen such that
$\div v_n=0$ for all $n\geq1$.
\end{lemma}

\begin{proof}
Applying \eqref{pre:weighted-local} with $h=\rho+\mathbf 1_{B_L}$ and $s=2$ gives
\begin{equation*}
 \|v-v_{B_1}\|_{L^2(B_L)}+\|\sqrt\rho(v-v_{B_1})\|_{L^2}
 \leq C\|\nabla v\|_{L^2},
\end{equation*}
and hence
\begin{equation*}
 \|v\|_{H^1(B_L)}+\|\sqrt\rho v\|_{L^2}
 \leq C\left(|v_{B_1}|+\|\nabla v\|_{L^2}\right).
\end{equation*}
In particular, $\mathcal H=D^{1,2}(\mathbb R^2;\mathbb R^2)$ is a Hilbert space under the inner product
\begin{equation*}
 (u,v)_{\mathcal H}=u_{B_1}\cdot v_{B_1}+\int\nabla u:\nabla v\,dx,
\end{equation*}
with closed subspace $\mathcal H_\sigma=\{v\in\mathcal H\mid\div v=0\}$. Setting $C_{c,\sigma}^\infty=\{\varphi\in C_c^\infty(\mathbb R^2;\mathbb R^2)\mid\div\varphi=0\}$, it suffices to verify the density of $C_c^\infty(\mathbb R^2;\mathbb R^2)$ in $\mathcal H$ and of $C_{c,\sigma}^\infty$ in $\mathcal H_\sigma$.

We first treat $\mathcal H_\sigma$. Suppose $v\in\mathcal H_\sigma$ satisfies $(v,\varphi)_{\mathcal H}=0$ for all $\varphi\in C_{c,\sigma}^\infty$, i.e.,
\begin{equation*}
 v_{B_1}\cdot\varphi_{B_1}+\int\nabla v:\nabla\varphi\,dx=0
 \quad\text{for all }\varphi\in C_{c,\sigma}^\infty.
\end{equation*}
Fix $\chi\in C_c^\infty(B_2)$ with $\chi=1$ on $B_1$. For $b=(b_1,b_2)\in\mathbb R^2$ and $R>1$, define
\begin{equation*}
 \varphi_R(x)=\nabla^\perp\left[\chi\left(\frac{x}{R}\right)(b_2x_1-b_1x_2)\right].
\end{equation*}
Then $\varphi_R\in C_{c,\sigma}^\infty$, $\varphi_R=b$ on $B_R$, $\operatorname{supp}\varphi_R\subset B_{2R}$, and
\begin{equation*}
 \|\nabla\varphi_R\|_{L^2}
 \leq\frac{C|b|}{R}|B_{2R}\setminus B_R|^{1/2}
 \leq C|b|.
\end{equation*}
Taking $\varphi=\varphi_R$ yields
\begin{equation*}
\begin{aligned}
 |v_{B_1}\cdot b|
 &=\left|\int_{B_{2R}\setminus B_R}\nabla v:\nabla\varphi_R\,dx\right|\\
 &\leq C|b|\|\nabla v\|_{L^2(\mathbb R^2\setminus B_R)}\to 0
 \quad\text{as }R\to\infty,
\end{aligned}
\end{equation*}
whence $v_{B_1}=0$ since $b\in\mathbb R^2$ is arbitrary.

Next, taking $\varphi=\nabla^\perp\psi$ with
$\psi\in C_c^\infty(\mathbb R^2)$ and integrating by parts, we get
\begin{equation*}
 0=\int\nabla v:\nabla\nabla^\perp\psi\,dx
 =\int\curl v\,\Delta\psi\,dx.
\end{equation*}
Hence,
\begin{equation*}
 \Delta\curl v=0
 \quad\text{in }\mathcal D'(\mathbb R^2).
\end{equation*}
Since $\curl v\in L^2$, Liouville's theorem implies $\curl v=0$, and therefore
\begin{equation*}
 \Delta v=\nabla\div v+\nabla^\perp\curl v=0
 \quad\text{in }\mathcal D'(\mathbb R^2).
\end{equation*}
As $\nabla v\in L^2$, Liouville's theorem again yields $\nabla v=0$, which together with $v_{B_1}=0$ forces $v=0$.

For the density of $C_c^\infty(\mathbb R^2;\mathbb R^2)$ in $\mathcal H$, let $v\in\mathcal H$ satisfy $(v,\varphi)_{\mathcal H}=0$ for all $\varphi\in C_c^\infty(\mathbb R^2;\mathbb R^2)$. Repeating the cutoff argument with $\varphi_R(x)=b\chi(x/R)$ gives $v_{B_1}=0$, so
\begin{equation*}
 \int\nabla v:\nabla\varphi\,dx=0
 \quad\text{for all }\varphi\in C_c^\infty(\mathbb R^2;\mathbb R^2),
\end{equation*}
whence $\Delta v=0$ in $\mathcal D'(\mathbb R^2)$ and again $v=0$.
The proof is completed.
\end{proof}

We conclude this section with some estimates for the Newtonian
potential.

\begin{lemma}\label{pre:newton}
Let $0<\eta<1$, $j=2/(1+\eta)$ and
$\mathcal K(x)=x/(2\pi|x|^2)$.

\noindent{\rm (i)}
Assume that
\begin{equation*}
 g\in L^2,\quad
 \langle x\rangle^\eta g\in L^1,\quad
 \int g\,dx=0.
\end{equation*}
Then, for any $0\leq\beta<1-\eta$, we have
\begin{equation}\label{pre:potential-gradient}
 \|\langle x\rangle^\beta\nabla\Delta^{-1}g\|_{L^j}
 \leq C(\eta,\beta)
 \int|x|^\eta\langle x\rangle^\beta|g|\,dx
\end{equation}
whenever the right-hand side is finite. Moreover,
\begin{equation}\label{pre:potential}
 \|\Delta^{-1}g\|_{L^\infty}
 +\|\nabla\Delta^{-1}g\|_{L^2\cap L^4}
 \leq C(\eta)\left(\|g\|_{L^2}
 +\|\langle x\rangle^\eta g\|_{L^1}\right).
\end{equation}
In particular, if $f\in D^{1,2}$ satisfies $\Delta f=g$,
then $f-\Delta^{-1}g$ is constant.

Furthermore, if $0<\eta<1/4$ and
$\langle x\rangle^{4\eta}g\in L^1$, then
\begin{equation}\label{pre:potential-weighted}
 \|\langle x\rangle^\eta\nabla\Delta^{-1}g\|_{L^2}^2
 \leq C(\eta)\|\langle x\rangle^{4\eta}g\|_{L^1}
 \|g\|_{L^{\frac{1}{1-\eta}}}.
\end{equation}

\noindent{\rm (ii)}
Let $f\in D^{1,2}$ with $\nabla f\in L^j\cap L^4$.
Then there exists a unique constant $f_{\text{far}}$ such that
\begin{equation}\label{pre:far}
 f-f_{\text{far}}
 =\sum_{i=1}^2\mathcal K_i*\partial_i f
 \in L^{\frac{2j}{2-j}}\cap C_0(\mathbb R^2).
\end{equation}
Moreover, if $0\leq\rho\in L^1\cap L^\infty$ and
$\int\rho\,dx=M>0$, then
\begin{equation}\label{pre:far-mean}
 f_{\text{far}}=\langle f\rangle_\rho
 +\frac1M\int\mathcal B[\rho]\cdot\nabla f\,dx,
\end{equation}
where $\mathcal B[\rho]=\mathcal K*\rho$.

Furthermore, for any $0<\varepsilon<L_1$, we have
\begin{equation}\label{eq:split}
 \|f-f_{\text{far}}\|_{L^\infty}
 \leq C(j)\left(
 \varepsilon^{1/2}\|\nabla f\|_{L^4}
 +\sqrt{\log\frac{L_1}{\varepsilon}}\|\nabla f\|_{L^2}
 +L_1^{1-2/j}\|\nabla f\|_{L^j}\right).
\end{equation}
The same estimate holds with $f_{\text{far}}$ replaced by
$\int f\,d\beta$ for any probability measure $\beta$ on
$\mathbb R^2$.
\end{lemma}

\begin{proof}
{\rm (i)}
First, a direct calculation gives
\begin{equation*}
 |\mathcal K(x-y)-\mathcal K(x)|
 =\frac{|y|}{2\pi|x-y||x|}.
\end{equation*}
For $y\neq0$, setting $x=|y|z$, $\xi=y/|y|$, and noting that
$\langle |y|z\rangle\leq\langle y\rangle\langle z\rangle$,
we have
\begin{equation*}
\begin{aligned}
\|\langle x\rangle^\beta
 (\mathcal K(x-y)-\mathcal K(x))\|_{L^j_x}
 &=\frac{|y|^{2/j-1}}{2\pi}
 \left(\int\frac{\langle |y|z\rangle^{\beta j}}
 {|z-\xi|^j|z|^j}\,dz\right)^{1/j}\\
 &\leq C|y|^\eta\langle y\rangle^\beta
 \left(\int\frac{\langle z\rangle^{\beta j}}
 {|z-\xi|^j|z|^j}\,dz\right)^{1/j}\\
 &\leq C(\eta,\beta)|y|^\eta\langle y\rangle^\beta,
\end{aligned}
\end{equation*}
where we have used $2/j-1=\eta$, $j<2$ and $(2-\beta)j>2$.

Since $\int g\,dx=0$, we have
\begin{equation*}
 \nabla\Delta^{-1}g(x)
 =\int(\mathcal K(x-y)-\mathcal K(x))g(y)\,dy.
\end{equation*}
It then follows from Minkowski's inequality that
\begin{equation*}
\begin{aligned}
 \|\langle x\rangle^\beta\nabla\Delta^{-1}g\|_{L^j}
\leq\int|g(y)|\|\langle x\rangle^\beta
 (\mathcal K(x-y)-\mathcal K(x))\|_{L^j_x}dy
\leq C\int|y|^\eta\langle y\rangle^\beta|g(y)|\,dy,
\end{aligned}
\end{equation*}
which gives \eqref{pre:potential-gradient}.

Next, taking $\beta=0$ in \eqref{pre:potential-gradient}
and applying the Hardy--Littlewood--Sobolev inequality,
we obtain
\begin{equation*}
 \|\nabla\Delta^{-1}g\|_{L^j}
 \leq C\int|x|^\eta|g|\,dx,\quad
 \|\nabla\Delta^{-1}g\|_{L^4}
 \leq C\|g\|_{L^{4/3}}
 \leq C\|g\|_{L^1}^{1/2}\|g\|_{L^2}^{1/2}.
\end{equation*}
Since $1<j<2$, interpolation yields
\begin{equation*}
 \|\nabla\Delta^{-1}g\|_{L^2\cap L^4}
 \leq C(\eta)\left(\|g\|_{L^2}
 +\|\langle x\rangle^\eta g\|_{L^1}\right).
\end{equation*}

On the other hand, noticing that
\begin{equation*}
 \frac{1}{1+|y|}
 \leq\frac{\langle x-y\rangle}{\langle x\rangle}
 \leq1+|y|,\quad
 \log\frac{\langle x\rangle}{|x|}\in L^2,
\end{equation*}
we deduce from $\int g\,dx=0$ and H\"older's inequality that
\begin{equation*}
\begin{aligned}
 2\pi|\Delta^{-1}g(x)|
 &=\left|\int\log\frac{|x-y|}{\langle x\rangle}g(y)\,dy\right|\\
 &\leq\int\left(\log\frac{\langle x-y\rangle}{|x-y|}
 +\log(1+|y|)\right)|g(y)|\,dy\\
 &\leq C(\eta)\left(\|g\|_{L^2}
 +\|\langle x\rangle^\eta g\|_{L^1}\right).
\end{aligned}
\end{equation*}
This proves \eqref{pre:potential}.
Moreover, if $f\in D^{1,2}$ satisfies $\Delta f=g$, then
$\nabla(f-\Delta^{-1}g)$ is harmonic and belongs to $L^2$.
Thus $f-\Delta^{-1}g$ is constant by Liouville's theorem.

Finally, for $0<\eta<1/4$, applying
\eqref{pre:potential-gradient} with $(\eta,\beta)$ replaced
by $(2\eta,2\eta)$, together with H\"older's inequality and
the Hardy--Littlewood--Sobolev inequality, we obtain
\begin{equation*}
\begin{aligned}
 \|\langle x\rangle^\eta\nabla\Delta^{-1}g\|_{L^2}^2
 &\leq\|\langle x\rangle^{2\eta}\nabla\Delta^{-1}g
 \|_{L^{\frac{2}{1+2\eta}}}
 \|\nabla\Delta^{-1}g\|_{L^{\frac{2}{1-2\eta}}}\\
 &\leq C\left(\int|x|^{2\eta}
 \langle x\rangle^{2\eta}|g|\,dx\right)
 \|g\|_{L^{\frac{1}{1-\eta}}}\\
 &\leq C\|\langle x\rangle^{4\eta}g\|_{L^1}
 \|g\|_{L^{\frac{1}{1-\eta}}},
\end{aligned}
\end{equation*}
which proves \eqref{pre:potential-weighted}.

\medskip
\noindent{\rm (ii)}
Denote
\begin{equation*}
 F=\sum_{i=1}^2\mathcal K_i*\partial_i f.
\end{equation*}
By the Hardy--Littlewood--Sobolev inequality and the boundedness
of the Riesz transforms, we have
\begin{equation*}
 \|F\|_{L^{\frac{2j}{2-j}}}
 \leq C(j)\|\nabla f\|_{L^j},\quad
 \|\nabla F\|_{L^2}\leq C\|\nabla f\|_{L^2}.
\end{equation*}
Since $\Delta F=\Delta f$, it follows from Liouville's theorem
that $f-F=f_{\text{far}}$ for some constant $f_{\text{far}}$.
Moreover, by Morrey's inequality,
\begin{equation*}
 |F(x)-F(y)|
 \leq C|x-y|^{1/2}\|\nabla f\|_{L^4}.
\end{equation*}
Thus $F$ is uniformly continuous, which together with
$F\in L^{\frac{2j}{2-j}}$ implies that
$F\in C_0(\mathbb R^2)$. This proves \eqref{pre:far}.

For any $0<\varepsilon<L_1$, it follows from
\eqref{pre:far} and H\"older's inequality that
\begin{equation*}
\begin{aligned}
 |f(x)-f_{\text{far}}|
 &\leq C\left(\int_{|y|<\varepsilon}
 +\int_{\varepsilon\leq|y|\leq L_1}
 +\int_{|y|>L_1}\right)
 \frac{|\nabla f(x-y)|}{|y|}\,dy\\
 &\leq C(j)\left(\varepsilon^{1/2}\|\nabla f\|_{L^4}
 +\sqrt{\log\frac{L_1}{\varepsilon}}\|\nabla f\|_{L^2}
 +L_1^{1-2/j}\|\nabla f\|_{L^j}\right),
\end{aligned}
\end{equation*}
which gives \eqref{eq:split}.

Moreover, multiplying \eqref{pre:far} by $\rho$ and integrating
over $\mathbb R^2$, we obtain by Fubini's theorem and the oddness
of $\mathcal K$ that
\begin{equation*}
\begin{aligned}
 \int\rho(f-f_{\text{far}})\,dx
=\iint\rho(x)\mathcal K(x-y)\cdot\nabla f(y)\,dy\,dx
=-\int\mathcal B[\rho]\cdot\nabla f\,dx,
\end{aligned}
\end{equation*}
which yields \eqref{pre:far-mean}.

Finally, for any probability measure $\beta$ on $\mathbb R^2$,
\begin{equation*}
 \left\|f-\int f\,d\beta\right\|_{L^\infty}
 \leq\|f-f_{\text{far}}\|_{L^\infty}
 +\int|f-f_{\text{far}}|\,d\beta
 \leq2\|f-f_{\text{far}}\|_{L^\infty}.
\end{equation*}
This completes the proof of the lemma.
\end{proof}

\section{A priori estimates}\label{sec:vacuum-four}

In this section, we derive some a priori estimates for strong
solutions to \eqref{fns}--\eqref{v4:far}.
Assume that the initial data $(\rho_0,u_0,\theta_0)$ satisfy
the assumptions of Lemma~\ref{lct}.
Let $(\rho,u,\theta)$ be a strong solution to
\eqref{fns}--\eqref{v4:far} on $\mathbb R^2\times[0,T]$.

Since the system \eqref{fns} is Galilean invariant, we may assume
without loss of generality that
\begin{equation*}
 \int\rho_0u_0\,dx=0.
\end{equation*}
We define
\begin{equation*}
 \mathbb S\triangleq2\mu D(u)+\lambda(\div u)I,\qquad
 Q\triangleq\mathbb S:\nabla u
 =2\mu|D(u)|^2+\lambda(\div u)^2,
\end{equation*}
and
\begin{equation}\label{a1a2}
 e\triangleq\theta+\frac12|u|^2, \quad
 A(t)\triangleq\frac1\nu\|G\|_{L^2}^2+\mu\|\omega\|_{L^2}^2.
\end{equation}

Throughout this section, unless otherwise stated, $C$ denotes a
generic positive constant depending only on $\mu$, $R$, $a_0$,
$\eta_0$, $q$, $M$, $\theta_\infty$ and the initial bounds in
\eqref{v4:data}, but independent of $\nu$, $T$, $\|g\|_{L^2}$,
$\|\nabla^2u_0\|_{L^2}$ and $\|\nabla\theta_0\|_{L^2}$.
We always assume that $\nu\geq\max\{1,2\mu\}$ so that
$\mu+\lam=\nu-\mu\geq\nu/2$.

This section aims to derive the following a priori estimates.

\begin{proposition}\label{v4:close}
Let $(\rho,u,\theta)$ be a strong solution to
\eqref{fns}--\eqref{v4:far} on $\mathbb R^2\times[0,T]$.
Set
\begin{equation}\label{v4:barrier}
 L_\rho\triangleq\max\left\{2,
 \frac{4}{R\theta_\infty\|\rho_0\|_{L^\infty}}\right\},
\quad
 r(t)\triangleq\frac{3\|\rho_0\|_{L^\infty}}
 {1+t/(L_\rho\nu)}.
\end{equation}
There exists a positive constant $\nu_1$ depending only on
$a_0$, $\eta_0$, $q$, $\mu$, $E_0$, $M$, $\| \n_0 \|_{L^\infty}$, $\| \na u_0 \|_{L^2}$, $\| \sqrt{\n_0} u_0 \|_{L^2}$, and $\| \sqrt{\n_0} \theta_0 \|_{L^2}$
such that if $(\rho,u,\theta)$ satisfies
\begin{equation}\label{v4:bootstrap}
 \sup_{0\leq t\leq T}
 \left(1+\frac{t}{L_\rho\nu}\right)\|\rho(t)\|_{L^\infty}
 \leq3\|\rho_0\|_{L^\infty},
\end{equation}
then
\begin{equation}\label{v4:improve}
 \sup_{0\leq t\leq T}
 \left(1+\frac{t}{L_\rho\nu}\right)\|\rho(t)\|_{L^\infty}
 \leq2\|\rho_0\|_{L^\infty},
\end{equation}
provided that $\nu\geq\nu_1$.
\end{proposition}

\subsection{Some basic estimates}\label{v4:energy}

Throughout the proof of Proposition~\ref{v4:close}, we assume
that \eqref{v4:bootstrap} holds, that is,
\begin{equation*}
 \|\rho(t)\|_{L^\infty}\leq r(t),
 \quad\text{for all }t\in[0,T].
\end{equation*}

\begin{lemma}\label{v4:mass-lemma}
For any $t\in[0,T]$, we have
\begin{equation}\label{v4:basic}
 \int\rho\,dx=M,\quad
 \int\rho u\,dx=0,
\quad
 \int\rho e\,dx=M\theta_\infty.
\end{equation}
Moreover, for any $1<\sigma<\min\{a_0,2\}$, it holds that
\begin{equation}\label{v4:moment-1}
 \int\rho\langle x\rangle^\sigma\,dx
 \leq C(\sigma)(1+t)^\sigma.
\end{equation}
Furthermore, for any $f\in D^{1,2}$ and $2\leq s<\infty$,
we have
\begin{equation}\label{v4:mass-trace}
 \|f-\langle f\rangle_\rho\|_{L^s(d\beta)}
 \leq C\sqrt{s+\log(\mathrm e+t)}\,\|\nabla f\|_{L^2},
\end{equation}
where
\begin{equation*}
 d\beta=\frac{\rho}{M}\,dx,
\quad
 \langle f\rangle_\rho=\frac1M\int\rho f\,dx.
\end{equation*}
\end{lemma}

\begin{proof}
First, integrating $(\ref{fns})_1$ and $(\ref{fns})_2$
over $\mathbb R^2$, respectively, we obtain
\begin{equation*}
 \int\rho\,dx=\int\rho_0\,dx=M,
\quad
 \int\rho u\,dx=\int\rho_0u_0\,dx=0.
\end{equation*}
Multiplying $(\ref{fns})_2$ by $u$ and integrating by parts
over $\mathbb R^2$, we derive
\begin{equation*}
 \frac{d}{dt}\int\frac12\rho|u|^2\,dx
 +\int Q\,dx=\int P\div u\,dx.
\end{equation*}
Integrating $(\ref{fns})_3$ over $\mathbb R^2$ yields
\begin{equation*}
 \frac{d}{dt}\int\rho\theta\,dx
 +\int P\div u\,dx=\int Q\,dx.
\end{equation*}
Adding the above two equalities and integrating the resulting
equality over $(0,t)$, we obtain
\begin{equation*}
 \int\rho e\,dx
 =\int\rho_0\left(\theta_0+\frac12|u_0|^2\right)dx
 =M\theta_\infty.
\end{equation*}
This proves \eqref{v4:basic}.

Next, multiplying $(\ref{fns})_1$ by
$\langle x\rangle^\sigma$ and integrating by parts, we deduce
from H\"older's inequality that
\begin{equation*}
\begin{aligned}
 \frac{d}{dt}\int\rho\langle x\rangle^\sigma\,dx
=\sigma\int\rho\langle x\rangle^{\sigma-2}u\cdot x\,dx
\leq\sigma\left(\int\rho|u|^\sigma\,dx\right)^{1/\sigma}
 \left(\int\rho\langle x\rangle^\sigma\,dx\right)^{1-1/\sigma}.
\end{aligned}
\end{equation*}
Since $1<\sigma<2$, it follows from \eqref{v4:basic} that
\begin{equation*}
\begin{aligned}
 \frac{d}{dt}
 \left(\int\rho\langle x\rangle^\sigma\,dx\right)^{1/\sigma}
\leq\left(\int\rho|u|^\sigma\,dx\right)^{1/\sigma}
\leq\left(\int\rho\,dx\right)^{1/\sigma-1/2}
 \|\sqrt\rho u\|_{L^2}
\leq C.
\end{aligned}
\end{equation*}
Integrating the above inequality over $(0,t)$ and using
\eqref{v4:data}, we obtain
\begin{equation*}
 \left(\int\rho\langle x\rangle^\sigma\,dx\right)^{1/\sigma}
 \leq\left(\int\rho_0\langle x\rangle^\sigma\,dx\right)^{1/\sigma}
 +Ct\leq C(1+t),
\end{equation*}
which gives \eqref{v4:moment-1}.

Finally, fixing $\sigma\in(1,\min\{a_0,2\})$ depending only on $a_0$, Lemma~\ref{pre:mass} together with \eqref{v4:bootstrap} and \eqref{v4:moment-1} yields
\begin{equation*}
\begin{aligned}
 \|f-\langle f\rangle_\rho\|_{L^s(d\beta)}
 &\leq C\left(s+\log\left(\mathrm e+
 \int\rho\langle x\rangle^\sigma\,dx\right)\right)^{1/2}
 \|\nabla f\|_{L^2}\\
 &\leq C\sqrt{s+\log(\mathrm e+t)}\,\|\nabla f\|_{L^2},
\end{aligned}
\end{equation*}
which proves \eqref{v4:mass-trace} and completes the proof.
\end{proof}

\begin{lemma}\label{v4:joint-lemma}
There exists a positive constant $C$ such that
\begin{equation}\label{v4:A}
 \frac{d}{dt}A(t)+\|\sqrt\rho\dot u\|_{L^2}^2
 \leq Cr(t)\left(\|\nabla u\|_{L^2}^4
 +\frac{A^2}{\nu}
 +\frac{1}{\nu^2}\|\nabla\theta\|_{L^2}^2\right).
\end{equation}
\end{lemma}

\begin{proof}
First, using the effective viscous flux $G$ defined in \eqref{gw},
we rewrite $(\ref{fns})_2$ as
\begin{equation*}
 \rho\dot u=\nabla G+\mu\nabla^\perp\omega,
\end{equation*}
which implies
\begin{equation}\la{cp31}
 \Delta G=\div(\rho\dot u),\quad
 \mu\Delta\omega=\nabla^\perp\cdot(\rho\dot u).
\end{equation}
Applying the standard elliptic estimates, we deduce that,
for any $1<s<\infty$,
\begin{equation}\label{v4:flux-grad}
 \|\nabla G\|_{L^s}+\mu\|\nabla\omega\|_{L^s}
 \leq C(s)\|\rho\dot u\|_{L^s}.
\end{equation}
In particular, it follows from \eqref{v4:bootstrap} that
\begin{equation*}
 \|\nabla G\|_{L^2}+\mu\|\nabla\omega\|_{L^2}
 \leq C\|\rho\|_{L^\infty}^{1/2}\|\sqrt\rho\dot u\|_{L^2}
 \leq C\sqrt{r(t)}\,\|\sqrt\rho\dot u\|_{L^2}.
\end{equation*}

Moreover, by $(\ref{fns})_1$ and \eqref{v4:basic}, we have
\begin{equation*}
 \int\rho\dot u\,dx=\frac{d}{dt}\int\rho u\,dx=0.
\end{equation*}
Thus, applying Lemma~\ref{pre:newton}\/{\rm (i)}
with $\eta=1/2$, $\beta=0$ to each component of $\rho\dot u$
and using H\"older's inequality, we obtain
\begin{equation}\label{eq:flux-low}
\begin{aligned}
 \| G \|_{L^{4/3}} + \| \omega \|_{L^{4/3}}
\leq C\int|x|^{1/2}\rho|\dot u|\,dx
\leq C\left(\int|x|\rho\,dx\right)^{1/2}
 \|\sqrt\rho\dot u\|_{L^2}.
\end{aligned}
\end{equation}
Next, multiplying $(\ref{fns})_2$ by $2\dot u$ and integrating
by parts over $\mathbb R^2$, we obtain
\begin{equation*}
\begin{aligned}
 \frac{d}{dt}A(t)+2\|\sqrt\rho\dot u\|_{L^2}^2
 &=-\int\left(\mu\omega^2+\frac{1}{\nu}G^2\right)\div u\,dx\\
 &\quad-4\int G\nabla u^1\cdot\nabla^\perp u^2\,dx
 -\frac{2R}{\nu}\int\rho\dot\theta G\,dx,
\end{aligned}
\end{equation*}
where we have used
\begin{equation*}
 \nabla^\perp\cdot\dot u
 =\dot\omega+\omega\div u,\quad
  \dot P+P\div u=R\rho\dot\theta,
\end{equation*}
and
\begin{equation*}
\begin{aligned}
 \div\dot u
 &=\frac{D}{Dt}\div u
 +(\partial_1u\cdot\nabla)u^1
 +(\partial_2u\cdot\nabla)u^2\\
 &=\frac{1}{\nu}(\dot G+\dot P)
 +(\div u)^2+2\nabla u^1\cdot\nabla^\perp u^2
\end{aligned}
\end{equation*}

On the other hand, by direct calculations, we have
\begin{equation}\label{pre:positive}
 Q=2\mu\left|D(u)-\frac12(\div u)I\right|^2
 +(\mu+\lam)(\div u)^2,\quad
 Q-P\div u\geq-\frac{P^2}{4(\mu+\lam)},
\end{equation}
and
\begin{equation}\label{vac:q}
\begin{aligned}
 Q = \nu(\div u)^2+\mu\omega^2
 +4\mu\nabla u^1\cdot\nabla^\perp u^2,\quad
 \int Q\,dx = \nu\|\div u\|_{L^2}^2
 +\mu\|\omega\|_{L^2}^2.
\end{aligned}
\end{equation}

Since
\begin{equation*}
\begin{aligned}
 Q-P\div u
 &=\nu(\div u)^2-P\div u+\mu\omega^2
 +4\mu\nabla u^1\cdot\nabla^\perp u^2\\
 &=G\div u+\mu\omega^2
 +4\mu\nabla u^1\cdot\nabla^\perp u^2,
\end{aligned}
\end{equation*}
we deduce from $(\ref{fns})_3$ that
\begin{equation*}
\begin{aligned}
 -\frac{2R}{\nu}\int\rho\dot\theta G\,dx
 &=\frac{2R}{\nu}\int\nabla\theta\cdot\nabla G\,dx
 -\frac{2R}{\nu}\int G^2\div u\,dx\\
 &\quad-\frac{2R\mu}{\nu}\int G\omega^2\,dx
 -\frac{8R\mu}{\nu}
 \int G\nabla u^1\cdot\nabla^\perp u^2\,dx.
\end{aligned}
\end{equation*}
Substituting the above equality into the estimate for $A$
and using $\nu\div u=G+P$, we arrive at
\begin{equation*}
\begin{aligned}
 &\frac{d}{dt}A+2\|\sqrt\rho\dot u\|_{L^2}^2
 +\frac{1}{\nu}\int P\left(\mu\omega^2
 +\frac{1+2R}{\nu}G^2\right)dx\\
 &=-\frac{1+2R}{\nu}
 \int G\left(\mu\omega^2+\frac{1}{\nu}G^2\right)dx\\
 &\quad-\left(4+\frac{8R\mu}{\nu}\right)
 \int G\nabla u^1\cdot\nabla^\perp u^2\,dx
 +\frac{2R}{\nu}\int\nabla\theta\cdot\nabla G\,dx.
\end{aligned}
\end{equation*}

It follows from \eqref{a1a2}, \eqref{v4:bootstrap},
\eqref{v4:flux-grad}, the Gagliardo--Nirenberg inequality
and Young's inequality that
\begin{equation*}
\begin{aligned}
\frac{1+2R}{\nu}
 \left|\int G\left(\mu\omega^2+\frac{1}{\nu}G^2\right)dx\right|
 &\leq\frac{C}{\nu}\|G\|_{L^2}
 \left(\|\omega\|_{L^4}^2+\frac{1}{\nu}\|G\|_{L^4}^2\right)\\
 &\leq\frac{C}{\nu}\|G\|_{L^2}
 \left(\|\omega\|_{L^2}\|\nabla\omega\|_{L^2}
 +\frac{1}{\nu}\|G\|_{L^2}\|\nabla G\|_{L^2}\right)\\
 &\leq C\sqrt{\frac{r(t)}{\nu}}A
 \|\sqrt\rho\dot u\|_{L^2}\\
 &\leq\frac14\|\sqrt\rho\dot u\|_{L^2}^2
 +\frac{Cr(t)}{\nu}A^2.
\end{aligned}
\end{equation*}

Noting that
\begin{equation*}
 \nabla^\perp\cdot\nabla u^1=0,\quad
 \div\nabla^\perp u^2=0,
\end{equation*}
we conclude from \cite[Theorem~II.1]{CLMS} that
\begin{equation*}
 \|\nabla u^1\cdot\nabla^\perp u^2\|_{\mathcal H^1}
 \leq C\|\nabla u\|_{L^2}^2.
\end{equation*}
By the duality between $\mathcal H^1$ and $\mathcal{BMO}$,
\eqref{v4:bootstrap} and \eqref{v4:flux-grad}, we obtain
\begin{equation*}
\begin{aligned}
\left(4+\frac{8R\mu}{\nu}\right)
 \left|\int G\nabla u^1\cdot\nabla^\perp u^2\,dx\right|
 &\leq C\|G\|_{\mathrm{BMO}}
 \|\nabla u^1\cdot\nabla^\perp u^2\|_{\mathcal H^1}\\
 &\leq C\|\nabla G\|_{L^2}\|\nabla u\|_{L^2}^2\\
 &\leq C\sqrt{r(t)}\,\|\sqrt\rho\dot u\|_{L^2}
 \|\nabla u\|_{L^2}^2\\
 &\leq\frac14\|\sqrt\rho\dot u\|_{L^2}^2
 +Cr(t)\|\nabla u\|_{L^2}^4.
\end{aligned}
\end{equation*}
Finally, by \eqref{v4:bootstrap}, \eqref{v4:flux-grad}
and Young's inequality, we have
\begin{equation*}
\begin{aligned}
 \frac{2R}{\nu}
 \left|\int\nabla\theta\cdot\nabla G\,dx\right|
 &\leq\frac{C}{\nu}\|\nabla\theta\|_{L^2}
 \|\nabla G\|_{L^2}\\
 &\leq\frac{C\sqrt{r(t)}}{\nu}
 \|\nabla\theta\|_{L^2}\|\sqrt\rho\dot u\|_{L^2}\\
 &\leq\frac14\|\sqrt\rho\dot u\|_{L^2}^2
 +\frac{Cr(t)}{\nu^2}\|\nabla\theta\|_{L^2}^2.
\end{aligned}
\end{equation*}
Combining the above estimates and using the fact that $P\geq0$,
we obtain
\begin{equation*}
 \frac{d}{dt}A(t)+\|\sqrt\rho\dot u\|_{L^2}^2
 \leq Cr(t)\left(\|\nabla u\|_{L^2}^4
 +\frac{A^2}{\nu}
 +\frac{1}{\nu^2}\|\nabla\theta\|_{L^2}^2\right),
\end{equation*}
which gives \eqref{v4:A} and completes the proof of
Lemma~\ref{v4:joint-lemma}.
\end{proof}

To estimate the temperature, we set
\begin{equation}\label{eq:low-notation}
 m(t)\triangleq\langle\theta\rangle_\rho,\quad
 J(t)\triangleq\int\rho(\theta-m)^2\,dx,\quad
 S(t)\triangleq A+\frac{1+J}{\nu+t}.
\end{equation}
For simplicity, we denote
\begin{equation}\label{eq:W-notation}
\begin{aligned}
 &\mathcal W\triangleq|\nabla u|^2+\nu(\div u)^2
 +\frac{1}{\nu}P^2,\quad
 E_1(t)\triangleq\|\sqrt\rho\dot u\|_{L^2}^2
 +\|\nabla\theta\|_{L^2}^2,\\
 &B(t)\triangleq\mathrm e+\nu+t,\quad
 \Lambda(t)\triangleq\log\left(\mathrm e+t+\frac1S+\sqrt{E_1}\right).
\end{aligned}
\end{equation}

\begin{lemma}\label{lem:variance}
There exists a positive constant $C$ such that
\begin{equation}\label{eq:w-mass}
 \|\nabla u\|_{L^2}^2+\int\mathcal W\,dx\leq CS,
\end{equation}
and, for any $f\in D^{1,2}$,
\begin{equation}\label{eq:weighted-product}
 \int\mathcal W|f-\langle f\rangle_\rho|^2\,dx
 \leq CS\Lambda\|\nabla f\|_{L^2}^2.
\end{equation}
Moreover, for $\nu$ sufficiently large, we have
\begin{equation}\label{eq:low-diff}
 \frac{d}{dt}S+c\left(\|\sqrt\rho\dot u\|_{L^2}^2
 +\frac{1}{\nu+t}\|\nabla\theta\|_{L^2}^2\right)
 \leq\frac{C\nu}{\nu+t}S^2
 \left(1+\frac{\log(B+S)}{\nu}\right).
\end{equation}
\end{lemma}

\begin{proof}
First, it follows from \eqref{v4:basic} and \eqref{eq:low-notation}
that
\begin{equation*}
 0\leq m=\frac1M\int\rho\theta\,dx\leq\theta_\infty,
\end{equation*}
and
\begin{equation*}
 \|\sqrt\rho\theta\|_{L^2}^2
 =\int\rho(\theta-m)^2\,dx+Mm^2
 \leq C(1+J).
\end{equation*}
Thus, by \eqref{v4:bootstrap}, we have
\begin{equation*}
 \frac1\nu\|P\|_{L^2}^2
 \leq\frac{R^2}{\nu}\|\rho\|_{L^\infty}
 \|\sqrt\rho\theta\|_{L^2}^2
 \leq\frac{C(1+J)}{\nu+t}.
\end{equation*}
Since $\nu\div u=G+P$, we obtain
\begin{equation*}
\begin{aligned}
 \|\nabla u\|_{L^2}^2+\int\mathcal W\,dx
 &\leq C\left(\|\omega\|_{L^2}^2
 +\nu\|\div u\|_{L^2}^2+\frac1\nu\|P\|_{L^2}^2\right)\\
 &\leq C\left(\|\omega\|_{L^2}^2
 +\frac1\nu\|G\|_{L^2}^2+\frac1\nu\|P\|_{L^2}^2\right)\\
 &\leq C\left(A+\frac{1+J}{\nu+t}\right)=CS,
\end{aligned}
\end{equation*}
which gives \eqref{eq:w-mass}.

Next, we prove \eqref{eq:weighted-product}.
For any fixed $1<\sigma<\min\{a_0,2\}$, let
$\eta=\sigma/10$.
By \eqref{v4:bootstrap}, \eqref{v4:basic}
and H\"older's inequality, we have, for any $1\leq p\leq2$,
\begin{equation*}
 \|\rho\dot u\|_{L^p}
 \leq C\|\sqrt\rho\dot u\|_{L^2}.
\end{equation*}
Thus, it follows from \eqref{v4:flux-grad} and the Sobolev
inequality that, for any $2<j<\infty$,
\begin{equation*}
\begin{aligned}
 \|\nabla(G,\omega)\|_{L^2}+\|(G,\omega)\|_{L^j}
 &\leq C(j)\left(\|\rho\dot u\|_{L^2}
 +\|\rho\dot u\|_{L^{\frac{2j}{2+j}}}\right)\\
 &\leq C(j)\|\sqrt\rho\dot u\|_{L^2}.
\end{aligned}
\end{equation*}

Moreover, as in the proof of \eqref{eq:flux-low},
applying \eqref{pre:potential-weighted} to each component
of $\rho\dot u$ and using H\"older's inequality, we obtain
\begin{equation*}
\begin{aligned}
 \|\langle x\rangle^\eta(G,\omega)\|_{L^2}^2
 &\leq C\|\langle x\rangle^{4\eta}\rho\dot u\|_{L^1}
 \|\rho\dot u\|_{L^{\frac{1}{1-\eta}}}\\
 &\leq C\left(\int\rho\langle x\rangle^{8\eta}\,dx
 \right)^{1/2}\|\sqrt\rho\dot u\|_{L^2}^2\\
 &\leq C\left(\int\rho\,dx\right)^{\frac12-\frac{4\eta}{\sigma}}
 \left(\int\rho\langle x\rangle^\sigma\,dx
 \right)^{\frac{4\eta}{\sigma}}
 \|\sqrt\rho\dot u\|_{L^2}^2,
\end{aligned}
\end{equation*}
where we have used $8\eta<\sigma$.
Combining the above estimates and using
\eqref{v4:basic} and \eqref{v4:moment-1}, we arrive at
\begin{equation}\label{v4:lim-Gomega}
\begin{aligned}
\|\langle x\rangle^\eta(G,\omega)\|_{L^2}
 +\|\nabla(G,\omega)\|_{L^2}
 &\leq C\left(1+\int\rho\langle x\rangle^\sigma\,dx
 \right)^{\frac{2\eta}{\sigma}}
 \|\sqrt\rho\dot u\|_{L^2}\\
 &\leq C(1+t)^{2\eta}\|\sqrt\rho\dot u\|_{L^2}.
\end{aligned}
\end{equation}
Moreover, it follows from \eqref{v4:mass-trace} that,
for any $2\leq j<\infty$,
\begin{equation*}
\begin{aligned}
 \left(\int\rho\theta^j\,dx\right)^{1/j}
 &\leq\left(\int\rho|\theta-m|^j\,dx\right)^{1/j}
 +M^{1/j}m\\
 &\leq C(j)\left(1+\sqrt{\log(\mathrm e+t)}
 \|\nabla\theta\|_{L^2}\right).
\end{aligned}
\end{equation*}
Consequently, by \eqref{v4:bootstrap}, \eqref{v4:moment-1}
and H\"older's inequality,
\begin{equation*}
\begin{aligned}
 \|\langle x\rangle^\eta P\|_{L^2}^2
 &\leq C\int\rho\langle x\rangle^{2\eta}\theta^2\,dx\\
 &\leq C\left(\int\rho\langle x\rangle^{4\eta}\,dx\right)^{1/2}
 \left(\int\rho\theta^4\,dx\right)^{1/2}\\
 &\leq C(1+t)^{2\eta}
 \left(1+\log(\mathrm e+t)\|\nabla\theta\|_{L^2}^2\right)\\
 &\leq C(1+t)^{4\eta}(1+E_1).
\end{aligned}
\end{equation*}
Since $\langle x\rangle^{2\eta}\in A_2$, the Riesz transforms
are bounded on $L^2(\langle x\rangle^{2\eta}dx)$.
Thus, using $\nu\div u=G+P$, we obtain
\begin{equation}\label{eq:spatial-moment-1}
\begin{aligned}
 \int\langle x\rangle^{2\eta}\mathcal W\,dx
\leq C\|\langle x\rangle^\eta(G,\omega,P)\|_{L^2}^2
\leq C(1+t)^{4\eta}(1+E_1).
\end{aligned}
\end{equation}
Similarly, for any $2<j<\infty$,
\begin{equation}\label{eq:spatial-moment-2}
\begin{aligned}
 \|\mathcal W^{1/2}\|_{L^j}+\|P\|_{L^j}
 &\leq C(j)\left(\|(G,\omega)\|_{L^j}+\|P\|_{L^j}\right)\\
 &\leq C(j)\left(\|\sqrt\rho\dot u\|_{L^2}
 +\left(\int\rho\theta^j\,dx\right)^{1/j}\right)\\
 &\leq C(j)\sqrt{\log(\mathrm e+t)}(1+E_1)^{1/2}.
\end{aligned}
\end{equation}

We now apply Lemma~\ref{pre:mass} with $h=\frac{\mathcal W}{S}$.
By \eqref{eq:w-mass}, we have
\begin{equation*}
 \int h\,dx=\frac1S\int\mathcal W\,dx\leq C.
\end{equation*}
Furthermore, it follows from \eqref{eq:spatial-moment-1}
and \eqref{eq:spatial-moment-2} with $j=4$ that
\begin{equation*}
\begin{aligned}
 A_h
 &=\mathrm e+\int\left(h^2+\langle x\rangle^{2\eta}h\right)dx\\
 &=\mathrm e+\frac{1}{S^2}\|\mathcal W^{1/2}\|_{L^4}^4
 +\frac1S\int\langle x\rangle^{2\eta}\mathcal W\,dx\\
 &\leq\mathrm e+\frac{C}{S^2}\log^2(\mathrm e+t)(1+E_1)^2
 +\frac{C}{S}(1+t)^{4\eta}(1+E_1).
\end{aligned}
\end{equation*}
Recalling the definition of $\Lambda$ in \eqref{eq:W-notation}
and using \eqref{v4:moment-1}, we have
\begin{equation*}
\begin{aligned}
 A_h+\int\rho\langle x\rangle^\sigma\,dx
 &\leq C(1+t)^2(1+S^{-1})^2(1+E_1)^2\\
 &\leq C\left(\mathrm e+t+S^{-1}+\sqrt{E_1}\right)^8
 =C\mathrm e^{8\Lambda}.
\end{aligned}
\end{equation*}
Consequently, applying \eqref{mass-abstract} with $s=2$,
we obtain
\begin{equation*}
\begin{aligned}
 \int\mathcal W|f-\langle f\rangle_\rho|^2\,dx
 &=S\int h|f-\langle f\rangle_\rho|^2\,dx\\
 &\leq CS\log\left(A_h+
 \int\rho\langle x\rangle^\sigma\,dx\right)
 \|\nabla f\|_{L^2}^2\\
 &\leq CS\Lambda\|\nabla f\|_{L^2}^2,
\end{aligned}
\end{equation*}
which proves \eqref{eq:weighted-product}.
Clearly, the same argument applies to any nonnegative weight
satisfying \eqref{eq:w-mass}, \eqref{eq:spatial-moment-1}
and \eqref{eq:spatial-moment-2} with $j=4$.

Finally, multiplying $(\ref{fns})_3$ by $2(\theta-m)$,
integrating by parts over $\mathbb R^2$, and noting that
\begin{equation*}
 \int\rho(\theta-m)\,dx=0,\quad
 |Q|+|P\div u|
 \leq C\left(|\nabla u|^2+\nu(\div u)^2
 +\frac1\nu P^2\right)=C\mathcal W,
\end{equation*}
we deduce from \eqref{eq:w-mass}, \eqref{eq:weighted-product}
and Young's inequality that
\begin{equation*}
\begin{aligned}
 \frac{d}{dt}J+2\|\nabla\theta\|_{L^2}^2
 &=2\int(\theta-m)(Q-P\div u)\,dx
\leq C\int\mathcal W|\theta-m|\,dx\\
 &\leq C\left(\int\mathcal W\,dx\right)^{1/2}
 \left(\int\mathcal W|\theta-m|^2\,dx\right)^{1/2}\\
 &\leq CS\sqrt\Lambda\|\nabla\theta\|_{L^2}\\
 &\leq\frac12\|\nabla\theta\|_{L^2}^2+CS^2\Lambda.
\end{aligned}
\end{equation*}
Noting that
\begin{equation*}
\begin{aligned}
 \Lambda
\leq\log\left(\mathrm e+t+S+S^{-1}\right)
 +\log\left(1+\frac{\sqrt{E_1}}{S}\right)
\leq\log\left(\mathrm e+t+S+S^{-1}\right)
 +\frac{\sqrt{E_1}}{S},
\end{aligned}
\end{equation*}
we obtain, for any $\varepsilon>0$,
\begin{equation*}
\begin{aligned}
 CS^2\Lambda
 &\leq CS^2\log\left(\mathrm e+t+S+S^{-1}\right)
 +CS\sqrt{E_1}\\
 &\leq\varepsilon\|\sqrt\rho\dot u\|_{L^2}^2
 +\frac12\|\nabla\theta\|_{L^2}^2
 +C_\varepsilon S^2\log\left(\mathrm e+t+S+S^{-1}\right).
\end{aligned}
\end{equation*}
Combining the above two estimates yields
\begin{equation}\label{eq:J-diff}
 \frac{d}{dt}J+\|\nabla\theta\|_{L^2}^2
 \leq\varepsilon\|\sqrt\rho\dot u\|_{L^2}^2
 +C_\varepsilon S^2\log\left(\mathrm e+t+S+S^{-1}\right).
\end{equation}

Moreover, integrating $(\ref{fns})_3$ over $\mathbb R^2$
and using \eqref{eq:w-mass}, we have
\begin{equation*}
 M|m'|
 =\left|\int(Q-P\div u)\,dx\right|
 \leq C\int\mathcal W\,dx\leq CS.
\end{equation*}
Since $0\leq m\leq\theta_\infty$ and
$\|\sqrt\rho\theta\|_{L^2}^2=J+Mm^2$, we obtain
\begin{equation}\label{eq:gamma-diff}
\begin{aligned}
 \frac{d}{dt}\|\sqrt\rho\theta\|_{L^2}^2
 +\|\nabla\theta\|_{L^2}^2
=\frac{d}{dt}J+2Mmm'+\|\nabla\theta\|_{L^2}^2
\leq CS+CS^2\Lambda.
\end{aligned}
\end{equation}

On the other hand, by \eqref{v4:barrier},
\eqref{eq:low-notation} and \eqref{eq:w-mass}, we have
\begin{equation*}
 r(t)\leq\frac{C\nu}{\nu+t},\quad
 A\leq S,\quad S^{-1}\leq\nu+t,\quad
 \|\nabla u\|_{L^2}^2\leq CS.
\end{equation*}
Consequently, it follows from \eqref{v4:A} that
\begin{equation*}
 \frac{d}{dt}A+\|\sqrt\rho\dot u\|_{L^2}^2
 \leq\frac{C\nu}{\nu+t}S^2
 +\frac{C}{\nu(\nu+t)}\|\nabla\theta\|_{L^2}^2.
\end{equation*}
Dividing \eqref{eq:J-diff} by $\nu+t$, adding the resulting
inequality to the above one, and noting that
\begin{equation*}
 \frac{d}{dt}S
 =\frac{d}{dt}A+\frac{1}{\nu+t}\frac{d}{dt}J
 -\frac{1+J}{(\nu+t)^2},
\end{equation*}
we obtain, for $\nu$ sufficiently large,
\begin{equation*}
\begin{aligned}
\frac{d}{dt}S+c\left(\|\sqrt\rho\dot u\|_{L^2}^2
 +\frac{1}{\nu+t}\|\nabla\theta\|_{L^2}^2\right)
 &\leq\frac{C\nu}{\nu+t}S^2
 +\frac{C}{\nu+t}S^2\log\left(\mathrm e+t+S+S^{-1}\right)\\
 &\leq\frac{C\nu}{\nu+t}S^2
 \left(1+\frac{\log(B+S)}{\nu}\right),
\end{aligned}
\end{equation*}
which gives \eqref{eq:low-diff} and completes the proof of
Lemma~\ref{lem:variance}.
\end{proof}

We next estimate the material derivative of the velocity.
For simplicity, we denote
\begin{equation*}
 b_1\triangleq D_t(\div u)+(\div u)^2,\quad
 S_1\triangleq2\nabla u^1\cdot\nabla^\perp u^2,\quad
 E_u(t)\triangleq\frac12\|\sqrt\rho\dot u\|_{L^2}^2
 +\int GS_1\,dx.
\end{equation*}

\begin{lemma}\label{vac:mat1}
There exist positive constants $c$ and $C$ such that
\begin{equation}\label{v4:hdotu}
\begin{aligned}
\frac{d}{dt}E_u+c\left(\|\nabla\dot u\|_{L^2}^2
 +\nu\|b_1\|_{L^2}^2\right)
 &\leq\frac{C}{\nu}\|\rho\|_{L^\infty}
 \|\sqrt\rho\dot\theta\|_{L^2}^2
 +C\|\nabla G\|_{L^2}^2\|\nabla u\|_{L^2}^2\\
 &\quad+C\|\nabla u\|_{L^4}^4
 +\frac{C}{\nu}\|G\div u\|_{L^2}^2.
\end{aligned}
\end{equation}
\end{lemma}

\begin{proof}
First, applying the operator
$\dot u^j[\partial_t+\div(u\,\cdot)]$ to (\ref{cp31}),
summing with respect to $j$, and integrating by parts over
$\mathbb R^2$, we obtain
\begin{equation*}
\begin{aligned}
 \frac12\frac{d}{dt}\int\rho|\dot u|^2\,dx
 &=\int\left(\dot u\cdot\nabla G_t
 -u\cdot\nabla\dot u^j\partial_jG\right)dx\\
 &\quad+\mu\int\left(\dot u\cdot\nabla^\perp\omega_t
 -(u\cdot\nabla\dot u)\cdot\nabla^\perp\omega\right)dx\\
 &\triangleq I_1+I_2.
\end{aligned}
\end{equation*}

Integration by parts yields
\begin{equation*}
\begin{aligned}
 I_1
 &=-\int G_t\div\dot u\,dx
 +\int G\div(u\cdot\nabla\dot u)\,dx\\
 &=-\int G_t\div\dot u\,dx
 +\int G\left(u\cdot\nabla\div\dot u
 +\partial_i u^j\partial_j\dot u^i\right)dx\\
 &=-\int\dot G\div\dot u\,dx
 +\int G\left(\partial_i u^j\partial_j\dot u^i
 -\div u\div\dot u\right)dx\\
 &=-\int\dot G\div\dot u\,dx
+\int G\left(\nabla\dot u^1\cdot\nabla^\perp u^2
 +\nabla u^1\cdot\nabla^\perp\dot u^2\right)dx,
\end{aligned}
\end{equation*}
where we have used the identity
\begin{equation*}
 \partial_i u^j\partial_j\dot u^i
 =\div u\div\dot u
 +\nabla\dot u^1\cdot\nabla^\perp u^2
 +\nabla u^1\cdot\nabla^\perp\dot u^2.
\end{equation*}

We now estimate the first term in the last equality.
Noting that
\begin{equation*}
\begin{aligned}
 \div\dot u
 &=D_t(\div u)+\partial_i u^j\partial_j u^i\\
 &=D_t(\div u)+(\div u)^2
 +2\nabla u^1\cdot\nabla^\perp u^2
=b_1+S_1
\end{aligned}
\end{equation*}
and
\begin{equation*}
\begin{aligned}
 \dot G+G\div u
=\nu\left(D_t(\div u)+(\div u)^2\right)
 -(\dot P+P\div u)
=\nu b_1-R\rho\dot\theta,
\end{aligned}
\end{equation*}
we obtain
\begin{equation*}
\begin{aligned}
 -\int\dot G\div\dot u\,dx
 &=-\int\dot G b_1\,dx-\int\dot G S_1\,dx\\
 &=-\nu\|b_1\|_{L^2}^2
 +\int(R\rho\dot\theta+G\div u)b_1\,dx
 -\int\dot G S_1\,dx.
\end{aligned}
\end{equation*}
Moreover, integrating by parts gives
\begin{equation*}
 -\int\dot G S_1\,dx
 =-\frac{d}{dt}\int GS_1\,dx
 +\int G(\dot S_1+S_1\div u)\,dx.
\end{equation*}
Since
\begin{equation*}
 D_t(\partial_i u^j)
 =\partial_i\dot u^j-\partial_i u^k\partial_k u^j,
\end{equation*}
a direct calculation shows that
\begin{equation*}
\begin{aligned}
 \frac12\dot S_1
 &=D_t(\nabla u^1\cdot\nabla^\perp u^2)\\
 &=\nabla\dot u^1\cdot\nabla^\perp u^2
 +\nabla u^1\cdot\nabla^\perp\dot u^2
 -\div u\,\nabla u^1\cdot\nabla^\perp u^2.
\end{aligned}
\end{equation*}
Consequently,
\begin{equation*}
 \dot S_1+S_1\div u
 =2\left(\nabla\dot u^1\cdot\nabla^\perp u^2
 +\nabla u^1\cdot\nabla^\perp\dot u^2\right).
\end{equation*}
Combining the above equalities, we arrive at
\begin{equation*}
\begin{aligned}
 I_1
 &=-\nu\|b_1\|_{L^2}^2
 -\frac{d}{dt}\int GS_1\,dx
 +\int(R\rho\dot\theta+G\div u)b_1\,dx\\
 &\quad+3\int G\left(\nabla\dot u^1\cdot\nabla^\perp u^2
 +\nabla u^1\cdot\nabla^\perp\dot u^2\right)dx.
\end{aligned}
\end{equation*}

On the other hand, integrating by parts and using
$\curl\dot u=\dot\omega+\omega\div u$, we have
\begin{equation*}
\begin{aligned}
 I_2
 &=-\mu\int\omega_t\curl\dot u\,dx
 +\mu\int\omega\curl(u\cdot\nabla\dot u)\,dx\\
 &=-\mu\int(\dot\omega+\omega\div u)\curl\dot u\,dx
+\mu\int\omega\left(
 \partial_1u\cdot\nabla\dot u^2
 -\partial_2u\cdot\nabla\dot u^1\right)dx\\
 &=-\mu\|\curl\dot u\|_{L^2}^2
 +\mu\int\omega\nabla^\perp u^j\cdot\partial_j\dot u\,dx.
\end{aligned}
\end{equation*}
Substituting the above expressions for $I_1$ and $I_2$ into
the equality for $\|\sqrt\rho\dot u\|_{L^2}^2$, we obtain
\begin{equation}\label{v4:lim-acc}
\begin{aligned}
\frac{d}{dt}E_u+\nu\|b_1\|_{L^2}^2
 +\mu\|\curl\dot u\|_{L^2}^2
 &=\int(R\rho\dot\theta+G\div u)b_1\,dx
 +\mu\int\omega\nabla^\perp u^j\cdot\partial_j\dot u\,dx\\
 &\quad+3\int G\left(\nabla\dot u^1\cdot\nabla^\perp u^2
 +\nabla u^1\cdot\nabla^\perp\dot u^2\right)dx.
\end{aligned}
\end{equation}

By H\"older's and Young's inequalities, we have
\begin{equation*}
\begin{aligned}
\left|\int(R\rho\dot\theta+G\div u)b_1\,dx\right|
 &\leq C\left(\|\rho\|_{L^\infty}^{1/2}
 \|\sqrt\rho\dot\theta\|_{L^2}
 +\|G\div u\|_{L^2}\right)\|b_1\|_{L^2}\\
 &\leq\frac{\nu}{2}\|b_1\|_{L^2}^2
 +\frac{C}{\nu}\|\rho\|_{L^\infty}
 \|\sqrt\rho\dot\theta\|_{L^2}^2
 +\frac{C}{\nu}\|G\div u\|_{L^2}^2,
\end{aligned}
\end{equation*}
and
\begin{equation*}
\begin{aligned}
 \mu\left|\int\omega\nabla^\perp u^j
 \cdot\partial_j\dot u\,dx\right|
 &\leq C\|\nabla u\|_{L^4}^2\|\nabla\dot u\|_{L^2}\\
 &\leq\varepsilon\|\nabla\dot u\|_{L^2}^2
 +C(\varepsilon)\|\nabla u\|_{L^4}^4.
\end{aligned}
\end{equation*}
Moreover, by the same arguments as those used in the proof of
Lemma~\ref{v4:joint-lemma}, we obtain
\begin{equation*}
\begin{aligned}
3\left|\int G\left(
 \nabla\dot u^1\cdot\nabla^\perp u^2
 +\nabla u^1\cdot\nabla^\perp\dot u^2\right)dx\right|
 &\leq C\|\nabla G\|_{L^2}
 \|\nabla u\|_{L^2}\|\nabla\dot u\|_{L^2}\\
 &\leq\varepsilon\|\nabla\dot u\|_{L^2}^2
 +C(\varepsilon)\|\nabla G\|_{L^2}^2\|\nabla u\|_{L^2}^2.
\end{aligned}
\end{equation*}
Substituting the above three estimates into \eqref{v4:lim-acc}
yields
\begin{equation*}
\begin{aligned}
\frac{d}{dt}E_u+\frac{\nu}{2}\|b_1\|_{L^2}^2
 +\mu\|\curl\dot u\|_{L^2}^2
 &\leq2\varepsilon\|\nabla\dot u\|_{L^2}^2
 +\frac{C}{\nu}\|\rho\|_{L^\infty}
 \|\sqrt\rho\dot\theta\|_{L^2}^2
 +\frac{C}{\nu}\|G\div u\|_{L^2}^2\\
 &\quad+C(\varepsilon)\left(\|\nabla u\|_{L^4}^4
 +\|\nabla G\|_{L^2}^2\|\nabla u\|_{L^2}^2\right).
\end{aligned}
\end{equation*}
Finally, since $\div\dot u=b_1+S_1$, we have
\begin{equation*}
\begin{aligned}
 \|\nabla\dot u\|_{L^2}^2
=\|\div\dot u\|_{L^2}^2+\|\curl\dot u\|_{L^2}^2
\leq2\|b_1\|_{L^2}^2+\|\curl\dot u\|_{L^2}^2
 +C\|\nabla u\|_{L^4}^4.
\end{aligned}
\end{equation*}
Choosing $\varepsilon$ sufficiently small and combining the
above two estimates, we obtain \eqref{v4:hdotu}.
This completes the proof of Lemma~\ref{vac:mat1}.
\end{proof}

We next estimate the gradient and the material derivative
of the temperature. For simplicity, we denote
\begin{equation*}
\begin{aligned}
 \mathcal E_1(t) \triangleq E_u+\frac12\|\nabla\theta\|_{L^2}^2
 -\int\theta Q\,dx,\quad
 \mathcal D_1(t) \triangleq\|\nabla\dot u\|_{L^2}^2
 +\nu\|D_t(\div u)\|_{L^2}^2
 +\|\sqrt\rho\dot\theta\|_{L^2}^2,
\end{aligned}
\end{equation*}
and
\begin{equation*}
\begin{aligned}
 \mathcal R(t) \triangleq\|\mathcal W\|_{L^2}^2
 +\|\nabla u\|_{L^2}^2\|\nabla\theta\|_{L^2}^2
 +\int\mathcal W\theta^2\,dx.
\end{aligned}
\end{equation*}

\begin{lemma}\label{vac:gradtheta}\label{vac:mat2}
There exist positive constants $c$ and $C$ such that
\begin{equation}\label{v4:hheat}
 \|\nabla^2\theta\|_{L^2}
 \leq C\left(\|\sqrt\rho\dot\theta\|_{L^2}
 +\|\mathcal W\|_{L^2}\right),
\end{equation}
\begin{equation}\label{eq:high-diff}
 \frac{d}{dt}\mathcal E_1+c\mathcal D_1
 \leq CSE_1+C\mathcal R,
\end{equation}
and
\begin{equation}\label{eq:thermal-diff}
\begin{aligned}
\frac{d}{dt}\|\sqrt\rho\dot\theta\|_{L^2}^2
 +c\|\nabla\dot\theta\|_{L^2}^2
\leq C(1+S\Lambda)
 \left(\mathcal D_1+\|\mathcal W\|_{L^2}^2\right)
 +C\|\mathcal W\|_{L^2}^2\|\nabla\theta\|_{L^2}^2,
\end{aligned}
\end{equation}
provided that $\nu$ is sufficiently large.
\end{lemma}

\begin{proof}
First, noting that
\begin{equation*}
 |Q|+|P\div u|
 \leq C\left(|\nabla u|^2+\nu(\div u)^2
 +\frac1\nu P^2\right)=C\mathcal W,
\end{equation*}
we deduce from $(\ref{fns})_3$, \eqref{v4:bootstrap}
and the standard elliptic estimates that
\begin{equation*}
\begin{aligned}
 \|\nabla^2\theta\|_{L^2}
\leq C\|\Delta\theta\|_{L^2}
 &\leq C\left(\|\rho\dot\theta\|_{L^2}
 +\|Q\|_{L^2}+\|P\div u\|_{L^2}\right)\\
 &\leq C\left(\|\sqrt\rho\dot\theta\|_{L^2}
 +\|\mathcal W\|_{L^2}\right),
\end{aligned}
\end{equation*}
which gives \eqref{v4:hheat}.

Next, since
\begin{equation*}
 Q=2\mu|D(u)|^2+\lambda(\div u)^2,\quad
 D_t(\partial_i u^j)
 =\partial_i\dot u^j-\partial_i u^k\partial_k u^j,
\end{equation*}
a direct calculation gives
\begin{equation*}
\begin{aligned}
 \dot Q+Q\div u
 &=2\mu(\partial_i u^j+\partial_j u^i)
 \left(\partial_i\dot u^j-\partial_i u^k\partial_k u^j\right)\\
 &\quad+2\lambda\div u\,D_t(\div u)+Q\div u.
\end{aligned}
\end{equation*}
Recalling the definition of $\mathcal W$ in
\eqref{eq:W-notation}, we have
\begin{equation*}
 |\nabla u|+\sqrt\nu|\div u|+\frac{P}{\sqrt\nu}
 \leq C\mathcal W^{1/2}.
\end{equation*}
Consequently,
\begin{equation*}
\begin{aligned}
 |\dot Q+Q\div u|
 &\leq C|\nabla u|\left(|\nabla\dot u|+|\nabla u|^2\right)
 +C\nu|\div u||D_t(\div u)|+C\mathcal W|\div u|\\
 &\leq C\mathcal W^{1/2}
 \left(|\nabla\dot u|+\sqrt\nu|D_t(\div u)|+\mathcal W\right).
\end{aligned}
\end{equation*}
This, together with \eqref{v4:bootstrap} and H\"older's
inequality, yields, for any $f\in D^{1,2}$,
\begin{equation}\label{eq:heat-product}
\begin{aligned}
 &\int|f|\left(|\dot Q+Q\div u|
 +P|D_t(\div u)|+R\rho|\dot\theta\div u|\right)dx\\
 &\leq C\int\mathcal W^{1/2}|f|
 \left(|\nabla\dot u|+\sqrt\nu|D_t(\div u)|
 +\sqrt\rho|\dot\theta|+\mathcal W\right)dx\\
 &\leq C\|\mathcal W^{1/2}f\|_{L^2}
 \left(\mathcal D_1^{1/2}+\|\mathcal W\|_{L^2}\right).
\end{aligned}
\end{equation}

Multiplying $(\ref{fns})_3$ by $\dot\theta$ and integrating
over $\mathbb R^2$, we obtain
\begin{equation*}
 \int\rho|\dot\theta|^2\,dx
 =\int\Delta\theta\dot\theta\,dx
 +\int Q\dot\theta\,dx
 -\int P\div u\dot\theta\,dx.
\end{equation*}
Integration by parts gives
\begin{equation*}
\begin{aligned}
 \int\Delta\theta\dot\theta\,dx
 &=-\int\nabla\theta\cdot\nabla
 (\theta_t+u\cdot\nabla\theta)\,dx\\
 &=-\frac12\frac{d}{dt}\|\nabla\theta\|_{L^2}^2
 -\frac12\int u\cdot\nabla|\nabla\theta|^2\,dx
 -\int\partial_i\theta\partial_i u^j\partial_j\theta\,dx\\
 &=-\frac12\frac{d}{dt}\|\nabla\theta\|_{L^2}^2
 +\frac12\int\div u|\nabla\theta|^2\,dx
 -\int\partial_i\theta\partial_i u^j\partial_j\theta\,dx\\
 &\leq-\frac12\frac{d}{dt}\|\nabla\theta\|_{L^2}^2
 +C\|\nabla u\|_{L^2}\|\nabla\theta\|_{L^4}^2.
\end{aligned}
\end{equation*}
By the Gagliardo--Nirenberg inequality and \eqref{v4:hheat},
we have
\begin{equation*}
\begin{aligned}
 \|\nabla u\|_{L^2}\|\nabla\theta\|_{L^4}^2
 &\leq C\|\nabla u\|_{L^2}\|\nabla\theta\|_{L^2}
 \|\nabla^2\theta\|_{L^2}\\
 &\leq C\|\nabla u\|_{L^2}\|\nabla\theta\|_{L^2}
 \left(\|\sqrt\rho\dot\theta\|_{L^2}
 +\|\mathcal W\|_{L^2}\right).
\end{aligned}
\end{equation*}

On the other hand, integrating by parts and using
$P=R\rho\theta$ and \eqref{eq:heat-product} with $f=\theta$,
we obtain
\begin{equation*}
\begin{aligned}
 &\int Q\dot\theta\,dx-\int P\div u\dot\theta\,dx\\
 &=\frac{d}{dt}\int\theta Q\,dx
 -\int\theta\left(\dot Q+Q\div u
 +R\rho\dot\theta\div u\right)dx\\
 &\leq\frac{d}{dt}\int\theta Q\,dx
 +C\|\mathcal W^{1/2}\theta\|_{L^2}
 \left(\mathcal D_1^{1/2}+\|\mathcal W\|_{L^2}\right).
\end{aligned}
\end{equation*}
Combining the above estimates and applying Young's inequality,
we arrive at
\begin{equation*}
\begin{aligned}
 &\frac{d}{dt}\left(\frac12\|\nabla\theta\|_{L^2}^2
 -\int\theta Q\,dx\right)
 +\|\sqrt\rho\dot\theta\|_{L^2}^2\\
 &\leq C\left(\|\nabla u\|_{L^2}\|\nabla\theta\|_{L^2}
 +\|\mathcal W^{1/2}\theta\|_{L^2}\right)
 \left(\mathcal D_1^{1/2}+\|\mathcal W\|_{L^2}\right)\\
 &\leq C\mathcal R^{1/2}
 \left(\mathcal D_1^{1/2}+\mathcal R^{1/2}\right)\\
 &\leq\varepsilon\mathcal D_1+C(\varepsilon)\mathcal R.
\end{aligned}
\end{equation*}
Thus, for any $0<\varepsilon\leq1/2$, we have
\begin{equation}\label{v4:htest}
\begin{aligned}
\frac{d}{dt}\left(\frac12\|\nabla\theta\|_{L^2}^2
 -\int\theta Q\,dx\right)
 +\frac12\|\sqrt\rho\dot\theta\|_{L^2}^2
\leq\varepsilon\left(\|\nabla\dot u\|_{L^2}^2
 +\nu\|D_t(\div u)\|_{L^2}^2\right)
 +C(\varepsilon)\mathcal R.
\end{aligned}
\end{equation}

Moreover, recalling that $G=\nu\div u-P$ and
$b_1=D_t(\div u)+(\div u)^2$, we have
\begin{equation*}
 |G\div u|
 \leq\nu(\div u)^2+P|\div u|
 \leq C\mathcal W,
\end{equation*}
and
\begin{equation*}
 \nu|D_t(\div u)|^2
 \leq2\nu|b_1|^2+2\nu(\div u)^4
 \leq2\nu|b_1|^2+\frac2\nu\mathcal W^2.
\end{equation*}
It then follows from \eqref{v4:hdotu}, \eqref{v4:flux-grad},
\eqref{v4:bootstrap} and \eqref{eq:w-mass} that
\begin{equation*}
\begin{aligned}
\frac{d}{dt}E_u+c\left(\|\nabla\dot u\|_{L^2}^2
 +\nu\|D_t(\div u)\|_{L^2}^2\right)
 &\leq\frac{C}{\nu}\|\sqrt\rho\dot\theta\|_{L^2}^2
 +C\|\sqrt\rho\dot u\|_{L^2}^2\|\nabla u\|_{L^2}^2
 +C\|\mathcal W\|_{L^2}^2\\
 &\leq\frac{C}{\nu}\|\sqrt\rho\dot\theta\|_{L^2}^2
 +CSE_1+C\mathcal R.
\end{aligned}
\end{equation*}
Adding \eqref{v4:htest} to the above inequality and choosing
$\varepsilon$ sufficiently small and $\nu$ sufficiently large,
we obtain \eqref{eq:high-diff}.

For later use, by the same arguments as those used in the
proof of Lemma~\ref{v4:joint-lemma}, \eqref{eq:w-mass}
and Young's inequality, we have
\begin{equation}\label{eq:cross}
\begin{aligned}
\left|\mathcal E_1-\frac12E_1\right|
 &\leq\left|\int GS_1\,dx\right|
 +\left|\int\theta Q\,dx\right|\\
 &\leq C\|\nabla G\|_{L^2}\|\nabla u\|_{L^2}^2
 +C\left(\int\mathcal W\,dx\right)^{1/2}
 \left(\int\mathcal W\theta^2\,dx\right)^{1/2}\\
 &\leq CS\|\sqrt\rho\dot u\|_{L^2}
 +CS^{1/2}\mathcal R^{1/2}\\
 &\leq\varepsilon\|\sqrt\rho\dot u\|_{L^2}^2
 +C(\varepsilon)S^2+CS^{1/2}\mathcal R^{1/2}.
\end{aligned}
\end{equation}

Finally, we prove \eqref{eq:thermal-diff}.
Applying the operator $\partial_t+\div(u\,\cdot)$ to
$(\ref{fns})_3$ and using $(\ref{fns})_1$, we obtain
\begin{equation}\label{eq:mat-heat}
\begin{aligned}
 \rho D_t\dot\theta-\Delta\dot\theta
 &=\partial_i\left(\div u\partial_i\theta
 -(\partial_i u^j+\partial_j u^i)\partial_j\theta\right)\\
 &\quad+\dot Q+Q\div u
 -P D_t(\div u)-R\rho\dot\theta\div u,
\end{aligned}
\end{equation}
where we have used the identities
\begin{equation*}
\begin{aligned}
 (\Delta\theta)_t+\div(u\Delta\theta)
 &=\Delta\dot\theta+\partial_i\left(
 \div u\partial_i\theta
 -(\partial_i u^j+\partial_j u^i)\partial_j\theta\right),
\end{aligned}
\end{equation*}
and
\begin{equation*}
 (P\div u)_t+\div(Pu\div u)
 =P D_t(\div u)+R\rho\dot\theta\div u.
\end{equation*}
Multiplying \eqref{eq:mat-heat} by $\dot\theta$,
integrating by parts over $\mathbb R^2$, and applying
\eqref{eq:heat-product} with $f=\dot\theta$, we derive
\begin{equation*}
\begin{aligned}
 &\frac12\frac{d}{dt}\|\sqrt\rho\dot\theta\|_{L^2}^2
 +\|\nabla\dot\theta\|_{L^2}^2\\
 &\leq C\int|\nabla u||\nabla\theta||\nabla\dot\theta|\,dx
+\int|\dot\theta|\left(
 |\dot Q+Q\div u|+P|D_t(\div u)|
 +R\rho|\dot\theta\div u|\right)dx\\
 &\leq C\|\nabla u\|_{L^4}\|\nabla\theta\|_{L^4}
 \|\nabla\dot\theta\|_{L^2}
+C\|\mathcal W^{1/2}\dot\theta\|_{L^2}
 \left(\mathcal D_1^{1/2}+\|\mathcal W\|_{L^2}\right).
\end{aligned}
\end{equation*}

By \eqref{v4:hheat}, the Gagliardo--Nirenberg inequality
and Young's inequality, we have
\begin{equation*}
\begin{aligned}
 \|\nabla u\|_{L^4}^2\|\nabla\theta\|_{L^4}^2
 &\leq C\|\mathcal W\|_{L^2}
 \|\nabla\theta\|_{L^2}\|\nabla^2\theta\|_{L^2}\\
 &\leq C\|\mathcal W\|_{L^2}\|\nabla\theta\|_{L^2}
 \left(\|\sqrt\rho\dot\theta\|_{L^2}
 +\|\mathcal W\|_{L^2}\right)\\
 &\leq C\|\sqrt\rho\dot\theta\|_{L^2}^2
 +C\|\mathcal W\|_{L^2}^2
 \left(1+\|\nabla\theta\|_{L^2}^2\right).
\end{aligned}
\end{equation*}
Moreover, noting that
\begin{equation*}
 |\langle\dot\theta\rangle_\rho|
 \leq\frac1M\int\rho|\dot\theta|\,dx
 \leq\frac{1}{\sqrt M}\|\sqrt\rho\dot\theta\|_{L^2},
\end{equation*}
we deduce from \eqref{eq:w-mass} and
\eqref{eq:weighted-product} that
\begin{equation*}
\begin{aligned}
 \|\mathcal W^{1/2}\dot\theta\|_{L^2}
 &\leq\|\mathcal W^{1/2}
 (\dot\theta-\langle\dot\theta\rangle_\rho)\|_{L^2}
 +\|\mathcal W^{1/2}\|_{L^2}
 |\langle\dot\theta\rangle_\rho|\\
 &\leq C\sqrt{S\Lambda}\|\nabla\dot\theta\|_{L^2}
 +C\sqrt S\|\sqrt\rho\dot\theta\|_{L^2}.
\end{aligned}
\end{equation*}
Consequently, by Young's inequality,
\begin{equation*}
\begin{aligned}
C\|\mathcal W^{1/2}\dot\theta\|_{L^2}
 \left(\mathcal D_1^{1/2}+\|\mathcal W\|_{L^2}\right)
\leq\frac14\|\nabla\dot\theta\|_{L^2}^2
 +C(1+S\Lambda)
 \left(\mathcal D_1+\|\mathcal W\|_{L^2}^2\right).
\end{aligned}
\end{equation*}
Combining the above estimates and applying Young's inequality,
we arrive at
\begin{equation*}
\begin{aligned}
\frac{d}{dt}\|\sqrt\rho\dot\theta\|_{L^2}^2
 +\|\nabla\dot\theta\|_{L^2}^2
\leq C(1+S\Lambda)
 \left(\mathcal D_1+\|\mathcal W\|_{L^2}^2\right)
 +C\|\mathcal W\|_{L^2}^2\|\nabla\theta\|_{L^2}^2,
\end{aligned}
\end{equation*}
which gives \eqref{eq:thermal-diff} and completes the proof of
Lemma~\ref{vac:gradtheta}.
\end{proof}

\subsection{Lower order estimates}\label{sec:lower}

In this subsection, we denote
\begin{equation*}
 z(t)=t+\nu^{-1},\quad
 a(t)=\frac{\nu}{\nu+t},\quad
 k(t)=z(t)a(t)^{1/4},\quad
 \mathcal L(t)=\log\big(\mathrm e+z(t)+z(t)^{-1}\big).
\end{equation*}
In particular, if $\div u_0=0$, we may take $z(t)=1+t$
in what follows.

\begin{lemma}\label{v4:integral-lemma}
For any $0\leq s\leq t\leq T$, we have
\begin{equation}\label{eq:low-tail}
 S(t)+\int_t^T\left(\|\sqrt\rho\dot u\|_{L^2}^2
 +\frac{\|\nabla\theta\|_{L^2}^2}{\nu+\tau}\right)d\tau
 \leq\frac{C}{z(t)},
\end{equation}
and
\begin{equation}\label{eq:low-int}
 \int_s^t\left(S+\|\nabla\psi\|_{L^2}^2\right)d\tau
 \leq C\left(1+\log\frac{\nu+t}{\nu+s}\right),
 \quad \psi=(1+\theta)^{5/12}.
\end{equation}
Moreover,
\begin{equation}\label{cap:weight}
 \sup_{0\leq t\leq T}(kS)(t)
 +\int_0^T k\left(\|\sqrt\rho\dot u\|_{L^2}^2
 +\frac{\|\nabla\theta\|_{L^2}^2}{\nu+t}\right)dt\leq C.
\end{equation}
\end{lemma}

\begin{proof}
First, it follows from \eqref{v4:data}, \eqref{a1a2}
and \eqref{eq:low-notation} that
\begin{equation*}
\begin{aligned}
 S(0)
=\frac1\nu\|\nu\div u_0-R\rho_0\theta_0\|_{L^2}^2
 +\mu\|\omega_0\|_{L^2}^2+\frac{1+J(0)}{\nu}
\leq C\left(1+\nu\|\div u_0\|_{L^2}^2\right),
\end{aligned}
\end{equation*}
which implies
\begin{equation}\label{eq:initial-S}
 z(0)S(0)\leq C.
\end{equation}

Next, set
\begin{equation*}
 I(t)=\int\rho\left[\theta+
 \frac65\left((1+\theta)^{5/6}-1\right)\right]dx.
\end{equation*}
Clearly, by \eqref{v4:basic},
\begin{equation*}
 0\leq I(t)\leq2\int\rho\theta\,dx\leq2M\theta_\infty.
\end{equation*}
Multiplying $(\ref{fns})_3$ by $1+(1+\theta)^{-1/6}$
and integrating by parts over $\mathbb R^2$, we obtain
\begin{equation*}
\begin{aligned}
\int\big(1+(1+\theta)^{-1/6}\big)Q\,dx
 +\frac{24}{25}\|\nabla\psi\|_{L^2}^2
=I'+\int\big(1+(1+\theta)^{-1/6}\big)P\div u\,dx,
\end{aligned}
\end{equation*}
where we have used $(\ref{fns})_1$ and
\begin{equation*}
 -\nabla(1+\theta)^{-1/6}\cdot\nabla\theta
 =\frac16(1+\theta)^{-7/6}|\nabla\theta|^2
 =\frac{24}{25}|\nabla\psi|^2.
\end{equation*}
By \eqref{v4:bootstrap}, \eqref{vac:q} and Young's inequality,
\begin{equation*}
\begin{aligned}
& \left|\int\big(1+(1+\theta)^{-1/6}\big)P\div u\,dx\right| \\
& \leq2\|P\|_{L^2}\|\div u\|_{L^2}
\leq\frac12\int Q\,dx+\frac C\nu\|P\|_{L^2}^2
\leq\frac12\int Q\,dx+\frac{C(1+J)}{\nu+t}.
\end{aligned}
\end{equation*}
This, together with $Q\geq0$ and
\begin{equation*}
 S\leq C\int Q\,dx+\frac{C(1+J)}{\nu+t},
\end{equation*}
yields
\begin{equation}\label{eq:fixed-test}
 cS+c\|\nabla\psi\|_{L^2}^2
 \leq I'+\frac{C(1+J)}{\nu+t}.
\end{equation}

To estimate the last term in \eqref{eq:fixed-test},
we deduce from \eqref{v4:basic} that
\begin{equation*}
 \int\rho\psi^{12/5}dx=\int\rho(1+\theta)dx\leq C.
\end{equation*}
Thus, it follows from H\"older's inequality and
\eqref{v4:mass-trace} with $s=12$ that
\begin{equation*}
\begin{aligned}
 J \leq\int\rho\theta^2dx
 \leq\int\rho\psi^{24/5}dx
 &\leq\left(\int\rho\psi^{12/5}dx\right)^{3/4}
 \left(\int\rho\psi^{12}dx\right)^{1/4}\\
 &\leq C\left(|\langle\psi\rangle_\rho|
 +\sqrt{\log(\mathrm e+t)}\|\nabla\psi\|_{L^2}\right)^3\\
 &\leq C_0+C\big(\log(\mathrm e+t)
 \|\nabla\psi\|_{L^2}^2\big)^{3/2}.
\end{aligned}
\end{equation*}
Consequently,
\begin{equation}\label{eq:fixed-moment}
 (J-C_0)_+^{2/3}
 \leq C\log(\mathrm e+t)\|\nabla\psi\|_{L^2}^2.
\end{equation}
Noticing that
\begin{equation*}
 J\leq(\nu+t)S,\quad
 \frac{\log^3(\mathrm e+t)}{(\nu+t)^2}
 \leq\frac{C(1+t)}{(\nu+t)^2}
 \leq\frac{Cz}{\nu},
\end{equation*}
we obtain from Young's inequality and \eqref{eq:fixed-moment}
that, for any $\varepsilon>0$,
\begin{equation*}
\begin{aligned}
 \frac{(J-C_0)_+}{\nu+t}
\leq\varepsilon
 \frac{(J-C_0)_+^{2/3}}{\log(\mathrm e+t)}
 +C(\varepsilon)\frac{\log^3(\mathrm e+t)}{(\nu+t)^4}J^2
\leq C\varepsilon\|\nabla\psi\|_{L^2}^2
 +C(\varepsilon)\frac z\nu S^2.
\end{aligned}
\end{equation*}
Substituting this into \eqref{eq:fixed-test} and choosing
$\varepsilon$ suitably small, we get
\begin{equation}\label{eq:fixed-diss}
 I'\geq cS+c\|\nabla\psi\|_{L^2}^2
 -\frac C{\nu+t}-\frac{Cz}{\nu}S^2.
\end{equation}

On the other hand, dividing \eqref{eq:low-diff} by $S$
and using $\log(B+S)\leq\log B+S/B$, we have
\begin{equation*}
\begin{aligned}
 (\log S)'
\leq\frac{C(\nu+\log(B+S))}{\nu+t}S
\leq CS+\frac{C}{(\nu+t)^2}S^2
 \leq CS+\frac{Cz}{\nu}S^2.
\end{aligned}
\end{equation*}
Let
\begin{equation*}
 H(t)=z(t)S(t)\exp\{-KI(t)\},
\end{equation*}
where $K$ is a positive constant to be determined.
Since $0\leq I\leq2M\theta_\infty$, we have
\begin{equation*}
 \mathrm e^{-2KM\theta_\infty}zS\leq H\leq zS.
\end{equation*}
It then follows from \eqref{eq:fixed-diss} that
\begin{equation*}
\begin{aligned}
 z(\log H)'
 &=1+z(\log S)'-KzI'\\
 &\leq1+\frac{CKz}{\nu+t}
 -(cK-C)zS+\frac{C(1+K)}{\nu}(zS)^2.
\end{aligned}
\end{equation*}
Choosing $K$ sufficiently large and noting that $z\leq\nu+t$,
we arrive at
\begin{equation}\label{eq:comparison}
 z(\log H)'\leq C_1-c_1H+\frac{C_2}{\nu}H^2,
\end{equation}
where $C_1$, $c_1$ and $C_2$ are positive constants
independent of $\nu$ and $T$.

By \eqref{eq:initial-S}, $H(0)\leq z(0)S(0)\leq C$.
Thus, we may choose $N$ sufficiently large, independently
of $\nu$, such that
\begin{equation*}
 H(0)<N,\quad C_1-\frac{c_1}{2}N<0.
\end{equation*}
Then, for $\nu\geq2C_2N/c_1$,
\begin{equation*}
 C_1-c_1N+\frac{C_2}{\nu}N^2
 \leq C_1-\frac{c_1}{2}N<0.
\end{equation*}
Hence, by the comparison principle, $H(t)\leq N$
for all $0\leq t\leq T$, which implies
\begin{equation}\label{eq:point-S}
 S(t)\leq\frac C{z(t)}.
\end{equation}

In view of \eqref{eq:point-S}, we have
\begin{equation*}
 \frac{Cz}{\nu}S^2\leq\frac C\nu S.
\end{equation*}
Thus, for $\nu$ sufficiently large, \eqref{eq:fixed-diss}
gives
\begin{equation*}
 cS+c\|\nabla\psi\|_{L^2}^2
 \leq I'+\frac C{\nu+t}.
\end{equation*}
Integrating the above inequality over $[s,t]$, we obtain
\eqref{eq:low-int}. Moreover, multiplying it by $a^{1/4}$
and integrating by parts, we get
\begin{equation}\label{eq:weighted-S}
\begin{aligned}
 \int_0^T a^{1/4}S\,dt
\leq C\big[a^{1/4}I\big]_0^T
 -C\int_0^T(a^{1/4})'I\,dt
 +C\int_0^T\frac{a^{1/4}}{\nu+t}\,dt
\leq C,
\end{aligned}
\end{equation}
where we have used the boundedness of $I$ and
\begin{equation*}
 (a^{1/4})'=-\frac{a^{1/4}}{4(\nu+t)},\quad
 \int_0^T\frac{a^{1/4}}{\nu+t}\,dt
 =4\big(1-a(T)^{1/4}\big)\leq4.
\end{equation*}

Finally, it follows from \eqref{eq:low-diff} and
\eqref{eq:point-S} that
\begin{equation*}
 S'+c\left(\|\sqrt\rho\dot u\|_{L^2}^2
 +\frac{\|\nabla\theta\|_{L^2}^2}{\nu+t}\right)
 \leq CS^2.
\end{equation*}
Integrating the above inequality over $[t,T]$ and using
\eqref{eq:point-S}, we obtain
\begin{equation*}
\begin{aligned}
 \int_t^T\left(\|\sqrt\rho\dot u\|_{L^2}^2
 +\frac{\|\nabla\theta\|_{L^2}^2}{\nu+\tau}\right)d\tau
 &\leq CS(t)+C\int_t^T S^2\,d\tau\\
 &\leq\frac C{z(t)}
 +C\int_t^\infty\frac{d\tau}{z(\tau)^2}
 \leq\frac C{z(t)},
\end{aligned}
\end{equation*}
which proves \eqref{eq:low-tail}.

Furthermore, multiplying the differential inequality for
$S$ by $k$ and integrating over $[0,t]$, we deduce from
\eqref{eq:initial-S}, \eqref{eq:point-S} and
\eqref{eq:weighted-S} that
\begin{equation*}
\begin{aligned}
 &k(t)S(t)+c\int_0^t k(\tau)
 \left(\|\sqrt\rho\dot u\|_{L^2}^2
 +\frac{\|\nabla\theta\|_{L^2}^2}{\nu+\tau}\right)d\tau\\
 &\leq k(0)S(0)+\int_0^t(k'S+CkS^2)\,d\tau\\
 &\leq C+C\int_0^t a^{1/4}S\,d\tau
 \leq C,
\end{aligned}
\end{equation*}
where we have used $k'\leq a^{1/4}$ and
$kS^2=a^{1/4}(zS)S\leq Ca^{1/4}S$.
This completes the proof of \eqref{cap:weight}.
\end{proof}

\begin{lemma}\label{lem:low-variance}
For $0\leq t\leq T$, we have
\begin{equation}\label{eq:variance}
 A(t)+J(t)+\int_t^T E_1\,ds\leq C\frac{\mathcal L(t)}{z(t)} .
\end{equation}
Moreover, for $0<t\leq\min\{1,T\}$,
\begin{equation}\la{vac:shorttrace}
 \int\rho\theta^2(t)dx+\int_0^t\|\nabla\theta\|_{L^2}^2ds
 \leq\int\rho_0\theta_0^2dx+C\nu^2t\log(\mathrm e+\nu/\sqrt t).
\end{equation}
\end{lemma}
\begin{proof}
First, adding \eqref{eq:J-diff} to \eqref{v4:A} and using
\eqref{eq:w-mass} and \eqref{eq:point-S}, we obtain, for
$\nu$ sufficiently large,
\begin{equation}\label{eq:sum-variance}
\begin{aligned}
 (A+J)'+cE_1
\leq CS^2\log(\mathrm e+t+S+S^{-1})
\leq\frac C{z^2}\log(\mathrm e+z+z^{-1})
 =\frac{C\mathcal L}{z^2},
\end{aligned}
\end{equation}
where we have used the fact that
$x^2\log(\mathrm e+t+x+x^{-1})$ is increasing for $x>0$.

Next, since
\begin{equation*}
 \int\rho|\theta-m|dx
 \leq2\int\rho\theta\,dx\leq2M\theta_\infty,
\end{equation*}
it follows from H\"older's inequality and
\eqref{v4:mass-trace} that, for any $2\leq p<\infty$,
\begin{equation*}
\begin{aligned}
 J^{1-\frac1p}
\leq\left(\int\rho|\theta-m|dx\right)^{1-\frac2p}
 \left(\int\rho|\theta-m|^pdx\right)^{\frac1p}
\leq C\sqrt{p+\log(\mathrm e+t)}
 \|\nabla\theta\|_{L^2}.
\end{aligned}
\end{equation*}
Taking $p=2\log(\mathrm e+J)$ and noting that
$J^{1/p}\leq\mathrm e^{1/2}$, we get
\begin{equation*}
 J\leq C\sqrt{\log(\mathrm e+t+J)}
 \|\nabla\theta\|_{L^2}.
\end{equation*}
Thus, by Young's inequality, for any $\varepsilon>0$,
\begin{equation*}
\begin{aligned}
 2zJ
 &\leq\varepsilon z^2\|\nabla\theta\|_{L^2}^2
 +C(\varepsilon)\log(\mathrm e+t+J)\\
 &\leq\varepsilon z^2\|\nabla\theta\|_{L^2}^2
 +C(\varepsilon)\big(\mathcal L+\log(1+zJ)\big)\\
 &\leq\varepsilon z^2\|\nabla\theta\|_{L^2}^2
 +C(\varepsilon)\mathcal L+zJ,
\end{aligned}
\end{equation*}
which gives
\begin{equation*}
 zJ\leq\varepsilon z^2\|\nabla\theta\|_{L^2}^2
 +C(\varepsilon)\mathcal L.
\end{equation*}

Multiplying \eqref{eq:sum-variance} by $z^2$ and using
\eqref{eq:point-S}, we obtain
\begin{equation*}
\begin{aligned}
 \frac{d}{dt}\big(z^2(A+J)\big)+cz^2E_1
\leq2z(A+J)+C\mathcal L
\leq2\varepsilon z^2\|\nabla\theta\|_{L^2}^2
 +C(\varepsilon)\mathcal L,
\end{aligned}
\end{equation*}
which, for $\varepsilon$ suitably small, yields
\begin{equation*}
 \frac{d}{dt}\big(z^2(A+J)\big)+cz^2E_1
 \leq C\mathcal L.
\end{equation*}
Noticing that
\begin{equation*}
 |z\mathcal L'|
 =\frac{|z-z^{-1}|}{\mathrm e+z+z^{-1}}\leq1,\quad
 \mathcal L\geq\log(\mathrm e+2)>1,
\end{equation*}
we have
\begin{equation*}
 (z\mathcal L)'\geq c\mathcal L,\quad
 -\left(\frac{\mathcal L}{z}\right)'
 \geq\frac{c\mathcal L}{z^2}.
\end{equation*}
Thus, integrating the above differential inequality
over $[0,t]$ and using \eqref{eq:initial-S}, we get
\begin{equation*}
\begin{aligned}
 z^2(t)(A(t)+J(t))
 &\leq z^2(0)(A(0)+J(0))
 +C\int_0^t\mathcal L(s)ds\\
& \leq Cz(0)+Cz(t)\mathcal L(t)
\leq Cz(t)\mathcal L(t).
\end{aligned}
\end{equation*}
Furthermore, integrating \eqref{eq:sum-variance} over
$[t,T]$, we obtain
\begin{equation*}
\begin{aligned}
 \int_t^T E_1\,ds
\leq C(A(t)+J(t))
 +C\int_t^T\frac{\mathcal L(s)}{z^2(s)}ds
\leq\frac{C\mathcal L(t)}{z(t)},
\end{aligned}
\end{equation*}
which proves \eqref{eq:variance}.

Finally, for $0<t\leq\min\{1,T\}$, it follows from
\eqref{eq:low-tail} that
\begin{equation*}
 \int_0^t E_1\,ds
 \leq(\nu+t)\int_0^t
 \left(\|\sqrt\rho\dot u\|_{L^2}^2
 +\frac{\|\nabla\theta\|_{L^2}^2}{\nu+s}\right)ds
 \leq C\nu^2.
\end{equation*}
Thus, noting that $S^{-1}\leq\nu+t$, we deduce from
Jensen's inequality and H\"older's inequality that
\begin{equation*}
\begin{aligned}
 \int_0^t\Lambda\,ds
 &\leq t\log\left(\mathrm e+\nu+2
 +\frac1t\int_0^t\sqrt{E_1}\,ds\right)\\
 &\leq t\log\left(\mathrm e+\nu+2
 +\left(\frac1t\int_0^t E_1\,ds\right)^{1/2}\right)\\
 &\leq Ct\log\left(\mathrm e+\frac{\nu}{\sqrt t}\right).
\end{aligned}
\end{equation*}
Integrating \eqref{eq:gamma-diff} over $[0,t]$ and using
\eqref{eq:point-S}, we arrive at
\begin{equation*}
\begin{aligned}
\|\sqrt\rho\theta(t)\|_{L^2}^2
 +\int_0^t\|\nabla\theta\|_{L^2}^2ds
 &\leq\|\sqrt{\rho_0}\theta_0\|_{L^2}^2
 +C\int_0^t(S+S^2\Lambda)ds\\
 &\leq\|\sqrt{\rho_0}\theta_0\|_{L^2}^2
 +C\nu t+C\nu^2\int_0^t\Lambda\,ds\\
 &\leq\|\sqrt{\rho_0}\theta_0\|_{L^2}^2
 +C\nu^2t\log\left(\mathrm e+\frac{\nu}{\sqrt t}\right),
\end{aligned}
\end{equation*}
which gives \eqref{vac:shorttrace} and completes the proof.
\end{proof}

\subsection{Time-weighted estimates}\label{sec:weighted}

In this subsection, for any $0\leq s<T$, we denote
\begin{equation*}
 I_s=(s,\min\{s+1,T\}],\quad
 \zeta=t-s,\quad z_s=z(s),\quad
 \mathcal L_s=\mathcal L(s).
\end{equation*}

\begin{lemma}\label{lem:uni-first}
For any $0\leq s<T$, we have
\begin{equation}\label{eq:uni-first}
 \sup_{t\in I_s}\zeta E_1(t)
 +\int_{I_s}\zeta\left(\mathcal D_1
 +\|\nabla^2\theta\|_{L^2}^2\right)dt
 \leq\frac{C\mathcal L_s^2}{z_s}.
\end{equation}
\end{lemma}

\begin{proof}
First, it follows from \eqref{v4:basic}, \eqref{eq:w-mass}
and \eqref{eq:weighted-product} that
\begin{equation*}
\begin{aligned}
 \int\mathcal W\theta^2dx
\leq2\int\mathcal W|\theta-m|^2dx
 +2m^2\int\mathcal Wdx
\leq CS\left(1+\Lambda\|\nabla\theta\|_{L^2}^2\right).
\end{aligned}
\end{equation*}
Using \eqref{v4:flux-grad}
and the Gagliardo--Nirenberg inequality, we arrive at
\begin{equation}\label{eq:four-product}
\begin{aligned}
 \|\mathcal W\|_{L^2}^2
 &\leq C\|\omega\|_{L^4}^4
 +\frac C{\nu^2}\left(\|G\|_{L^4}^4+\|P\|_{L^4}^4\right)\\
 &\leq C\|\omega\|_{L^2}^2\|\nabla\omega\|_{L^2}^2
 +\frac C{\nu^2}\|G\|_{L^2}^2\|\nabla G\|_{L^2}^2
 +\frac C\nu\int\mathcal W\theta^2dx\\
 &\leq CS\|\sqrt\rho\dot u\|_{L^2}^2
 +\frac{CS}{\nu}\left(1+\Lambda\|\nabla\theta\|_{L^2}^2\right).
\end{aligned}
\end{equation}
This, together with \eqref{eq:w-mass}, gives
\begin{equation*}
 SE_1+\mathcal R\leq CS(1+\Lambda E_1).
\end{equation*}
Thus, by \eqref{eq:high-diff}, we have
\begin{equation*}
 \mathcal E_1'+c\mathcal D_1
 \leq CS(1+\Lambda E_1).
\end{equation*}

Next, we estimate the terms involving $\Lambda$.
Since for $t\in I_s$,
\begin{equation*}
 z=z_s+\zeta,\quad 0<\zeta\leq1,\quad t\leq z_s+1,
\end{equation*}
it follows from $\log(1+x)\leq x$ for $x\geq0$ that
\begin{equation*}
\begin{aligned}
 \Lambda
=\log\left(\mathrm e+t+S^{-1}+\sqrt{E_1}\right)
& \leq\mathcal L_s+
 \log\left(1+\frac{1+S^{-1}+\sqrt{E_1}}
 {\mathrm e+z_s+z_s^{-1}}\right)\\
 &\leq\mathcal L_s+
 \frac{1+S^{-1}+\sqrt{E_1}}
 {\mathrm e+z_s+z_s^{-1}}.
\end{aligned}
\end{equation*}
Multiplying the above inequality by $zS$ and using
\eqref{eq:point-S}, we obtain
\begin{equation*}
 zS\Lambda
 \leq C\mathcal L_s+
 \frac{Cz_s}{1+z_s}\sqrt{E_1}.
\end{equation*}
Consequently, noticing that
\begin{equation*}
 \frac{\zeta}{z}=\frac{\zeta}{z_s+\zeta}
 \leq\frac1{1+z_s},\quad
 \frac{\zeta z_s}{z}
 \leq\frac12\sqrt{\zeta z_s},
\end{equation*}
we get
\begin{equation}\label{eq:log-control}
 \zeta S\Lambda
 \leq\frac C{1+z_s}
 \left(\mathcal L_s+\sqrt{z_s\zeta E_1}\right).
\end{equation}
Moreover, by \eqref{eq:point-S} and Young's inequality,
for any $\varepsilon>0$,
\begin{equation*}
\begin{aligned}
 S^2\Lambda
\leq\frac{C\mathcal L_s}{z^2}
 +\frac{Cz_s}{z^2(1+z_s)}\sqrt{E_1}
\leq\frac{C\mathcal L_s}{z^2}
 +\frac C z\sqrt{E_1}
\leq\varepsilon E_1
 +\frac{C(\varepsilon)\mathcal L_s}{z^2}.
\end{aligned}
\end{equation*}
This, together with \eqref{eq:cross} and Young's inequality,
yields
\begin{equation}\label{eq:uni-cross}
\begin{aligned}
 \left|\mathcal E_1-\frac12E_1\right|
 &\leq CS\|\sqrt\rho\dot u\|_{L^2}
 +CS\left(1+\sqrt\Lambda\|\nabla\theta\|_{L^2}\right)\\
 &\leq\frac18E_1+CS+CS^2\Lambda
\leq\frac14E_1+C\left(S+\frac{\mathcal L_s}{z^2}\right).
\end{aligned}
\end{equation}

Multiplying the differential inequality for $\mathcal E_1$
by $\zeta$ and using \eqref{eq:uni-cross}, we have
\begin{equation*}
\begin{aligned}
 \frac{d}{dt}(\zeta\mathcal E_1)+c\zeta\mathcal D_1
\leq\mathcal E_1+C\zeta S(1+\Lambda E_1)
\leq C(1+\zeta S\Lambda)E_1
 +C\left(S+\frac{\mathcal L_s}{z^2}\right).
\end{aligned}
\end{equation*}
On the other hand, by \eqref{eq:point-S} and
\eqref{eq:variance},
\begin{equation*}
\begin{aligned}
\sup_{t\in I_s}\zeta
 \left(S+\frac{\mathcal L_s}{z^2}\right)
 +\int_{I_s}\left(E_1+S+\frac{\mathcal L_s}{z^2}\right)dt
\leq\frac{C\mathcal L_s}{z_s}
 +C\mathcal L_s\int_s^\infty\frac{dt}{z^2(t)}
 \leq\frac{C\mathcal L_s}{z_s}.
\end{aligned}
\end{equation*}
Thus, integrating the above differential inequality over
$[s,t]$ with $t\in I_s$, we deduce from
\eqref{eq:uni-cross} and \eqref{eq:log-control} that
\begin{equation*}
\begin{aligned}
\sup_{t\in I_s}\zeta E_1
 +\int_{I_s}\zeta\mathcal D_1dt
 &\leq\frac{C\mathcal L_s}{z_s}
 +C\int_{I_s}\zeta S\Lambda E_1dt
\leq\frac{C\mathcal L_s}{z_s}
 \left(1+\sup_{t\in I_s}\zeta S\Lambda\right)\\
 &\leq\frac{C\mathcal L_s^2}{z_s}
 +\frac{C\mathcal L_s}{\sqrt{z_s}}
 \left(\sup_{t\in I_s}\zeta E_1\right)^{1/2}
\leq\frac12\sup_{t\in I_s}\zeta E_1
 +\frac{C\mathcal L_s^2}{z_s},
\end{aligned}
\end{equation*}
where in the last inequality we have used Young's inequality.
Hence,
\begin{equation}\label{eq:first-M}
 \sup_{t\in I_s}\zeta E_1
 +\int_{I_s}\zeta\mathcal D_1dt
 \leq\frac{C\mathcal L_s^2}{z_s}.
\end{equation}
Substituting \eqref{eq:first-M} into \eqref{eq:log-control},
we obtain
\begin{equation}\label{eq:weighted-log}
 \sup_{t\in I_s}\zeta S\Lambda
 \leq\frac{C\mathcal L_s}{1+z_s}.
\end{equation}

Finally, it follows from \eqref{eq:four-product},
\eqref{eq:low-tail}, \eqref{eq:variance} and
\eqref{eq:weighted-log} that
\begin{equation}\label{eq:W-int}
\begin{aligned}
 \int_{I_s}\zeta\|\mathcal W\|_{L^2}^2dt
 &\leq C\sup_{t\in I_s}(\zeta S)
 \int_{I_s}\left(\|\sqrt\rho\dot u\|_{L^2}^2
 +\frac1\nu\right)dt
+\frac C\nu\sup_{t\in I_s}(\zeta S\Lambda)
 \int_{I_s}\|\nabla\theta\|_{L^2}^2dt\\
 &\leq\frac C{1+z_s}
 \left(\frac1{z_s}+\frac1\nu
 +\frac{\mathcal L_s^2}{\nu z_s}\right)
\leq\frac C{z_s},
\end{aligned}
\end{equation}
where we have used \eqref{eq:point-S} and
\begin{equation*}
 \frac{\mathcal L_s^2}{1+z_s}
 \leq\frac{C(\mathrm e+z_s+z_s^{-1})}{1+z_s}
 \leq C(1+z_s^{-1})\leq C\nu.
\end{equation*}
Thus, by \eqref{v4:hheat}, \eqref{eq:first-M}
and \eqref{eq:W-int}, we arrive at
\begin{equation*}
\begin{aligned}
 \int_{I_s}\zeta\|\nabla^2\theta\|_{L^2}^2dt
\leq C\int_{I_s}\zeta
 \left(\|\sqrt\rho\dot\theta\|_{L^2}^2
 +\|\mathcal W\|_{L^2}^2\right)dt
\leq\frac{C\mathcal L_s^2}{z_s},
\end{aligned}
\end{equation*}
which, together with \eqref{eq:first-M}, completes the proof
of \eqref{eq:uni-first}.
\end{proof}

\begin{lemma}\label{lem:uni-second}
For any $0\leq s<T$, we have
\begin{equation}\label{eq:uni-second}
\begin{aligned}
\sup_{t\in I_s}\zeta^2
 \left(\|\sqrt\rho\dot\theta\|_{L^2}^2
 +\|\nabla^2\theta\|_{L^2}^2\right)
 +\int_{I_s}\zeta^2\|\nabla\dot\theta\|_{L^2}^2dt
\leq\frac{C\mathcal L_s^2}{z_s}
 \left(1+\frac1{z_s}\right).
\end{aligned}
\end{equation}
Moreover, for any $0<s<T$,
\begin{equation}\label{v4:lim-strong-reg}
\begin{aligned}
\sup_{s<t\leq T}\left\{\zeta E_1
 +\zeta^2\left(\|\sqrt\rho\dot\theta\|_{L^2}^2
 +\|\nabla^2\theta\|_{L^2}^2\right)\right\}
+\int_s^T\zeta\left(\mathcal D_1
 +\|\nabla^2\theta\|_{L^2}^2
 +\zeta\|\nabla\dot\theta\|_{L^2}^2\right)dt
 \leq C(s,T),
\end{aligned}
\end{equation}
where $C(s,T)$ is independent of $\nu$.
In particular, if $\div u_0=0$, we may take $s=0$
in \eqref{v4:lim-strong-reg}.
\end{lemma}

\begin{proof}
First, it follows from \eqref{eq:point-S}
and \eqref{eq:weighted-log} that
\begin{equation*}
 \zeta S\leq\frac C{1+z_s},\quad
 \zeta S\Lambda\leq\frac{C\mathcal L_s}{1+z_s}
 \leq C\left(1+\frac1{z_s}\right)\leq C\nu.
\end{equation*}
Thus, by \eqref{eq:four-product} and \eqref{eq:uni-first},
we have
\begin{equation*}
\begin{aligned}
 \zeta^2\|\mathcal W\|_{L^2}^2
\leq C\zeta S\left(1+\frac{\Lambda}{\nu}\right)
 \zeta E_1+\frac C\nu\zeta^2S
\leq C\zeta E_1+\frac C{\nu(1+z_s)}
\leq\frac{C\mathcal L_s^2}{z_s}.
\end{aligned}
\end{equation*}

Next, multiplying \eqref{eq:thermal-diff} by $\zeta^2$
and using \eqref{eq:uni-first} and \eqref{eq:weighted-log},
we obtain
\begin{equation*}
\begin{aligned}
 &\frac{d}{dt}\left(\zeta^2
 \|\sqrt\rho\dot\theta\|_{L^2}^2\right)
 +c\zeta^2\|\nabla\dot\theta\|_{L^2}^2\\
 &\leq2\zeta\|\sqrt\rho\dot\theta\|_{L^2}^2
 +C\zeta^2(1+S\Lambda)
 \left(\mathcal D_1+\|\mathcal W\|_{L^2}^2\right)
+C\zeta^2\|\mathcal W\|_{L^2}^2
 \|\nabla\theta\|_{L^2}^2\\
 &\leq C\left(1+\frac1{z_s}\right)
 \zeta\mathcal D_1
 +C\left(1+\frac{\mathcal L_s^2}{z_s}\right)
 \zeta\|\mathcal W\|_{L^2}^2.
\end{aligned}
\end{equation*}
Integrating the above differential inequality over $[s,t]$
with $t\in I_s$, we deduce from \eqref{eq:uni-first}
and \eqref{eq:W-int} that
\begin{equation*}
\begin{aligned}
 &\sup_{t\in I_s}\zeta^2\|\sqrt\rho\dot\theta\|_{L^2}^2
 +\int_{I_s}\zeta^2\|\nabla\dot\theta\|_{L^2}^2dt\\
 &\leq C\left(1+\frac1{z_s}\right)
 \int_{I_s}\zeta\mathcal D_1dt
 +C\left(1+\frac{\mathcal L_s^2}{z_s}\right)
 \int_{I_s}\zeta\|\mathcal W\|_{L^2}^2dt\\
 &\leq\frac{C\mathcal L_s^2}{z_s}
 \left(1+\frac1{z_s}\right).
\end{aligned}
\end{equation*}
Moreover, by \eqref{v4:hheat} and the above estimates,
\begin{equation*}
\begin{aligned}
 \sup_{t\in I_s}\zeta^2\|\nabla^2\theta\|_{L^2}^2
\leq C\sup_{t\in I_s}\zeta^2
 \left(\|\sqrt\rho\dot\theta\|_{L^2}^2
 +\|\mathcal W\|_{L^2}^2\right)
\leq\frac{C\mathcal L_s^2}{z_s}
 \left(1+\frac1{z_s}\right),
\end{aligned}
\end{equation*}
which proves \eqref{eq:uni-second}.

Finally, for any $0<s\leq r<T$, since
\begin{equation*}
 s\leq z(r)\leq1+T,\quad
 \mathcal L(r)\leq C(s,T),
\end{equation*}
the right-hand sides of \eqref{eq:uni-first} and
\eqref{eq:uni-second} with $s$ replaced by $r$
are bounded by $C(s,T)$ independently of $\nu$.
In particular, noting that
\begin{equation*}
 \frac12\leq t-r\leq1,\quad
 r+\frac12\leq t\leq\min\{r+1,T\},
\end{equation*}
we obtain
\begin{equation*}
\begin{aligned}
 &\sup_{r+1/2\leq t\leq\min\{r+1,T\}}
 \left(E_1+\|\sqrt\rho\dot\theta\|_{L^2}^2
 +\|\nabla^2\theta\|_{L^2}^2\right)\\
 &\quad+\int_{r+1/2}^{\min\{r+1,T\}}
 \left(\mathcal D_1+\|\nabla^2\theta\|_{L^2}^2
 +\|\nabla\dot\theta\|_{L^2}^2\right)dt
 \leq C(s,T)
\end{aligned}
\end{equation*}
for $r+1/2<T$.
Taking $r=s+j/2$, $j=1,2,\ldots$, and combining
the above estimate with \eqref{eq:uni-first} and
\eqref{eq:uni-second} on $I_s$, we obtain
\eqref{v4:lim-strong-reg}.
If $\div u_0=0$, the same argument applies to $s=0$
since $z(t)=1+t$. The proof is completed.
\end{proof}

\begin{lemma}\label{lem:theta-positive}
For any $1\leq t\leq T$, we have
\begin{equation}\label{eq:theta-coarse}
 \|\theta(t)-\theta_\infty\|_{L^\infty}
 \leq\frac{C\log^{3/2}(\mathrm e+t)}{\sqrt{1+t}}.
\end{equation}
In particular, there exists a positive constant $T_{\rm w}\geq1$
independent of $\nu$ and $T$ such that
\begin{equation}\label{eq:theta-positive}
 \theta(t,x)\geq\frac12\theta_\infty,\quad
 (t,x)\in[T_{\rm w},T]\times\mathbb R^2.
\end{equation}
\end{lemma}

\begin{proof}
First, for any $0<\delta\leq1$ and $\delta\leq t\leq T$,
taking $s=t-\delta/2$ in \eqref{eq:uni-first}
and \eqref{eq:uni-second} and noting that
\begin{equation*}
 \zeta=\frac\delta2,\quad
 \frac t2\leq z_s\leq1+t,\quad
 \mathcal L_s\leq C(\delta)\log(\mathrm e+t),
\end{equation*}
we obtain
\begin{equation}\label{eq:coarse-material}
 E_1+\|\sqrt\rho\dot\theta\|_{L^2}^2
 +\|\nabla^2\theta\|_{L^2}^2
 \leq\frac{C(\delta)\log^2(\mathrm e+t)}{1+t}.
\end{equation}

Let $1<\sigma<\min\{a_0,2\}$ and $\eta=\sigma/10$.
Since
\begin{equation*}
 \Delta\theta=\rho\dot\theta-Q+P\div u,\quad
 |Q|+|P\div u|\leq C\mathcal W,
\end{equation*}
it follows from H\"older's inequality, \eqref{v4:moment-1},
\eqref{eq:w-mass} and \eqref{eq:spatial-moment-1} that
\begin{equation}\label{eq:thermal-moments}
\begin{aligned}
 \int\langle x\rangle^\eta|\Delta\theta|dx
 &\leq\left(\int\rho\langle x\rangle^{2\eta}dx\right)^{1/2}
 \|\sqrt\rho\dot\theta\|_{L^2}
+C\left(\int\mathcal Wdx\right)^{1/2}
 \left(\int\langle x\rangle^{2\eta}\mathcal Wdx\right)^{1/2}\\
 &\leq C(1+t)^\eta\|\sqrt\rho\dot\theta\|_{L^2}
 +C(1+t)^{2\eta}S^{1/2}(1+E_1)^{1/2}\\
 &\leq C(\delta)\left(
 \frac{\log(\mathrm e+t)}{(1+t)^{1/2-\eta}}
 +\frac1{(1+t)^{1/2-2\eta}}\right)\\
 &\leq C(\delta),
\end{aligned}
\end{equation}
where we have used \eqref{eq:point-S},
\eqref{eq:coarse-material} and the fact that $2\eta<1/2$.
Noticing that $\int\Delta\theta\,dx=0$ by integration by parts,
we deduce from Lemma~\ref{pre:newton}{\rm (i)}
with $j=2/(1+\eta)$ that
\begin{equation}\label{eq:thermal-gradient}
\begin{aligned}
 \|\nabla\theta\|_{L^j}+\|\nabla\theta\|_{L^4}
\leq C\left(\|\Delta\theta\|_{L^2}
 +\int\langle x\rangle^\eta|\Delta\theta|dx\right)
\leq C(\delta).
\end{aligned}
\end{equation}

Noticing that $j=2/(1+\eta)$, we have
\begin{equation*}
 1-\frac2j=-\eta.
\end{equation*}
Thus, for any $0<\varepsilon<1$, replacing $\varepsilon$
and $L_1$ in \eqref{eq:split} by $\varepsilon^2$
and $\varepsilon^{-1/\eta}$, respectively, we obtain
\begin{equation*}
\begin{aligned}
 \|f-\langle f\rangle_\rho\|_{L^\infty}
 &\leq C\varepsilon\|\nabla f\|_{L^4}
 +C\sqrt{\log\frac{\varepsilon^{-1/\eta}}{\varepsilon^2}}
 \|\nabla f\|_{L^2}
 +C\varepsilon\|\nabla f\|_{L^j}\\
 &\leq C\varepsilon\left(\|\nabla f\|_{L^j}
 +\|\nabla f\|_{L^4}\right)
 +C\sqrt{\log\frac1\varepsilon}\|\nabla f\|_{L^2}.
\end{aligned}
\end{equation*}
The same estimate holds with $\langle f\rangle_\rho$
replaced by the average of $f$ over $B_1$.
Thus, taking $f=\theta(t)-\theta(s)$ and using
\eqref{eq:thermal-gradient}, we get, for any $s,t\in[\delta,T]$,
\begin{equation*}
\begin{aligned}
 \|\theta(t)-\theta(s)\|_{L^\infty}
\leq C\|\theta(t)-\theta(s)\|_{L^2(B_1)}
 +C(\delta)\varepsilon
+C\sqrt{\log\frac1\varepsilon}
 \|\nabla\theta(t)-\nabla\theta(s)\|_{L^2}.
\end{aligned}
\end{equation*}
For $1\leq t\leq T$, taking $\delta=1$ and
$\varepsilon=(1+t)^{-1}$ in the above estimates, we deduce
from \eqref{eq:coarse-material} and \eqref{eq:thermal-gradient}
that
\begin{equation*}
\begin{aligned}
 \|\theta-m\|_{L^\infty}
\leq\frac C{1+t}
 \left(\|\nabla\theta\|_{L^j}+\|\nabla\theta\|_{L^4}\right)
 +C\sqrt{\log(1+t)}\|\nabla\theta\|_{L^2}
\leq\frac{C\log^{3/2}(\mathrm e+t)}{\sqrt{1+t}}.
\end{aligned}
\end{equation*}
On the other hand, since $\int\rho u\,dx=0$,
it follows from \eqref{v4:basic}, \eqref{v4:mass-trace},
\eqref{eq:w-mass} and \eqref{eq:point-S} that
\begin{equation*}
\begin{aligned}
 0\leq\theta_\infty-m
 &=\frac1{2M}\int\rho|u|^2dx
\leq C\log(\mathrm e+t)\|\nabla u\|_{L^2}^2\\
 &\leq CS\log(\mathrm e+t)
 \leq\frac{C\log(\mathrm e+t)}{1+t}.
\end{aligned}
\end{equation*}
Combining the above two estimates, we arrive at
\begin{equation*}
 \|\theta-\theta_\infty\|_{L^\infty}
 \leq\|\theta-m\|_{L^\infty}+|\theta_\infty-m|
 \leq\frac{C\log^{3/2}(\mathrm e+t)}{\sqrt{1+t}},
\end{equation*}
which proves \eqref{eq:theta-coarse}.
Since $\theta_\infty>0$, we can choose $T_{\rm w}\geq1$
sufficiently large, independently of $\nu$ and $T$, such that
\begin{equation*}
 \|\theta(t)-\theta_\infty\|_{L^\infty}
 \leq\frac12\theta_\infty,\quad T_{\rm w}\leq t\leq T.
\end{equation*}
This gives \eqref{eq:theta-positive} and completes the proof.
\end{proof}

Now, we are in a position to prove Proposition \ref{v4:close}.

\begin{proof}[Proof of Proposition~\ref{v4:close}.]
First, since $\int\rho\dot u\,dx=0$, it follows from
\eqref{v4:bootstrap}, \eqref{v4:basic}, \eqref{v4:mass-trace}, and \eqref{v4:flux-grad} that
\begin{equation*}
\begin{aligned}
 \|\nabla G\|_{L^{4/3}}
 &\leq C\|\rho\dot u\|_{L^{4/3}}
 \leq C\|\sqrt\rho\|_{L^4}\|\sqrt\rho\dot u\|_{L^2}
 \leq C\|\sqrt\rho\dot u\|_{L^2},\\
 \|\nabla G\|_{L^2}
 &\leq C\|\rho\|_{L^\infty}^{1/2}
 \|\sqrt\rho\dot u\|_{L^2}
 \leq Ca^{1/2}\|\sqrt\rho\dot u\|_{L^2},
\end{aligned}
\end{equation*}
and
\begin{equation*}
\begin{aligned}
 \|\nabla G\|_{L^4}
\leq C\|\rho\dot u\|_{L^4}
 \leq C\left(\int\rho|\dot u|^4dx\right)^{1/4}
\leq C\sqrt{\log(\mathrm e+t)}\|\nabla\dot u\|_{L^2}.
\end{aligned}
\end{equation*}
Since $G\in L^2$, its spatial limit is zero by \eqref{pre:far}.
Taking $j=4/3$ and $L_1=\varepsilon^{-1}$ in \eqref{eq:split},
we obtain, for any $0<\varepsilon<1$,
\begin{equation*}
\begin{aligned}
 \|G\|_{L^\infty}
 &\leq C\sqrt{\varepsilon}
 \left(\|\nabla G\|_{L^{4/3}}+\|\nabla G\|_{L^4}\right)
 +C\sqrt{\log\frac1\varepsilon}\|\nabla G\|_{L^2}.
\end{aligned}
\end{equation*}
Choosing
\begin{equation*}
 \varepsilon=\frac{\min\{1,t^2\}}{B^6},
 \quad B=\mathrm e+\nu+t,
\end{equation*}
and using the above estimates, we arrive at
\begin{equation}\label{cap:flux-low}
\begin{aligned}
 \|G\|_{L^\infty}
 &\leq C\sqrt{a\log(B+t^{-1})}
 \|\sqrt\rho\dot u\|_{L^2}
 +\frac{C\min\{1,t\}}{B^2}\|\nabla\dot u\|_{L^2},
\end{aligned}
\end{equation}
where we have used $B^{-3}\leq a^{1/2}$ and
$\log(\mathrm e+t)\leq B$.

Next, recalling that
\begin{equation*}
 a=\frac{\nu}{\nu+t},\quad
 k=za^{1/4},\quad z\geq t+\nu^{-1},
\end{equation*}
we have
\begin{equation*}
\begin{aligned}
 \int_0^T\frac ak\log(B+t^{-1})dt
 &\leq\int_0^\infty
 \frac{a^{3/4}}{t+\nu^{-1}}
 \log(\mathrm e+\nu+t+t^{-1})dt\\
 &\leq C\nu\int_0^{\nu^{-1}}\log(\mathrm e+t^{-1})dt
 +C\log(\mathrm e+\nu)\int_{\nu^{-1}}^\nu\frac{dt}{t}
+C\nu^{3/4}\int_\nu^\infty
 \frac{\log(\mathrm e+t)}{t^{7/4}}dt\\
 &\leq C\log^2(\mathrm e+\nu).
\end{aligned}
\end{equation*}
Thus, by H\"older's inequality and \eqref{cap:weight},
\begin{equation*}
\begin{aligned}
\int_0^T\sqrt{a\log(B+t^{-1})}
 \|\sqrt\rho\dot u\|_{L^2}dt
 &\leq\left(\int_0^T\frac ak\log(B+t^{-1})dt\right)^{1/2}
 \left(\int_0^T k\|\sqrt\rho\dot u\|_{L^2}^2dt\right)^{1/2}\\
 &\leq C\log(\mathrm e+\nu).
\end{aligned}
\end{equation*}

On the other hand, noticing that
\begin{equation*}
 \min\{1,t^2\}=2\int_{(t-1)_+}^t(t-s)ds,
\end{equation*}
we deduce from Fubini's theorem and \eqref{eq:uni-first} that
\begin{equation*}
\begin{aligned}
\int_0^T\frac{\min\{1,t^2\}}{B^2}
 \|\nabla\dot u\|_{L^2}^2dt
&=2\int_0^T\int_{I_s}\frac{t-s}{B^2(t)}
 \|\nabla\dot u\|_{L^2}^2dt\,ds\\
 &\leq2\int_0^T\frac1{B^2(s)}
 \int_{I_s}(t-s)\mathcal D_1dt\,ds\\
 &\leq C\int_0^T\frac{\mathcal L_s^2}{B^2(s)z_s}ds\\
 &\leq C\int_0^\infty\left(\frac1{(\nu+s)^2}
 +\frac1{(1+\nu s)^2}\right)ds\\
 &\leq\frac C\nu,
\end{aligned}
\end{equation*}
where we have used
\begin{equation*}
 \mathcal L_s^2=\log^2(\mathrm e+z_s+z_s^{-1})
 \leq C(z_s+z_s^{-1}),\quad z_s\geq s+\nu^{-1}.
\end{equation*}
Consequently, by H\"older's inequality,
\begin{equation*}
\begin{aligned}
 \int_0^T\frac{\min\{1,t\}}{B^2}
 \|\nabla\dot u\|_{L^2}dt
\leq\left(\int_0^T\frac{dt}{B^2}\right)^{1/2}
 \left(\int_0^T\frac{\min\{1,t^2\}}{B^2}
 \|\nabla\dot u\|_{L^2}^2dt\right)^{1/2}
\leq\frac C\nu.
\end{aligned}
\end{equation*}
Combining the above estimates with \eqref{cap:flux-low},
we obtain
\begin{equation}\label{eq:flux-time}
 \int_0^T\|G\|_{L^\infty}dt\leq C\log(\mathrm e+\nu).
\end{equation}

Finally, it follows from $(\ref{fns})_1$ and \eqref{gw}
that
\begin{equation*}
 \nu(\rho_t+u\cdot\nabla\rho)
 =-\rho G-R\rho^2\theta
 \leq\rho\|G\|_{L^\infty}-R\rho^2\theta.
\end{equation*}
Along each particle path $\Phi_t(\xi)$, set
\begin{equation*}
 y(t)=\rho(t,\Phi_t(\xi))
 \exp\left\{-\frac1\nu\int_0^t\|G\|_{L^\infty}ds\right\}.
\end{equation*}
Since $0\leq y(t)\leq\rho(t,\Phi_t(\xi))$ and $\theta\geq0$,
we have
\begin{equation}\label{cap:path}
\begin{aligned}
 y'(t)
\leq-\frac R\nu\theta(t,\Phi_t(\xi))
 \rho(t,\Phi_t(\xi))y(t)
\leq-\frac R\nu\theta(t,\Phi_t(\xi))y^2(t).
\end{aligned}
\end{equation}
Noticing that $y(0)=\rho_0(\xi)\leq\|\rho_0\|_{L^\infty}$,
we deduce from the comparison principle and
\eqref{eq:theta-positive} that
\begin{equation*}
\begin{aligned}
 y(t)
\leq\frac{\|\rho_0\|_{L^\infty}}
 {1+\displaystyle\frac{R\|\rho_0\|_{L^\infty}}{\nu}
 \int_0^t\theta(s,\Phi_s(\xi))ds}
\leq\frac{\|\rho_0\|_{L^\infty}}
 {1+\displaystyle\frac{R\theta_\infty
 \|\rho_0\|_{L^\infty}}{2\nu}(t-T_{\rm w})_+}
\leq\frac{\|\rho_0\|_{L^\infty}}
 {1+\displaystyle\frac{(t-T_{\rm w})_+}{L_\rho\nu}},
\end{aligned}
\end{equation*}
where we have used the definition of $L_\rho$.
Thus, by \eqref{eq:flux-time},
\begin{equation}\label{ppro1}
\begin{aligned}
 \left(1+\frac{t}{L_\rho\nu}\right)\|\rho(t)\|_{L^\infty}
 &\leq\left(1+\frac{T_{\rm w}}{L_\rho\nu}\right)
 \|\rho_0\|_{L^\infty}
 \exp\left\{\frac1\nu\int_0^t\|G\|_{L^\infty}ds\right\}\\
 &\leq\|\rho_0\|_{L^\infty}
 \exp\left\{\frac{C\log(\mathrm e+\nu)}{\nu}\right\},
\end{aligned}
\end{equation}
where we have used the fact that $T_{\rm w}$ is independent
of $\nu$ and $T$.

Choosing $\nu$ sufficiently large such that
\begin{equation*}
 \exp\left\{\frac{C\log(\mathrm e+\nu)}{\nu}\right\}\leq2,
\end{equation*}
we obtain \eqref{v4:improve} from \eqref{ppro1}.
The proof of Proposition~\ref{v4:close} is completed.
\end{proof}

\subsection{Higher order estimates}

In this subsection, we assume that \eqref{v4:improve}
holds on $[0,T]$.

\begin{lemma}\label{v4:higher}
For any $T>0$, there exists a positive constant $C$
depending also on $T$ and $\nu$ such that
\begin{equation}\label{v4:hp1}
\begin{aligned}
 &\sup_{0<t\leq T}\left(\|\bar x^{a_0}\rho\|_{L^1\cap H^1\cap W^{1,q}}
 +\|\rho_t\|_{L^2}+\|\nabla u\|_{L^2}^2
 +t\|\nabla^2u\|_{L^2}^2+t\|\sqrt\rho u_t\|_{L^2}^2\right)\\
 &\quad+\int_0^T\left(\|\nabla^2u\|_{L^2}^2
 +\|\nabla^2u\|_{L^q}^{\frac{q+1}{q}}
 +t\|\nabla^2u\|_{L^q}^2+\|\rho_t\|_{L^q}^{\frac{q+1}{q}}
 +\|\sqrt\rho u_t\|_{L^2}^2+t\|\nabla u_t\|_{L^2}^2\right)dt
 \leq C,
\end{aligned}
\end{equation}
and
\begin{equation}\label{v4:hp2}
\begin{aligned}
 &\sup_{0<t\leq T}\left(\|\sqrt\rho\theta\|_{L^2}^2
 +t\|\nabla\theta\|_{L^2}^2+t^2\|\nabla^2\theta\|_{L^2}^2
 +t^2\|\sqrt\rho\theta_t\|_{L^2}^2\right)\\
 &\quad+\int_0^T\left(\|\nabla\theta\|_{L^2}^2
 +t\|\sqrt\rho\theta_t\|_{L^2}^2+t\|\nabla^2\theta\|_{L^2}^2
 +t^2\|\nabla\theta_t\|_{L^2}^2+t^2\|\nabla^3\theta\|_{L^2}^2\right)dt
 \leq C.
\end{aligned}
\end{equation}
\end{lemma}

\begin{proof}
First, we deduce from \eqref{gw}, \eqref{eq:split}, \eqref{eq:flux-low}, and \eqref{eq:spatial-moment-2} that
\begin{equation}\label{v4:velocity-basic}
\begin{aligned}
 \|u\|_{L^\infty}
 &\leq C\left(\|\nabla u\|_{L^{4/3}}+\|\nabla u\|_{L^4}\right)\\
 &\leq C\left(\|(G,\omega,P)\|_{L^{4/3}}+\|\nabla u\|_{L^4}\right)
\leq C(T)(1+E_1)^{1/2}.
\end{aligned}
\end{equation}
This, together with \eqref{eq:w-mass}, \eqref{eq:point-S}
and \eqref{eq:variance}, yields
\begin{equation}\label{v4:finitecriterion}
 \sup_{0\leq t\leq T}
 \left(A+\|\nabla u\|_{L^2}^2+\|\sqrt\rho\theta\|_{L^2}^2\right)
 +\int_0^T\left(E_1+\|u\|_{L^\infty}^2\right)dt\leq C.
\end{equation}
Moreover, applying \eqref{eq:uni-first} and \eqref{eq:uni-second}
with $s=0$ on $I_0$ and \eqref{v4:lim-strong-reg} with $s=1/2$
on $[1,T]$ if $T>1$, we obtain
\begin{equation}\label{v4:hightime}
 \sup_{0<t\leq T}tE_1
 +\int_0^T t\left(\mathcal D_1+\|\nabla^2\theta\|_{L^2}^2\right)dt
 \leq C,
\end{equation}
and
\begin{equation}\label{v4:hightheta}
 \sup_{0<t\leq T}t^2\left(\|\sqrt\rho\dot\theta\|_{L^2}^2
 +\|\nabla^2\theta\|_{L^2}^2\right)
 +\int_0^T t^2\|\nabla\dot\theta\|_{L^2}^2dt\leq C.
\end{equation}
In what follows, the constants depend on $\nu$ only through
\eqref{v4:finitecriterion}--\eqref{v4:hightheta}.

For later use, let $1<\sigma<\min\{a_0,2\}$ and $\eta=\sigma/10$.
As in the proof of \eqref{eq:spatial-moment-1}, we have
\begin{equation*}
\begin{aligned}
 \|\langle x\rangle^\eta P\|_{L^2}^2
\leq C\left(\int\rho\langle x\rangle^{4\eta}dx\right)^{1/2}
 \left(\int\rho\theta^4dx\right)^{1/2}
\leq C(T)(1+E_1).
\end{aligned}
\end{equation*}
Thus, by \eqref{eq:spatial-moment-1} and
\eqref{eq:spatial-moment-2}, for any $2\leq l<\infty$,
\begin{equation}\label{v4:weightedgrad}
 \|\langle x\rangle^\eta(\nabla u,\sqrt\nu\div u,P)\|_{L^2}
 +\|(\nabla u,\sqrt\nu\div u,P)\|_{L^l}
 \leq C(l,T)(1+E_1)^{1/2}.
\end{equation}

Next, we estimate the derivatives of the density. Set
\begin{equation*}
 f(t)=(1+E_1)^{1/2}+\|\rho\dot u\|_{L^q}
 +\|\nabla\theta\|_{L^q}.
\end{equation*}
Since $\int\rho\dot u\,dx=0$, it follows from
\eqref{v4:mass-trace} and the Sobolev inequality that
\begin{equation*}
 \|\rho\dot u\|_{L^{q^2}}+\|\nabla\theta\|_{L^{q^2}}
 \leq C\left(\|\nabla\dot u\|_{L^2}
 +\|\nabla\theta\|_{L^2}+\|\nabla^2\theta\|_{L^2}\right).
\end{equation*}
Interpolating between $L^2$ and $L^{q^2}$, we get
\begin{equation*}
\begin{aligned}
\|\rho\dot u\|_{L^q}+\|\nabla\theta\|_{L^q}
& \leq C\left(\|\rho\dot u\|_{L^2}
 +\|\nabla\theta\|_{L^2}\right)^{1-\alpha}
 \left(\|\rho\dot u\|_{L^{q^2}}
 +\|\nabla\theta\|_{L^{q^2}}\right)^\alpha\\
 &\leq CE_1^{\frac{1-\alpha}{2}}
 \left(E_1+\mathcal D_1+\|\nabla^2\theta\|_{L^2}^2
 \right)^{\frac{\alpha}{2}},
\end{aligned}
\end{equation*}
where $\alpha=\frac{q(q-2)}{q^2-2}$.
Thus, by Young's inequality, \eqref{v4:finitecriterion}
and \eqref{v4:hightime},
\begin{equation*}
\begin{aligned}
 \int_0^T t^\alpha f^2dt
\leq C\int_0^T\left(1+E_1+t\mathcal D_1
 +t\|\nabla^2\theta\|_{L^2}^2\right)dt
\leq C.
\end{aligned}
\end{equation*}
Noticing that
\begin{equation*}
 \frac{\alpha(q+1)}{q-1}
 =1-\frac{2}{(q-1)(q^2-2)}<1,
\end{equation*}
we deduce from H\"older's inequality that
\begin{equation}\label{v4:hpf}
\begin{aligned}
 \int_0^T\left(f^{\frac{q+1}{q}}+tf^2\right)dt
\leq\left(\int_0^T t^\alpha f^2dt\right)^{\frac{q+1}{2q}}
 \left(\int_0^T t^{-\frac{\alpha(q+1)}{q-1}}dt
 \right)^{\frac{q-1}{2q}}
+T^{1-\alpha}\int_0^T t^\alpha f^2dt
\leq C.
\end{aligned}
\end{equation}

Let $\widetilde\rho=\bar x^{a_0}\rho$.
It follows from $(\ref{fns})_1$ that
\begin{equation}\label{v4:hpg}
 \widetilde\rho_t+u\cdot\nabla\widetilde\rho
 =\widetilde\rho\left(a_0u\cdot\nabla\log\bar x-\div u\right).
\end{equation}
Since $-\nu\div u=-G-P\leq|G|$, multiplying \eqref{v4:hpg}
by $p\widetilde\rho^{p-1}$ and integrating by parts,
we obtain, for any $1\leq p<\infty$,
\begin{equation*}
\begin{aligned}
 \frac{d}{dt}\int\widetilde\rho^pdx
 &=a_0p\int\widetilde\rho^pu\cdot\nabla\log\bar x\,dx
 -(p-1)\int\widetilde\rho^p\div u\,dx\\
 &\leq Cp\left(\|u\|_{L^\infty}
 +\frac1\nu\|G\|_{L^\infty}\right)
 \int\widetilde\rho^pdx.
\end{aligned}
\end{equation*}
Thus, by \eqref{eq:flux-time}, \eqref{v4:finitecriterion}
and Gronwall's inequality,
\begin{equation*}
 \sup_{0\leq t\leq T}\|\widetilde\rho\|_{L^p}
 \leq C\|\bar x^{a_0}\rho_0\|_{L^p},
 \quad 1\leq p\leq\infty,
\end{equation*}
where $C$ is independent of $p$.

By \eqref{v4:lim-anchor}, \eqref{v4:lim-Gomega},
\eqref{v4:flux-grad} and the Sobolev inequality, we have
\begin{equation}\label{v4:hpsup}
\begin{aligned}
 \|\bar x^{-a_0}\theta\|_{L^\infty}
 +\|(G,\omega)\|_{L^\infty}
 &\leq C\|(\bar x^{-a_0}\theta,G,\omega)\|_{W^{1,q}}\\
 &\leq C\left((1+E_1)^{1/2}
 +\|\nabla\theta\|_{L^q}+\|\rho\dot u\|_{L^q}\right)
\leq Cf.
\end{aligned}
\end{equation}
Since $P=R\widetilde\rho\,\bar x^{-a_0}\theta$
and $\nu\div u=G+P$, we obtain
\begin{equation}\label{v4:hpell-1}
 \nu\|\div u\|_{L^\infty}+\|\omega\|_{L^\infty}
 +\|P\|_{L^\infty}\leq Cf.
\end{equation}
Moreover, noticing that
\begin{equation*}
 \bar x^{a_0}\nabla\rho
 =\nabla\widetilde\rho-a_0\widetilde\rho\nabla\log\bar x,
\end{equation*}
we deduce from \eqref{v4:flux-grad}
and \eqref{v4:hpsup} that, for $p=2,q$,
\begin{equation}\label{v4:hpell-2}
\begin{aligned}
\|\nabla^2u\|_{L^p}+\nu\|\nabla\div u\|_{L^p}
 +\|\nabla P\|_{L^p}
 &\leq C\left(\|\rho\dot u\|_{L^p}+\|\nabla P\|_{L^p}\right)\\
 &\leq C\left(\|\rho\dot u\|_{L^p}+\|\nabla\theta\|_{L^p}
 +\|\bar x^{-a_0}\theta\|_{L^\infty}
 \|\bar x^{a_0}\nabla\rho\|_{L^p}\right)\\
 &\leq Cf\left(1+\|\nabla\widetilde\rho\|_{L^p}\right).
\end{aligned}
\end{equation}

Applying \eqref{bkm} to $u/f$ and using \eqref{v4:finitecriterion},
\eqref{v4:hpell-1} and \eqref{v4:hpell-2}, we derive
\begin{equation*}
\begin{aligned}
 \|\nabla u\|_{L^\infty}
\leq Cf\log\left(\mathrm e+\frac{\|\nabla^2u\|_{L^q}}{f}\right)
\leq Cf\log\left(\mathrm e+\|\nabla\widetilde\rho\|_{L^q}\right).
\end{aligned}
\end{equation*}
Differentiating \eqref{v4:hpg} with respect to $x$ and
noting that $|\nabla\log\bar x|+|\nabla^2\log\bar x|\leq C$,
we obtain, for $p=2,q$,
\begin{equation*}
\begin{aligned}
 \frac{d}{dt}\|\nabla\widetilde\rho\|_{L^p}
 &\leq C\left(\|u\|_{L^\infty}+\|\nabla u\|_{L^\infty}\right)
 \left(1+\|\nabla\widetilde\rho\|_{L^p}\right)
 +C\|\nabla\div u\|_{L^p}\\
 &\leq Cf\left(1+\|\nabla\widetilde\rho\|_{L^p}\right)
 \log\left(\mathrm e+\|\nabla\widetilde\rho\|_{L^q}\right).
\end{aligned}
\end{equation*}
Taking $p=q$ and dividing the above inequality by
$\mathrm e+\|\nabla\widetilde\rho\|_{L^q}$, we get
\begin{equation*}
 \frac{d}{dt}\log\left(\mathrm e+\|\nabla\widetilde\rho\|_{L^q}\right)
 \leq Cf\log\left(\mathrm e+\|\nabla\widetilde\rho\|_{L^q}\right).
\end{equation*}
Thus, by \eqref{v4:hpf} and Gronwall's inequality,
\begin{equation*}
 \sup_{0\leq t\leq T}\|\nabla\widetilde\rho\|_{L^q}\leq C.
\end{equation*}
Taking $p=2$ gives the same bound for
$\|\nabla\widetilde\rho\|_{L^2}$.
Consequently, by $(\ref{fns})_1$ and \eqref{v4:hpell-2},
\begin{equation}\label{v4:hpu}
\begin{aligned}
\sup_{0\leq t\leq T}
 \|\bar x^{a_0}\rho\|_{L^1\cap H^1\cap W^{1,q}}\leq C,\quad
\|\nabla u\|_{L^\infty}+\|\nabla^2u\|_{L^q}
 +\|\nabla P\|_{L^q}+\|\rho_t\|_{L^q}\leq Cf.
\end{aligned}
\end{equation}

Let $l=2q/(q-2)$. Since $\langle u\rangle_\rho=0$
and $0\leq m\leq\theta_\infty$, it follows from
\eqref{v4:lim-anchor} and \eqref{v4:finitecriterion} that
\begin{equation}\label{v4:wap}
\begin{aligned}
 \|\bar x^{-a_0}u\|_{L^l}&\leq C,\quad
 \|\bar x^{-a_0}\theta\|_{L^l}\leq C(1+E_1)^{1/2},\\
 \|\bar x^{-a_0}\dot\theta\|_{L^l}
 &\leq C\left(\|\sqrt\rho\dot\theta\|_{L^2}
 +\|\nabla\dot\theta\|_{L^2}\right).
\end{aligned}
\end{equation}
Thus, by H\"older's inequality and \eqref{v4:hpu},
\begin{equation*}
\begin{aligned}
 \|\rho_t\|_{L^2}
\leq C\|\nabla u\|_{L^2}
 +\|\bar x^{-a_0}u\|_{L^l}
 \|\bar x^{a_0}\nabla\rho\|_{L^q}
\leq C,
\end{aligned}
\end{equation*}
and
\begin{equation*}
\begin{aligned}
 \|\nabla^2u\|_{L^2}
 &\leq C\left(\|\rho\dot u\|_{L^2}
 +\|\nabla P\|_{L^2}\right)\\
 &\leq C\left(\|\sqrt\rho\dot u\|_{L^2}
 +\|\nabla\theta\|_{L^2}
 +\|\bar x^{-a_0}\theta\|_{L^l}
 \|\bar x^{a_0}\nabla\rho\|_{L^q}\right)\\
 &\leq C(1+E_1)^{1/2}.
\end{aligned}
\end{equation*}
Since $u_t=\dot u-u\cdot\nabla u$, we obtain from
\eqref{v4:velocity-basic}, \eqref{v4:finitecriterion}
and \eqref{v4:weightedgrad} that
\begin{equation*}
\begin{aligned}
 \|\sqrt\rho u_t\|_{L^2}
\leq\|\sqrt\rho\dot u\|_{L^2}
 +C\|u\|_{L^\infty}\|\nabla u\|_{L^2}
\leq C(1+E_1)^{1/2},
\end{aligned}
\end{equation*}
and
\begin{equation*}
\begin{aligned}
 \|\nabla u_t\|_{L^2}
\leq\|\nabla\dot u\|_{L^2}+\|\nabla u\|_{L^4}^2
 +\|u\|_{L^\infty}\|\nabla^2u\|_{L^2}
\leq\|\nabla\dot u\|_{L^2}+C(1+E_1).
\end{aligned}
\end{equation*}
Combining the above estimates with \eqref{v4:finitecriterion},
\eqref{v4:hightime}, and \eqref{v4:hpf} yields \eqref{v4:hp1}.

Finally, noticing that
\begin{equation*}
 Q-P\div u=2\mu|D(u)|^2+(G-2\mu\div u)\div u,
\end{equation*}
we deduce from \eqref{v4:flux-grad}, \eqref{v4:hpsup}
and \eqref{v4:hpu} that
\begin{equation*}
\begin{aligned}
 \|\nabla(Q-P\div u)\|_{L^2}
 &\leq C\left(\|\nabla u\|_{L^\infty}+\|G\|_{L^\infty}\right)
 \|\nabla^2u\|_{L^2}
+\|\div u\|_{L^\infty}\|\nabla G\|_{L^2}\\
 &\leq Cf(1+E_1)^{1/2}.
\end{aligned}
\end{equation*}
Differentiating $(\ref{fns})_3$ with respect to $x$ and
using \eqref{v4:wap} and the above estimate, we obtain
\begin{equation*}
\begin{aligned}
 \|\nabla^3\theta\|_{L^2}
 &\leq C\|\nabla(\rho\dot\theta)\|_{L^2}
 +C\|\nabla(Q-P\div u)\|_{L^2}\\
 &\leq C\|\nabla\dot\theta\|_{L^2}
 +C\|\bar x^{-a_0}\dot\theta\|_{L^l}
 \|\bar x^{a_0}\nabla\rho\|_{L^q}
+Cf(1+E_1)^{1/2}\\
 &\leq C\left(\|\nabla\dot\theta\|_{L^2}
 +\|\sqrt\rho\dot\theta\|_{L^2}+f(1+E_1)^{1/2}\right).
\end{aligned}
\end{equation*}
Moreover, since $\theta_t=\dot\theta-u\cdot\nabla\theta$,
it follows from \eqref{v4:velocity-basic} and \eqref{v4:hpu}
that
\begin{equation*}
\begin{aligned}
 \|\sqrt\rho\theta_t\|_{L^2}
\leq\|\sqrt\rho\dot\theta\|_{L^2}
 +C\|u\|_{L^\infty}\|\nabla\theta\|_{L^2}
\leq\|\sqrt\rho\dot\theta\|_{L^2}+C(1+E_1),
\end{aligned}
\end{equation*}
and
\begin{equation*}
\begin{aligned}
 \|\nabla\theta_t\|_{L^2}
 &\leq\|\nabla\dot\theta\|_{L^2}
 +\|\nabla u\|_{L^\infty}\|\nabla\theta\|_{L^2}
 +\|u\|_{L^\infty}\|\nabla^2\theta\|_{L^2}\\
 &\leq\|\nabla\dot\theta\|_{L^2}
 +C(1+E_1)^{1/2}\left(f+\|\nabla^2\theta\|_{L^2}\right).
\end{aligned}
\end{equation*}
Noticing that $\sup_{0<t\leq T}t(1+E_1)\leq C$,
we deduce from \eqref{v4:finitecriterion}--\eqref{v4:hightheta}
and \eqref{v4:hpf} that
\begin{equation*}
\begin{aligned}
 &\sup_{0<t\leq T}t^2\|\sqrt\rho\theta_t\|_{L^2}^2
 +\int_0^T\left(t\|\sqrt\rho\theta_t\|_{L^2}^2
 +t^2\|\nabla\theta_t\|_{L^2}^2
 +t^2\|\nabla^3\theta\|_{L^2}^2\right)dt\\
 &\leq C+C\int_0^T t^2(1+E_1)
 \left(f^2+\|\nabla^2\theta\|_{L^2}^2\right)dt\\
 &\leq C+C\int_0^T t
 \left(f^2+\|\nabla^2\theta\|_{L^2}^2\right)dt
\leq C.
\end{aligned}
\end{equation*}
This, together with \eqref{v4:finitecriterion}--\eqref{v4:hightheta},
gives \eqref{v4:hp2} and completes the proof of
Lemma~\ref{v4:higher}.
\end{proof}

For later use, we give some estimates independent of the bulk viscosity
on finite time intervals.

\begin{lemma}\label{v4:limit-low}
For any $T>0$ and $1<\sigma<\min\{a_0,2\}$, we have
\begin{equation}\label{v4:lim-mass}
 \sup_{0\leq t\leq T}\left(\|\rho\|_{L^\infty}
 +\int\rho\left(\langle x\rangle^\sigma+|u|^2+\theta\right)dx\right)
 \leq C(T),
\end{equation}
and
\begin{equation}\label{v4:lim-diss}
 \int_0^T\left(\|\nabla u\|_{L^2}^2
 +\nu\|\div u\|_{L^2}^2\right)dt\leq C(T).
\end{equation}
Moreover,
\begin{equation}\label{v4:lim-work}
 \int_0^T\|P\|_{L^2}^2dt\leq C(T)\log^2(\mathrm e+\nu),\quad
 \int_0^T\!\int|P\div u|\,dxdt
 \leq\frac{C(T)\log(\mathrm e+\nu)}{\sqrt\nu},
\end{equation}
and
\begin{equation}\label{v4:lim-Wt}
 \sup_{0<t\leq T}tS(t)
 +\int_0^T t\|\sqrt\rho\dot u\|_{L^2}^2dt\leq C(T).
\end{equation}
Furthermore, for any $0<\delta<T$, we have
\begin{equation}\label{v4:lim-recovery}
 \sup_{\delta\leq t\leq T}\left(S+A+\|\nabla u\|_{L^2}^2\right)
 +\int_\delta^T\|\sqrt\rho\dot u\|_{L^2}^2dt\leq C(\delta,T),
\end{equation}
\begin{equation}\label{v4:lim-h}
 \sup_{\delta\leq t\leq T}\|\sqrt\rho\theta\|_{L^2}^2
 +\int_\delta^T\|\nabla\theta\|_{L^2}^2dt\leq C(\delta,T),
\end{equation}
and
\begin{equation}\label{v4:lim-dstrong}
 \sup_{\delta\leq t\leq T}\nu\|\div u\|_{L^2}^2
 +\int_\delta^T\nu^2\|\div u\|_{L^2}^2dt\leq C(\delta,T).
\end{equation}
Here the constants $C(T)$ and $C(\delta,T)$ are independent of $\nu$.

In particular, if $\div u_0=0$, we may take $\delta=0$ in
\eqref{v4:lim-recovery}--\eqref{v4:lim-dstrong}.
In this case, the constants in \eqref{v4:hp1} and \eqref{v4:hp2}
are also independent of $\nu$.
\end{lemma}

\begin{proof}
First, \eqref{v4:lim-mass} follows directly from \eqref{v4:improve},
\eqref{v4:basic} and \eqref{v4:moment-1}.
By \eqref{eq:w-mass} and \eqref{eq:low-int}, we have
\begin{equation*}
 \int_0^T\left(\|\nabla u\|_{L^2}^2+\nu\|\div u\|_{L^2}^2\right)dt
 \leq C\int_0^T S\,dt
 \leq C\left(1+\log\left(1+\frac T\nu\right)\right)
 \leq C(T),
\end{equation*}
which gives \eqref{v4:lim-diss}.

Next, since $0\leq m\leq\theta_\infty$, we deduce from
\eqref{v4:improve} and \eqref{eq:variance} that
\begin{equation*}
 \|P\|_{L^2}^2
 \leq C\|\sqrt\rho\theta\|_{L^2}^2
 =C(J+Mm^2)
 \leq C\left(1+\frac{\mathcal L(t)}{z(t)}\right).
\end{equation*}
Noticing that $z(t)=z(0)+t$ with $\nu^{-1}\leq z(0)\leq1$, we have
\begin{equation*}
 \sup_{0\leq t\leq T}\mathcal L(t)\leq C(T)\log(\mathrm e+\nu),\quad
 \int_0^T\frac{dt}{z(t)}
 =\log\frac{z(T)}{z(0)}
 \leq\log(1+\nu T).
\end{equation*}
Thus,
\begin{equation*}
 \int_0^T\|P\|_{L^2}^2dt
 \leq CT+C\sup_{0\leq t\leq T}\mathcal L(t)
 \int_0^T\frac{dt}{z(t)}
 \leq C(T)\log^2(\mathrm e+\nu).
\end{equation*}
This, together with H\"older's inequality and \eqref{v4:lim-diss},
yields
\begin{equation*}
\begin{aligned}
 \int_0^T\!\int|P\div u|\,dxdt
\leq\left(\int_0^T\|P\|_{L^2}^2dt\right)^{1/2}
 \left(\int_0^T\|\div u\|_{L^2}^2dt\right)^{1/2}
\leq\frac{C(T)\log(\mathrm e+\nu)}{\sqrt\nu},
\end{aligned}
\end{equation*}
which proves \eqref{v4:lim-work}.

Moreover, noticing that, for $0\leq t\leq T$,
\begin{equation*}
 t\leq z(t)=\left(1+\frac t\nu\right)^{1/4}k(t)
 \leq(1+T)^{1/4}k(t),
\end{equation*}
we obtain from \eqref{cap:weight} that
\begin{equation*}
 \sup_{0\leq t\leq T}z(t)S(t)
 +\int_0^T z(t)\|\sqrt\rho\dot u\|_{L^2}^2dt
 \leq C(T),
\end{equation*}
which gives \eqref{v4:lim-Wt}.

For $\delta\leq t\leq T$, since $\delta\leq z(t)\leq1+T$, it follows
from the above estimate and \eqref{eq:variance} that
\begin{equation*}
 \sup_{\delta\leq t\leq T}(S+J)
 +\int_\delta^T E_1\,dt\leq C(\delta,T).
\end{equation*}
This, together with \eqref{eq:w-mass} and the fact that
\begin{equation*}
 A\leq S,\quad
 \|\sqrt\rho\theta\|_{L^2}^2=J+Mm^2\leq J+M\theta_\infty^2,
\end{equation*}
gives \eqref{v4:lim-recovery}, \eqref{v4:lim-h} and the first
estimate in \eqref{v4:lim-dstrong}.

On the other hand, since $\nu\div u=G+P$, we deduce from
\eqref{v4:lim-Gomega}, \eqref{v4:lim-mass},
\eqref{v4:lim-recovery} and \eqref{v4:lim-h} that
\begin{equation*}
\begin{aligned}
 \int_\delta^T\nu^2\|\div u\|_{L^2}^2dt
 &\leq 2\int_\delta^T\left(\|G\|_{L^2}^2+\|P\|_{L^2}^2\right)dt\\
 &\leq C(T)\int_\delta^T\left(\|\sqrt\rho\dot u\|_{L^2}^2
 +\|\sqrt\rho\theta\|_{L^2}^2\right)dt\\
 &\leq C(\delta,T).
\end{aligned}
\end{equation*}
This proves \eqref{v4:lim-dstrong}.

Finally, if $\div u_0=0$, then $z(t)=1+t\geq1$.
Thus, we may take $\delta=0$ in
\eqref{v4:lim-recovery}--\eqref{v4:lim-dstrong}.
It follows from \eqref{v4:lim-recovery}, \eqref{v4:lim-h},
\eqref{v4:velocity-basic} and \eqref{v4:lim-strong-reg} with $s=0$
that the constants in \eqref{v4:finitecriterion}--\eqref{v4:hightheta}
are independent of $\nu$.
Hence, by the proof of Lemma~\ref{v4:higher}, the constants in
\eqref{v4:hp1} and \eqref{v4:hp2} are also independent of $\nu$.
This completes the proof of Lemma~\ref{v4:limit-low}.
\end{proof}

\subsection{Decay estimates uniform in the bulk viscosity}\label{tr:general}

In this subsection, we assume that \eqref{v4:improve} holds on $[0,T]$ with $T>1$.
We shall take $\nu_1$ larger if necessary.
All the constants in this subsection are independent of $\nu$ and $T$.

For simplicity, we denote
\begin{equation}\label{tr:definitions}
 \ell(t)=\left(1+\frac t\nu\right)^{1/2},\quad
 h(t)=\frac1{\nu\ell(t)},\quad
 K(t)=\frac12\int\rho|u|^2dx,\quad
 t_+=\min\{t+1,T\}.
\end{equation}
It follows from \eqref{v4:basic} and \eqref{v4:improve} that,
for any $1\leq p\leq\infty$,
\begin{equation}\label{lt:rho}
 \|\rho\|_{L^p}
 \leq M^{1/p}\|\rho\|_{L^\infty}^{1-1/p}
 \leq C\ell^{-2+2/p}.
\end{equation}
Moreover, by \eqref{eq:w-mass} and \eqref{eq:low-tail},
for $1\leq t\leq T$, we have
\begin{equation}\label{lt:basic}
 S(t)+\|\nabla u(t)\|_{L^2}^2
 +\int_t^T\|\sqrt\rho\dot u\|_{L^2}^2ds\leq\frac Ct.
\end{equation}
Since $\int\rho u\,dx=0$, we deduce from \eqref{v4:basic}
and \eqref{v4:mass-trace} that
\begin{equation}\label{lt:kinetic}
 K=M(\theta_\infty-m)
 \leq C\log(\mathrm e+t)\|\nabla u\|_{L^2}^2.
\end{equation}

For later use, we set
\begin{equation}\label{tr:velocity}
 \mathcal B[f](x)=\nabla\Delta^{-1}f(x)
 =\frac1{2\pi}\int\frac{x-y}{|x-y|^2}f(y)\,dy,\quad
 \widetilde u=u-\frac{R\theta_\infty}{\nu}\mathcal B[\rho].
\end{equation}
Clearly,
\begin{equation*}
 \nu\div\widetilde u=G+R\rho(\theta-\theta_\infty),\quad
 \curl\widetilde u=\omega.
\end{equation*}

\begin{lemma}\label{lem:decay-low}
For any $1<\sigma<\min\{a_0,2\}$ and $1\leq t\leq T$, we have
\begin{equation}\label{tr:scale}
 \int\rho\langle x\rangle^\sigma dx\leq C_\sigma\ell^\sigma.
\end{equation}
Moreover,
\begin{equation}\label{tr:low-1}
 A(t)+J(t)+\int_t^{t_+}E_1(s)\,ds
 \leq Ce^{-ct}+Ch^4,
\end{equation}
\begin{equation}\label{tr:low-2}
 K(t)+\|\nabla u(t)\|_{L^2}^2
 \leq Ce^{-ct}+Ch^2,
\end{equation}
and
\begin{equation}\label{tr:low-3}
 A(t)+\int_t^{t_+}\|\sqrt\rho\dot u\|_{L^2}^2ds
 \leq Ce^{-ct}+\frac{Ch^4}{\ell^2}.
\end{equation}
\end{lemma}

\begin{proof}
First, we fix $\sigma=(1+\min\{a_0,2\})/2$ and $\eta=\sigma/10$.
In view of \eqref{lt:rho}, we make the change of variables $x=\ell y$
and denote
\begin{equation*}
 f^\sharp(y)=f(t,\ell y),\quad
 n(y)=\ell^2\rho^\sharp(y),\quad
 L(t)=1+\sup_{1\leq s\leq t}
 \frac1{\ell(s)^\sigma}\int\rho(s,x)\langle x\rangle^\sigma dx.
\end{equation*}
By \eqref{v4:basic}, \eqref{v4:moment-1} and \eqref{lt:rho}, we have
\begin{equation}\label{tr:density}
 \int n\,dy=M,\quad
 \|n\|_{L^\infty}\leq C,\quad
 \int n\langle y\rangle^\sigma dy\leq CL(t)\leq Ct^\sigma.
\end{equation}
We shall show that $L(t)$ is uniformly bounded for $1\leq t\leq T$.

Noticing that
\begin{equation*}
 \langle f^\sharp\rangle_n=\langle f\rangle_\rho,\quad
 \|\nabla_y f^\sharp\|_{L^2}=\|\nabla f\|_{L^2},
\end{equation*}
we deduce from Lemmas~\ref{pre:mass} and \ref{v4:lim-weighted}
applied to $f^\sharp-\langle f\rangle_\rho$ with density $n$ that,
for any $2\leq j<\infty$ and $\alpha j>2$,
\begin{equation}\label{tr:poin}
\begin{aligned}
 &\left(\int\rho|f-\langle f\rangle_\rho|^jdx\right)^{1/j}
 +\|\langle y\rangle^{-\alpha}
 (f^\sharp-\langle f\rangle_\rho)\|_{L^j_y}
\leq C(j,\alpha)\sqrt{\log(\mathrm e+L)}
 \|\nabla f\|_{L^2}.
\end{aligned}
\end{equation}
On the other hand, as in Fan, L\"u and Wang~\cite{FLW},
we use the cancellation $\int\rho\dot u\,dx=0$.
Indeed, by $(\ref{fns})_2$,
\begin{equation*}
 \nabla_y(\ell G^\sharp)+\mu\nabla_y^\perp(\ell\omega^\sharp)
 =n(\dot u)^\sharp,\quad
 \int n(\dot u)^\sharp dy=\int\rho\dot u\,dx=0.
\end{equation*}
Thus, as in the proof of \eqref{v4:lim-Gomega}, we obtain
\begin{equation}\label{tr:flux}
\begin{aligned}
 &\|\langle y\rangle^\eta\ell(G,\omega)^\sharp\|_{L^2_y}
 +\|\nabla_y[\ell(G,\omega)^\sharp]\|_{L^2_y}
\leq CL^{2\eta/\sigma}\|\sqrt n(\dot u)^\sharp\|_{L^2_y}
 =CL^{1/5}\|\sqrt\rho\dot u\|_{L^2}.
\end{aligned}
\end{equation}
In particular, it follows from \eqref{tr:poin} and \eqref{tr:flux} that
\begin{equation}\label{tr:basic}
 A\leq CL^{2/5}\|\sqrt\rho\dot u\|_{L^2}^2,\quad
 J\leq C\log(\mathrm e+L)\|\nabla\theta\|_{L^2}^2.
\end{equation}

Next, we estimate $J$. Taking $j=4/\eta$ and
$\alpha=\eta(1-\eta)$, we have
\begin{equation*}
 \frac{1-\eta}{2}+\frac\eta4+\frac1j=\frac12,\quad
 \alpha j=4(1-\eta)>2.
\end{equation*}
Thus, by H\"older's inequality and \eqref{tr:poin}, for any
$f\in D^{1,2}$ and $g$ such that
$\langle x/\ell\rangle^\eta g\in L^2$ and $g\in L^4$, we have
\begin{equation}\label{v4:lim-weight-int}
\begin{aligned}
\|g(f-\langle f\rangle_\rho)\|_{L^2}
 &=\|\ell g^\sharp(f^\sharp-\langle f\rangle_\rho)\|_{L^2_y}\\
 &\leq\|\langle y\rangle^\eta\ell g^\sharp\|_{L^2_y}^{1-\eta}
 \|\ell g^\sharp\|_{L^4_y}^{\eta}
 \|\langle y\rangle^{-\alpha}
 (f^\sharp-\langle f\rangle_\rho)\|_{L^j_y}\\
 &\leq C\sqrt{\log(\mathrm e+L)}
 \left(\|\langle x/\ell\rangle^\eta g\|_{L^2}
 +\ell^{1/2}\|g\|_{L^4}\right)\|\nabla f\|_{L^2}.
\end{aligned}
\end{equation}
Taking $f=\theta$ and $g=(G,\omega)$ in \eqref{v4:lim-weight-int},
we deduce from \eqref{tr:flux} and the Sobolev inequality that
\begin{equation*}
\begin{aligned}
 \|(\theta-m)(G,\omega)\|_{L^2}
\leq CL^{1/5}\sqrt{\log(\mathrm e+L)}
 \|\sqrt\rho\dot u\|_{L^2}\|\nabla\theta\|_{L^2}
\leq CL^{1/4}\|\sqrt\rho\dot u\|_{L^2}
 \|\nabla\theta\|_{L^2}.
\end{aligned}
\end{equation*}

Let $\phi=\theta-m$ and $\mathcal H=Q-P\div u$.
By \eqref{vac:q} and $\nu\div u=G+P$, we have
\begin{equation}\label{tr:source}
 \mathcal H=\mu\omega^2+4\mu\nabla u^1\cdot\nabla^\perp u^2
 +G\div u.
\end{equation}
Multiplying $(\ref{fns})_3$ by $2\phi$, integrating by parts
and using $\int\rho\phi\,dx=0$ and the div--curl estimate
\cite{CLMS}, we obtain
\begin{equation}\label{tr:phiH}
\begin{aligned}
 J'+2\|\nabla\theta\|_{L^2}^2
=2\int\phi\mathcal H\,dx
 &\leq C\|\nabla u\|_{L^2}\|\phi(G,\omega)\|_{L^2}
 +C\|\nabla u\|_{L^2}^2\|\nabla\theta\|_{L^2}\\
 &\leq\|\nabla\theta\|_{L^2}^2
 +C\sqrt L\|\nabla u\|_{L^2}^2\|\sqrt\rho\dot u\|_{L^2}^2
 +C\|\nabla u\|_{L^2}^4.
\end{aligned}
\end{equation}
This, together with \eqref{lt:basic}, gives
\begin{equation}\label{tr:coupled}
 J'+\|\nabla\theta\|_{L^2}^2
 \leq\frac{C\sqrt L}{t}\|\sqrt\rho\dot u\|_{L^2}^2
 +C\|\nabla u\|_{L^2}^4.
\end{equation}

To take advantage of the factor $r(t)$ in \eqref{v4:A}, we set
\begin{equation*}
 F=\ell^2 A+J.
\end{equation*}
By \eqref{lt:basic} and \eqref{eq:variance}, for $1\leq t\leq T$,
\begin{equation*}
 F(t)\leq C\frac{\ell^2}t+C\frac{\mathcal L(t)}{z(t)}\leq C.
\end{equation*}
Since $\nu\div u=G+P$, we deduce from \eqref{lt:rho} that
\begin{equation}\label{tr:ubasic}
\begin{aligned}
 \|\nabla u\|_{L^2}^2
=\|\div u\|_{L^2}^2+\|\omega\|_{L^2}^2
\leq CA+\frac C{\nu^2}\|\rho\|_{L^\infty}(J+Mm^2)
 \leq C(A+h^2).
\end{aligned}
\end{equation}
This, together with $A\leq C/t$, yields
\begin{equation*}
 \|\nabla u\|_{L^2}^4+A^2
 \leq CA^2+Ch^4\leq\frac{CF}t+Ch^4,\quad
 \frac A\nu=\frac{\ell^2 A}{\nu+t}\leq\frac Ft.
\end{equation*}
Multiplying \eqref{v4:A} by $\ell^2$, adding the resulting
inequality to \eqref{tr:coupled} and noticing that
$\ell^2r(t)\leq C$ and $(\ell^2)'=1/\nu$, we obtain
\begin{equation*}
\begin{aligned}
F'+\ell^2\|\sqrt\rho\dot u\|_{L^2}^2
 +\|\nabla\theta\|_{L^2}^2
\leq\frac{CF}t
 +\frac{C\sqrt L}t\|\sqrt\rho\dot u\|_{L^2}^2
 +\frac C{\nu^2}\|\nabla\theta\|_{L^2}^2+Ch^4.
\end{aligned}
\end{equation*}
On the other hand, by \eqref{tr:basic},
\begin{equation*}
 F\leq C\sqrt L\left(\ell^2\|\sqrt\rho\dot u\|_{L^2}^2
 +\|\nabla\theta\|_{L^2}^2\right).
\end{equation*}
Since, by \eqref{tr:density},
\begin{equation*}
 \frac{\sqrt L}t\leq Ct^{\sigma/2-1}\to0
 \quad\text{as}\quad t\to\infty,
\end{equation*}
taking $t_0$ and $\nu_1$ sufficiently large, we obtain,
for $t_0\leq t\leq T$,
\begin{equation}\label{tr:ode}
 F'+c\left(\frac F{\sqrt L}
 +\ell^2\|\sqrt\rho\dot u\|_{L^2}^2
 +\|\nabla\theta\|_{L^2}^2\right)\leq Ch^4.
\end{equation}

We now prove that $L(t)\leq C$.
For $t\geq2t_0$ and $t/2\leq s\leq t$, noticing that
\begin{equation*}
 L(s)\leq L(t),\quad h(s)\leq\sqrt2h(t),
\end{equation*}
we deduce from \eqref{tr:ode} that
\begin{equation*}
 F'(s)+\frac c{\sqrt{L(t)}}F(s)\leq Ch(t)^4.
\end{equation*}
It follows from Gronwall's inequality and $F(t/2)\leq C$ that
\begin{equation}\label{tr:integrated}
\begin{aligned}
 F(t)
 &\leq F(t/2)e^{-\frac{ct}{2\sqrt{L(t)}}}
 +Ch(t)^4\int_{t/2}^t
 e^{-\frac{c(t-s)}{\sqrt{L(t)}}}ds\\
 &\leq Ce^{-ct/\sqrt{L(t)}}+C\sqrt{L(t)}h(t)^4\\
 &\leq C\left(t^{-4}+h(t)^2\right),
\end{aligned}
\end{equation}
where in the last inequality we have used \eqref{tr:density}
and the fact that
\begin{equation*}
 e^{-ct/\sqrt{L(t)}}\leq e^{-ct^{1-\sigma/2}}\leq Ct^{-4},\quad
 \sqrt{L(t)}h(t)^2\leq Ct^{\sigma/2-1}\leq C.
\end{equation*}
Since $F$ is bounded, the last two inequalities in
\eqref{tr:integrated} also hold for
$1\leq t\leq\min\{2t_0,T\}$ by enlarging $C$.

Since $\int\rho u\,dx=0$, it follows from \eqref{tr:poin},
\eqref{tr:ubasic} and \eqref{tr:integrated} that
\begin{equation*}
\begin{aligned}
 \sqrt K
\leq C\sqrt{\log(\mathrm e+L)}\|\nabla u\|_{L^2}
\leq C\sqrt{\log(\mathrm e+L)}\left(\sqrt F+h\right)
\leq C\sqrt{\log(\mathrm e+L)}\left(t^{-2}+h\right).
\end{aligned}
\end{equation*}
On the other hand, as in the proof of \eqref{v4:moment-1},
for any $1<\gamma<\min\{a_0,2\}$, we have
\begin{equation}\label{tr:momentvel}
 \frac d{dt}\left(\int\rho\langle x\rangle^\gamma dx\right)^{1/\gamma}
 \leq C_\gamma\sqrt K.
\end{equation}
Taking $\gamma=\sigma$, integrating \eqref{tr:momentvel} over
$[1,t]$ and noting that $\ell'=h/2$, we obtain
\begin{equation*}
\begin{aligned}
 \left(\int\rho\langle x\rangle^\sigma dx\right)^{1/\sigma}
 &\leq C+C\int_1^t\sqrt{K(s)}\,ds\\
 &\leq C+C\sqrt{\log(\mathrm e+L(t))}
 \int_1^t\left(s^{-2}+h(s)\right)ds\\
 &\leq C\ell(t)\sqrt{\log(\mathrm e+L(t))}.
\end{aligned}
\end{equation*}
Dividing by $\ell(t)$ and using the definition of $L(t)$, we get
\begin{equation*}
 L(t)\leq C\big(\log(\mathrm e+L(t))\big)^{\sigma/2},
\end{equation*}
which gives
\begin{equation*}
 \sup_{1\leq t\leq T}L(t)\leq C.
\end{equation*}

With the above estimate at hand, we deduce from
\eqref{tr:integrated} that
\begin{equation*}
 F(t)=\ell^2 A+J\leq Ce^{-ct}+Ch^4.
\end{equation*}
Moreover, integrating \eqref{tr:ode} over $[t,t_+]$ and
noticing that $\ell(s)\geq\ell(t)$ and $h(s)\leq h(t)$ for
$s\geq t$, we obtain
\begin{equation*}
\begin{aligned}
 &\ell(t)^2 A(t)+J(t)
 +\int_t^{t_+}\left(\ell(s)^2\|\sqrt\rho\dot u\|_{L^2}^2
 +\|\nabla\theta\|_{L^2}^2\right)ds\\
 &\quad\leq CF(t)+C\int_t^{t_+}h(s)^4ds
 \leq Ce^{-ct}+Ch(t)^4,
\end{aligned}
\end{equation*}
which yields \eqref{tr:low-1} and \eqref{tr:low-3}
for $t_0\leq t\leq T$.
For $1\leq t\leq\min\{t_0,T\}$, the same estimates follow
directly from \eqref{lt:basic} and \eqref{eq:variance}.

Furthermore, by \eqref{tr:poin}, \eqref{tr:ubasic}
and \eqref{tr:low-3}, we have
\begin{equation*}
 K+\|\nabla u\|_{L^2}^2
 \leq C\|\nabla u\|_{L^2}^2
 \leq C(A+h^2)
 \leq Ce^{-ct}+Ch^2,
\end{equation*}
which proves \eqref{tr:low-2}.

Finally, for any $1<\sigma<\min\{a_0,2\}$, integrating
\eqref{tr:momentvel} and using \eqref{tr:low-2}, we get
\begin{equation*}
\begin{aligned}
 \left(\int\rho\langle x\rangle^\sigma dx\right)^{1/\sigma}
\leq C_\sigma+C_\sigma\int_1^t\sqrt{K(s)}\,ds
\leq C_\sigma+C_\sigma\int_1^t(e^{-cs}+h(s))ds
\leq C_\sigma\ell(t).
\end{aligned}
\end{equation*}
This proves \eqref{tr:scale} and completes the proof of
Lemma~\ref{lem:decay-low}.
\end{proof}

In what follows, we fix $\sigma=(1+\min\{a_0,2\})/2$ and
$\eta=\sigma/10$. By \eqref{tr:scale}, $L(t)\leq C$ for
$1\leq t\leq T$. We next estimate the material derivatives of
$u$ and $\theta$.

\begin{lemma}\label{lem:decay-high}
For $1\leq t\leq T$, we have
\begin{equation}\label{tr:mid}
\begin{aligned}
 &\ell^2\|\sqrt\rho\dot u\|_{L^2}^2
 +\|\nabla\theta\|_{L^2}^2
 +\int_t^{t_+}\|\sqrt\rho\dot\theta\|_{L^2}^2ds\\
 &\quad+\int_t^{t_+}\ell^2\left(\|\nabla\dot u\|_{L^2}^2
 +\nu\|D_t(\div u)+(\div u)^2\|_{L^2}^2\right)ds
 \leq Ce^{-ct}+Ch^4.
\end{aligned}
\end{equation}
Moreover, for a.e. $t\in[1,T]$,
\begin{equation}\label{tr:thermal-tail}
 \|\sqrt\rho\dot\theta\|_{L^2}
 \leq Ce^{-ct}+\frac{C}{\nu(\nu+t)^2}.
\end{equation}
\end{lemma}

\begin{proof}
First, it follows from \eqref{eq:coarse-material} and
\eqref{eq:theta-coarse} that, for $1\leq t\leq T$,
\begin{equation*}
 \|\theta\|_{L^\infty}+E_1+\|\sqrt\rho\dot\theta\|_{L^2}^2\leq C.
\end{equation*}
Set $Z_0=\|\sqrt\rho\dot u\|_{L^2}+h$.
Since $P=R\rho\theta$ and $\ell P^\sharp/\nu=Rhn\theta^\sharp$,
we deduce from \eqref{tr:density}, \eqref{tr:flux} and the
Sobolev inequality that
\begin{equation*}
\begin{aligned}
\|\langle y\rangle^\eta\ell(G,\omega,P/\nu)^\sharp\|_{L^2_y}
 +\|\ell(G,\omega,P/\nu)^\sharp\|_{L^4_y}
\leq C\|\sqrt\rho\dot u\|_{L^2}
 +Ch\left(\|\langle y\rangle^\eta n\|_{L^2_y}
 +\|n\|_{L^4_y}\right)
 \leq CZ_0.
\end{aligned}
\end{equation*}
Thus, by $\nu\div u=G+P$ and the boundedness of the Riesz
transforms on $L^2(\langle y\rangle^{2\eta}dy)$ and $L^4$,
we obtain
\begin{equation}\label{tr:mult-1}
 \|\langle x/\ell\rangle^\eta(G,\nabla u)\|_{L^2}
 +\ell^{1/2}\|(G,\nabla u)\|_{L^4}\leq CZ_0.
\end{equation}
This, together with \eqref{v4:lim-weight-int}, yields, for any
$f\in D^{1,2}$,
\begin{equation}\label{tr:mult-2}
 \|f(G,\nabla u)\|_{L^2}
 \leq CZ_0\left(\|\nabla f\|_{L^2}
 +|\langle f\rangle_\rho|\right).
\end{equation}
Moreover, by $(\ref{fns})_3$, \eqref{lt:rho}, \eqref{tr:source}
and \eqref{tr:mult-1}, we have
\begin{equation}\label{tr:heatbound}
\begin{aligned}
 \ell\|\nabla^2\theta\|_{L^2}
\leq C\ell\|\rho\dot\theta\|_{L^2}
 +C\ell\|(G,\nabla u)\|_{L^4}^2
\leq C\left(\|\sqrt\rho\dot\theta\|_{L^2}+Z_0^2\right).
\end{aligned}
\end{equation}

Noticing that
\begin{equation*}
 G\div u=\frac{G^2}{\nu}+\frac R\nu\rho\theta G,
\end{equation*}
we set
\begin{equation*}
 W=\dot\theta-\frac R\nu\theta G,\quad
 \mathcal H_*=\mu\omega^2+4\mu\nabla u^1\cdot\nabla^\perp u^2
 +\frac{G^2}{\nu}.
\end{equation*}
Then, by \eqref{tr:source}, $(\ref{fns})_3$ can be rewritten as
\begin{equation}\label{tr:corrected-heat}
 \rho W-\Delta\theta=\mathcal H_*.
\end{equation}
Integrating \eqref{tr:corrected-heat} over $\mathbb R^2$ and
using $\int\nabla u^1\cdot\nabla^\perp u^2dx=0$, we get
\begin{equation}\label{tr:corrected-mean}
 M\langle W\rangle_\rho=\int\mathcal H_*\,dx
 =\mu\|\omega\|_{L^2}^2+\frac1\nu\|G\|_{L^2}^2=A.
\end{equation}

For simplicity, we denote
\begin{equation*}
\begin{aligned}
 \mathcal F = \ell^2\|\sqrt\rho\dot u\|_{L^2}^2
 +\|\nabla\theta\|_{L^2}^2,\quad
 \mathcal D = \ell^2\left(\|\nabla\dot u\|_{L^2}^2
 +\nu\|b_1\|_{L^2}^2\right)+\|\sqrt\rho\dot\theta\|_{L^2}^2,
\end{aligned}
\end{equation*}
where $b_1=D_t(\div u)+(\div u)^2$.
Since
\begin{equation*}
 \dot G+G\div u=\nu b_1-R\rho\dot\theta,\quad
 \dot\omega+\omega\div u=\curl\dot u,
\end{equation*}
as in the proof of Lemma~\ref{vac:mat1}, we have
\begin{equation*}
\begin{aligned}
 \dot{\mathcal H}_*+\mathcal H_*\div u
 &=2\mu\omega\curl\dot u+2Gb_1
 -\left(\mu\omega^2+\frac{G^2}\nu\right)\div u
 -\frac{2R}\nu\rho G\dot\theta\\
 &\quad+4\mu\left(\nabla\dot u^1\cdot\nabla^\perp u^2
 +\nabla u^1\cdot\nabla^\perp\dot u^2\right).
\end{aligned}
\end{equation*}
Thus, by H\"older's inequality, \eqref{lt:rho},
\eqref{tr:mult-1} and \eqref{tr:mult-2}, for any $f\in D^{1,2}$,
\begin{equation}\label{tr:lambda}
\begin{aligned}
 \int|f||\dot{\mathcal H}_*+\mathcal H_*\div u|dx
&\leq C\|f(G,\nabla u)\|_{L^2}
 \left(\|\nabla\dot u\|_{L^2}+\|b_1\|_{L^2}
 +\|(G,\nabla u)\|_{L^4}^2+\frac1\nu\|\rho\dot\theta\|_{L^2}\right)\\
&\leq\frac{CZ_0}\ell
 \left(\|\nabla f\|_{L^2}+|\langle f\rangle_\rho|\right)
 \left(\mathcal D^{1/2}+Z_0^2\right).
\end{aligned}
\end{equation}

We now prove \eqref{tr:mid}.
First, by \eqref{lt:rho}, \eqref{tr:flux} and
$\|\theta\|_{L^\infty}\leq C$, we have
\begin{equation}\label{tr:correction}
 \ell\|\nabla G\|_{L^2}+\|G\|_{L^2}
 \leq C\|\sqrt\rho\dot u\|_{L^2},\quad
 \frac R\nu\|\sqrt\rho\theta G\|_{L^2}
 \leq Ch\|\sqrt\rho\dot u\|_{L^2}.
\end{equation}
Multiplying \eqref{v4:hdotu} by $\ell^2$ and using
\eqref{tr:mult-1} and \eqref{tr:correction}, we get
\begin{equation}\label{tr:acc-1}
 \ell^2 E_u'+c\ell^2\left(\|\nabla\dot u\|_{L^2}^2
 +\nu\|b_1\|_{L^2}^2\right)
 \leq CZ_0^4+\frac C\nu\|\sqrt\rho\dot\theta\|_{L^2}^2.
\end{equation}

On the other hand, letting $\phi=\theta-m$, we have by
\eqref{tr:corrected-mean}
\begin{equation*}
 \int\mathcal H_*\dot\theta\,dx
 =\frac d{dt}\int\phi\mathcal H_*\,dx
 -\int\phi(\dot{\mathcal H}_*+\mathcal H_*\div u)dx+m'A.
\end{equation*}
Multiplying \eqref{tr:corrected-heat} by $\dot\theta$ and
integrating by parts, we obtain
\begin{equation*}
\begin{aligned}
 &\frac d{dt}\left(\frac12\|\nabla\theta\|_{L^2}^2
 -\int\phi\mathcal H_*\,dx\right)+\|\sqrt\rho\dot\theta\|_{L^2}^2\\
 &\leq C\|\nabla u\|_{L^2}\|\nabla\theta\|_{L^4}^2
 +\int|\phi||\dot{\mathcal H}_*+\mathcal H_*\div u|dx
+|m'|A+\frac R\nu\|\sqrt\rho\theta G\|_{L^2}
 \|\sqrt\rho\dot\theta\|_{L^2}.
\end{aligned}
\end{equation*}
Noticing that
\begin{equation*}
 |m'|=|\langle\dot\theta\rangle_\rho|
 \leq M^{-1/2}\|\sqrt\rho\dot\theta\|_{L^2},\quad
 \langle\phi\rangle_\rho=0,\quad
 A\leq C\|\sqrt\rho\dot u\|_{L^2}^2,
\end{equation*}
we deduce from \eqref{tr:mult-1}, \eqref{tr:heatbound},
\eqref{tr:lambda}, \eqref{tr:correction} and the
Gagliardo--Nirenberg inequality that the right-hand side
of the above inequality is bounded by
\begin{equation}\label{tr:thetad}
\begin{aligned}
\frac{CZ_0}\ell\|\nabla\theta\|_{L^2}
 \left(\mathcal D^{1/2}+Z_0^2\right)
 +CZ_0^2\|\sqrt\rho\dot\theta\|_{L^2}
 &\leq\varepsilon\mathcal D
 +C_\varepsilon\left(\|\nabla\theta\|_{L^2}^2+Z_0^4\right)\\
 &\leq\varepsilon\mathcal D+C_\varepsilon(\mathcal F+h^4),
\end{aligned}
\end{equation}
where we have used $Z_0\leq C$ and
$Z_0^4\leq C(\|\sqrt\rho\dot u\|_{L^2}^2+h^4)$.

Set
\begin{equation*}
 \mathcal E=\ell^2 E_u+\frac12\|\nabla\theta\|_{L^2}^2
 -\int\phi\mathcal H_*\,dx.
\end{equation*}
By the div--curl estimate \cite{CLMS}, \eqref{tr:low-2},
\eqref{tr:low-3} and \eqref{tr:correction}, we have
\begin{equation}\label{tr:compare}
\begin{aligned}
 \left|\mathcal E-\frac12\mathcal F\right|
 &\leq\ell^2\left|\int GS_1dx\right|
 +\left|\int\phi\mathcal H_*\,dx\right|\\
 &\leq C\left(\ell^2\|\nabla G\|_{L^2}
 +\|\nabla\theta\|_{L^2}\right)\|\nabla u\|_{L^2}^2
 +\|\phi\|_{L^\infty}A\\
 &\leq C\mathcal F^{1/2}\|\nabla u\|_{L^2}^2+CA\\
 &\leq\frac14\mathcal F+C(e^{-ct}+h^4).
\end{aligned}
\end{equation}
Similarly,
\begin{equation*}
 \ell^2|E_u|\leq C(\mathcal F+e^{-ct}+h^4).
\end{equation*}
Thus, adding the above differential inequalities for $E_u$
and $\|\nabla\theta\|_{L^2}^2$ and using $(\ell^2)'=1/\nu$,
we obtain, for $\varepsilon$ sufficiently small and $\nu$
sufficiently large,
\begin{equation}\label{tr:gronwall}
 \mathcal E'+c\mathcal D\leq C(\mathcal F+e^{-ct}+h^4).
\end{equation}

For $2\leq t\leq T$, it follows from \eqref{tr:low-1} and
\eqref{tr:low-3} that
\begin{equation*}
 \int_{t-1}^{t_+}\mathcal F(s)ds
 \leq C(e^{-ct}+h(t)^4),
\end{equation*}
where we have used $\ell^2e^{-ct}\leq Ce^{-ct/2}$.
Thus, there exists some $s\in[t-1,t]$ such that
\begin{equation*}
 \mathcal F(s)\leq C(e^{-ct}+h(t)^4).
\end{equation*}
Integrating \eqref{tr:gronwall} over $[s,\tau]$ for
$t\leq\tau\leq t_+$ and using \eqref{tr:compare}, we obtain
\begin{equation*}
\begin{aligned}
 \sup_{t\leq\tau\leq t_+}\mathcal F(\tau)
 +\int_t^{t_+}\mathcal D(\tau)d\tau
\leq C\mathcal F(s)
 +C\int_{t-1}^{t_+}\mathcal F(\tau)d\tau
 +C(e^{-ct}+h(t)^4)
\leq C(e^{-ct}+h(t)^4).
\end{aligned}
\end{equation*}
For $1\leq t\leq\min\{2,T\}$, the same estimate follows by
taking $s=1$ and using \eqref{eq:coarse-material}.
This proves \eqref{tr:mid}.

It remains to prove \eqref{tr:thermal-tail}.
By \eqref{tr:mid}, we have
\begin{equation}\label{tr:small}
 \ell\|\sqrt\rho\dot u\|_{L^2}+\|\nabla\theta\|_{L^2}
 \leq Ce^{-ct}+Ch^2,\quad
 Z_0\leq Ce^{-ct}+Ch.
\end{equation}
Thus, by \eqref{tr:correction} and $\|\theta\|_{L^\infty}\leq C$,
\begin{equation*}
 \frac R\nu\left(\|\sqrt\rho\theta G\|_{L^2}
 +\|\theta\nabla G\|_{L^2}\right)
 \leq Ch\|\sqrt\rho\dot u\|_{L^2}
 \leq Ce^{-ct}+\frac{Ch^3}\ell.
\end{equation*}
Moreover, taking $f=\nabla\theta$ in \eqref{tr:mult-2} and
noticing that
\begin{equation*}
 |\langle\nabla\theta\rangle_\rho|
 \leq\frac1M\|\rho\|_{L^2}\|\nabla\theta\|_{L^2}
 \leq C\ell^{-1}\|\nabla\theta\|_{L^2},
\end{equation*}
we deduce from \eqref{tr:heatbound} and \eqref{tr:small} that
\begin{equation}\label{tr:thetaG}
\begin{aligned}
 \frac R\nu\|\nabla(\theta G)\|_{L^2}
 +\||\nabla u||\nabla\theta|\|_{L^2}
 &\leq\frac R\nu\|\theta\nabla G\|_{L^2}
 +CZ_0\left(\|\nabla^2\theta\|_{L^2}
 +\ell^{-1}\|\nabla\theta\|_{L^2}\right)\\
 &\leq\frac{CZ_0}\ell
 \left(\|\sqrt\rho\dot\theta\|_{L^2}
 +Z_0^2+\|\nabla\theta\|_{L^2}\right)
 +Ce^{-ct}+\frac{Ch^3}\ell\\
 &\leq\frac{CZ_0}\ell\|\sqrt\rho\dot\theta\|_{L^2}
 +Ce^{-ct}+\frac{Ch^3}\ell.
\end{aligned}
\end{equation}

Applying $\partial_t+\div(u\,\cdot)$ to \eqref{tr:corrected-heat}
as in \eqref{eq:mat-heat}, we obtain
\begin{equation}\label{tr:corrected-mat}
\begin{aligned}
 \rho\dot W-\Delta W
=\div\left(\big((\div u)I-2D(u)\big)\nabla\theta
 +\frac R\nu\nabla(\theta G)\right)
+\dot{\mathcal H}_*+\mathcal H_*\div u.
\end{aligned}
\end{equation}
Multiplying \eqref{tr:corrected-mat} by $W$, integrating by parts
and using \eqref{tr:lambda} with $f=W$, \eqref{tr:corrected-mean}
and \eqref{tr:thetaG}, we get
\begin{equation*}
\begin{aligned}
 &\frac12\frac d{dt}\|\sqrt\rho W\|_{L^2}^2+\|\nabla W\|_{L^2}^2\\
 &\quad\leq C\|\nabla W\|_{L^2}
 \left(\frac{Z_0}\ell\|\sqrt\rho\dot\theta\|_{L^2}
 +e^{-ct}+\frac{h^3}\ell\right)
+\frac{CZ_0}\ell\left(\|\nabla W\|_{L^2}+A\right)
 \left(\mathcal D^{1/2}+Z_0^2\right)\\
 &\quad\leq\frac12\|\nabla W\|_{L^2}^2
 +\frac{CZ_0^2}{\ell^2}\mathcal D
 +Ce^{-ct}+\frac{Ch^6}{\ell^2},
\end{aligned}
\end{equation*}
where in the last inequality we have used \eqref{tr:low-3},
\eqref{tr:small} and Young's inequality.
On the other hand, by \eqref{tr:poin} and \eqref{tr:corrected-mean},
\begin{equation*}
\begin{aligned}
 \|\sqrt\rho W\|_{L^2}^2
=\int\rho|W-\langle W\rangle_\rho|^2dx+\frac{A^2}M
\leq C\|\nabla W\|_{L^2}^2
 +Ce^{-ct}+\frac{Ch^8}{\ell^4}.
\end{aligned}
\end{equation*}
Consequently,
\begin{equation}\label{tr:wdiff}
 \frac d{dt}\|\sqrt\rho W\|_{L^2}^2+c\|\sqrt\rho W\|_{L^2}^2
 \leq\frac{CZ_0^2}{\ell^2}\mathcal D
 +Ce^{-ct}+\frac{Ch^6}{\ell^2}.
\end{equation}

For $2\leq t\leq T$, dividing $[t/2,t]$ into intervals of length
at most one, we deduce from \eqref{tr:mid} that
\begin{equation*}
\begin{aligned}
 \int_{t/2}^t e^{-c(t-s)}\mathcal D(s)ds
\leq C\sum_{k=0}^\infty e^{-ck}
 \left(e^{-ct/2}+h(t)^4\right)
\leq C(e^{-ct}+h(t)^4),
\end{aligned}
\end{equation*}
where we have used $h(s)\leq\sqrt2h(t)$ for $t/2\leq s\leq t$.
Moreover, by \eqref{eq:coarse-material} and \eqref{tr:correction},
$\|\sqrt\rho W(t/2)\|_{L^2}\leq C$.
Thus, applying Gronwall's inequality to \eqref{tr:wdiff}
over $[t/2,t]$ and using \eqref{tr:small}, we obtain
\begin{equation*}
\begin{aligned}
 \|\sqrt\rho W(t)\|_{L^2}^2
 &\leq Ce^{-ct}+\frac{Ch(t)^6}{\ell(t)^2}
+\frac C{\ell(t)^2}\left(e^{-ct}+h(t)^2\right)
 \int_{t/2}^t e^{-c(t-s)}\mathcal D(s)ds\\
 &\leq Ce^{-ct}+\frac{Ch(t)^6}{\ell(t)^2}.
\end{aligned}
\end{equation*}
Finally, by \eqref{tr:correction} and \eqref{tr:small},
\begin{equation*}
\begin{aligned}
 \|\sqrt\rho\dot\theta\|_{L^2}
\leq\|\sqrt\rho W\|_{L^2}
 +\frac R\nu\|\sqrt\rho\theta G\|_{L^2}
\leq Ce^{-ct}+\frac{Ch^3}\ell
 =Ce^{-ct}+\frac C{\nu(\nu+t)^2}.
\end{aligned}
\end{equation*}
For $1\leq t\leq\min\{2,T\}$, \eqref{tr:thermal-tail} follows
directly from \eqref{eq:coarse-material}.
This completes the proof of Lemma~\ref{lem:decay-high}.
\end{proof}

\begin{lemma}\label{lem:decay-final}
For any $2\leq j<\infty$ and $1\leq t\leq T$, we have
\begin{equation}\label{tr:rates-1}
 \|u\|_{L^\infty}+\ell^{1-2/j}\|\nabla u\|_{L^j}
 \leq C_j(e^{-ct}+h),
\end{equation}
and
\begin{equation}\label{tr:rates-2}
 \|\theta-\theta_\infty\|_{L^\infty}
 +\ell^{1-2/j}\|\nabla\theta\|_{L^j}
 \leq C_j(e^{-ct}+h^2).
\end{equation}
Moreover,
\begin{equation}\label{tr:rates-3}
 \|\widetilde u\|_{L^\infty}+\|\nabla\widetilde u\|_{L^2}
 \leq Ce^{-ct}+\frac{Ch^2}\ell.
\end{equation}
In particular, there exists a positive constant $C_*$ independent
of $\nu$ and $T$ such that, for $C_*\log\nu\leq t\leq T$,
\begin{equation}\label{tr:late-1}
 \|u\|_{L^\infty}+\|\sqrt\rho u\|_{L^2}
 +\|\nabla u\|_{L^2}\leq Ch,
\end{equation}
and
\begin{equation}\label{tr:late-2}
 \|\theta-\theta_\infty\|_{L^\infty}
 +\|\nabla\theta\|_{L^2}\leq Ch^2.
\end{equation}
\end{lemma}

\begin{proof}
Let $p=2/(1+\eta)$. Taking $\varepsilon=\ell$ and $L_1=2\ell$
in \eqref{eq:split}, we have
\begin{equation}\label{tr:oscillation}
 \|f-\langle f\rangle_\rho\|_{L^\infty}
 \leq C\left(\ell^{-\eta}\|\nabla f\|_{L^p}
 +\|\nabla f\|_{L^2}+\ell^{1/2}\|\nabla f\|_{L^4}\right).
\end{equation}
Moreover, since $2\eta<\sigma$, it follows from \eqref{tr:scale} that
\begin{equation*}
 \int\rho\langle x/\ell\rangle^{2\eta}dx
 \leq C\int\rho\left(1+\ell^{-\sigma}\langle x\rangle^\sigma\right)dx
 \leq C.
\end{equation*}

First, we prove \eqref{tr:rates-2}. By \eqref{tr:heatbound},
\eqref{tr:small} and \eqref{tr:thermal-tail}, we have
\begin{equation*}
\begin{aligned}
 \|\nabla\theta\|_{L^2}+\ell\|\nabla^2\theta\|_{L^2}
\leq C\left(\|\nabla\theta\|_{L^2}
 +\|\sqrt\rho\dot\theta\|_{L^2}+Z_0^2\right)
\leq Ce^{-ct}+Ch^2.
\end{aligned}
\end{equation*}
Thus, by the Gagliardo--Nirenberg inequality, for any $2<j<\infty$,
\begin{equation*}
 \ell^{1-2/j}\|\nabla\theta\|_{L^j}
 \leq C_j\|\nabla\theta\|_{L^2}^{2/j}
 \left(\ell\|\nabla^2\theta\|_{L^2}\right)^{1-2/j}
 \leq C_j(e^{-ct}+h^2).
\end{equation*}
On the other hand, noticing that $\int\Delta\theta\,dx=0$,
we deduce from \eqref{pre:potential-gradient}, $(\ref{fns})_3$,
\eqref{tr:source} and \eqref{tr:mult-1} that
\begin{equation*}
\begin{aligned}
 \ell^{-\eta}\|\nabla\theta\|_{L^p}
 &\leq C\int\langle x/\ell\rangle^\eta|\Delta\theta|dx\\
 &\leq C\int\langle x/\ell\rangle^\eta
 \left(\rho|\dot\theta|+|\nabla u|^2+G^2\right)dx\\
 &\leq C\left(\int\rho\langle x/\ell\rangle^{2\eta}dx\right)^{1/2}
 \|\sqrt\rho\dot\theta\|_{L^2}
 +C\|\langle x/\ell\rangle^\eta(G,\nabla u)\|_{L^2}^2\\
 &\leq C\left(\|\sqrt\rho\dot\theta\|_{L^2}+Z_0^2\right)\\
 &\leq Ce^{-ct}+Ch^2.
\end{aligned}
\end{equation*}
This, together with \eqref{tr:oscillation}, \eqref{lt:kinetic}
and \eqref{tr:low-2}, yields
\begin{equation*}
 \|\theta-\theta_\infty\|_{L^\infty}
 \leq\|\theta-m\|_{L^\infty}+\frac KM
 \leq Ce^{-ct}+Ch^2,
\end{equation*}
which proves \eqref{tr:rates-2}.

Next, we estimate $u$ and $\widetilde u$.
Since $\nabla G+\mu\nabla^\perp\omega=\rho\dot u$ and
$\int\rho\dot u\,dx=0$, applying \eqref{pre:potential-gradient}
to each component of $\rho\dot u$, we obtain
\begin{equation*}
\begin{aligned}
 \ell^{-\eta}\|(G,\omega)\|_{L^p}
\leq C\int\langle x/\ell\rangle^\eta\rho|\dot u|dx
\leq C\left(\int\rho\langle x/\ell\rangle^{2\eta}dx\right)^{1/2}
 \|\sqrt\rho\dot u\|_{L^2}
 \leq C\|\sqrt\rho\dot u\|_{L^2}.
\end{aligned}
\end{equation*}
Moreover, by \eqref{tr:flux} and the Sobolev inequality,
for any $2\leq j<\infty$,
\begin{equation*}
\begin{aligned}
 \ell^{1-2/j}\|(G,\omega)\|_{L^j}
 &=\|\ell(G,\omega)^\sharp\|_{L^j_y}\\
 &\leq C_j\left(\|(G,\omega)\|_{L^2}
 +\ell\|\nabla(G,\omega)\|_{L^2}\right)\\
 &\leq C_j\|\sqrt\rho\dot u\|_{L^2}.
\end{aligned}
\end{equation*}

Recalling that
\begin{equation*}
 \nu\div u=G+R\rho\theta,\quad
 \nu\div\widetilde u=G+R\rho(\theta-\theta_\infty),\quad
 \curl\widetilde u=\curl u=\omega,
\end{equation*}
we deduce from \eqref{lt:rho} and the above estimates
that, for $j=p$ or $2\leq j<\infty$,
\begin{equation*}
\begin{aligned}
 \ell^{1-2/j}\|\nabla u\|_{L^j}
 &\leq C_j\left(\|\sqrt\rho\dot u\|_{L^2}
 +\frac{\ell^{1-2/j}}\nu\|\rho\|_{L^j}
 \|\theta\|_{L^\infty}\right)\\
 &\leq C_j\left(\|\sqrt\rho\dot u\|_{L^2}+h\right)\\
 &\leq C_j(e^{-ct}+h),
\end{aligned}
\end{equation*}
and
\begin{equation*}
\begin{aligned}
 \ell^{1-2/j}\|\nabla\widetilde u\|_{L^j}
 &\leq C_j\left(\|\sqrt\rho\dot u\|_{L^2}
 +\frac{\ell^{1-2/j}}\nu\|\rho\|_{L^j}
 \|\theta-\theta_\infty\|_{L^\infty}\right)\\
 &\leq C_j\left(\|\sqrt\rho\dot u\|_{L^2}
 +h\|\theta-\theta_\infty\|_{L^\infty}\right)\\
 &\leq C_j\left(e^{-ct}+\frac{h^2}\ell+h^3\right)\\
 &\leq C_j\left(e^{-ct}+\frac{h^2}\ell\right),
\end{aligned}
\end{equation*}
where we have used \eqref{tr:small}, \eqref{tr:rates-2} and
$h\ell=1/\nu\leq1$.

Since the kernel in \eqref{tr:velocity} is odd, we have
\begin{equation*}
 \int\rho\mathcal B[\rho]\,dx
 =\frac1{2\pi}\iint\frac{x-y}{|x-y|^2}
 \rho(x)\rho(y)\,dxdy=0.
\end{equation*}
Hence, by \eqref{v4:basic},
\begin{equation*}
 \langle\widetilde u\rangle_\rho=\langle u\rangle_\rho=0.
\end{equation*}
Applying \eqref{tr:oscillation} to $u$ and $\widetilde u$,
respectively, we obtain
\begin{equation*}
 \|u\|_{L^\infty}\leq Ce^{-ct}+Ch,\quad
 \|\widetilde u\|_{L^\infty}\leq Ce^{-ct}+\frac{Ch^2}\ell,
\end{equation*}
which proves \eqref{tr:rates-1} and \eqref{tr:rates-3}.

By \eqref{v4:hp1}, \eqref{v4:hp2} and \eqref{v4:lim-anchor},
$u$ and $\theta$ are continuous in $L^2_{\rm loc}$ for $t>0$.
The same holds for $\widetilde u$ since
$\rho\in C([0,T];L^1\cap L^\infty)$ and
\begin{equation*}
 \|\mathcal B[f]\|_{L^\infty}
 \leq C\left(\|f\|_{L^1}+\|f\|_{L^\infty}\right).
\end{equation*}
Thus, by lower semicontinuity, \eqref{tr:rates-1}--\eqref{tr:rates-3}
hold for every $1\leq t\leq T$.

Finally, for $t\geq C_*\log\nu$ with $C_*$ sufficiently large,
we have
\begin{equation*}
 \frac\ell{h^2}e^{-ct}
 =\nu^2\left(1+\frac t\nu\right)^{3/2}e^{-ct}
 \leq C\nu^2e^{-ct/2}\leq C.
\end{equation*}
This, together with \eqref{tr:rates-1}, \eqref{tr:rates-2} and
$\|\sqrt\rho u\|_{L^2}\leq\sqrt M\|u\|_{L^\infty}$, gives
\eqref{tr:late-1} and \eqref{tr:late-2}.
The proof of Lemma~\ref{lem:decay-final} is completed.
\end{proof}

\section{Proofs of Theorems~\ref{th:global}--\ref{expa:incompressible}}
\label{sec:main-proofs}

This section is devoted to the proofs of our main results.

\subsection{Proof of Theorem~\ref{th:global}}\label{sec:existence}

We first prove the global existence of strong solutions for initial data
satisfying the compatibility condition \eqref{lctcomp}.

\begin{proposition}\label{ex:compatible}
Let the initial data satisfy the assumptions of
Lemma~\ref{lct}. Then, for $\nu\geq\nu_1$ as in
Proposition~\ref{v4:close}, the local strong solution of
Lemma~\ref{lct} exists globally.
\end{proposition}

\begin{proof}
First, by the local existence Lemma~\ref{lct},
there exists a unique strong solution $(\rho,u,\theta)$ on
$\mathbb R^2\times[0,T_0]$ for some $T_0>0$.
Denote by $T^*$ its maximal time of existence.

Since $\rho\in C([0,T_0];W^{1,q})$ and $q>2$,
\eqref{v4:bootstrap} holds for some $0<T<T_0$. Set
\begin{equation*}
 T_1=\sup\{T\in(0,T^*)\mid\eqref{v4:bootstrap}
 \text{ holds on }[0,T]\}.
\end{equation*}
We claim that $T_1=T^*$. Otherwise, Proposition~\ref{v4:close}
gives \eqref{v4:improve} for any $T<T_1$. Letting $T\to T_1^-$,
we obtain
\begin{equation*}
 \left(1+\frac{T_1}{L_\rho\nu}\right)
 \|\rho(T_1)\|_{L^\infty}\leq2\|\rho_0\|_{L^\infty}.
\end{equation*}
Hence, by the continuity of $\rho$, \eqref{v4:bootstrap}
holds on $[0,T_1+\varepsilon]$ for some $\varepsilon>0$,
contradicting the definition of $T_1$.

Finally, we claim that $T^*=\infty$. Otherwise, $T^*<\infty$.
By \eqref{v4:basic} and \eqref{v4:moment-1}, we may choose
$N>0$ sufficiently large such that
\begin{equation*}
 \inf_{0\leq t<T^*}\int_{B_N}\rho\,dx
 \geq M-\frac{C(1+T^*)^\sigma}{N^\sigma}\geq\frac M2.
\end{equation*}
Moreover, it follows from \eqref{v4:hp1}, \eqref{v4:hp2}
and \eqref{v4:lim-strong-reg} with $s=T^*/4$ that
\begin{equation*}
\begin{aligned}
 \mathop{\rm ess\,sup}_{T^*/2<t<T^*}
 \big(\|\bar x^{a_0}\rho\|_{L^1\cap H^1\cap W^{1,q}}
 +\|\sqrt\rho(u,\theta)\|_{L^2}+\|\nabla u\|_{H^1}
+\|\nabla\theta\|_{L^2}+\|\sqrt\rho\dot u\|_{L^2}\big)
 \leq C(T^*,\nu).
\end{aligned}
\end{equation*}
By \eqref{v4:basic}, the total energy is $M\theta_\infty>0$.
Since $(\ref{fns})_2$ gives
\begin{equation*}
 -\mu\Delta u-(\mu+\lambda)\nabla\div u+\nabla P
 =\sqrt\rho(-\sqrt\rho\dot u),
\end{equation*}
the compatibility condition \eqref{lctcomp} holds for a.e.
$s\in(T^*/2,T^*)$.

Thus, taking $(\rho,u,\theta)(s)$ as the initial data,
we obtain from Lemma~\ref{lct} a unique strong
solution on $[s,s+T_0]$ with $T_0>0$ independent of $s$.
Choosing $s$ such that $s+T_0>T^*$ and using the local
uniqueness, we can extend the strong solution beyond $T^*$,
a contradiction. This completes the proof of
Proposition~\ref{ex:compatible}.
\end{proof}

\noindent\textbf{Proof of Theorem~\ref{th:global}.}
Let $(\rho_0,u_0,\theta_0)$ be the initial data satisfying
\eqref{v4:data}.
By Galilean invariance, we may assume that $\bar u=0$.

By Lemma~\ref{lem:solenoidal} and a density argument, there exist
$u_{0j}\in C_c^\infty(\mathbb R^2;\mathbb R^2)$ and
$0\leq\theta_{0j}\in C_c^\infty(\mathbb R^2)$ such that
\begin{equation*}
\lim_{j \to \infty} \left( \|\nabla(u_{0j}-u_0)\|_{L^2}
 +\|\sqrt{\rho_0}(u_{0j}-u_0,\theta_{0j}-\theta_0)\|_{L^2} \right) = 0.
\end{equation*}
Choose $\varepsilon_j\to0^+$ such that
$\varepsilon_j\|(u_{0j},\theta_{0j})\|_{L^\infty}^2\to0$
and set
\begin{equation*}
 \rho_{0j}=\frac{\rho_0+\varepsilon_j M\pi^{-1}
 \mathrm e^{-|x|^2}}{1+\varepsilon_j}.
\end{equation*}
Clearly,
\begin{equation*}
 \rho_{0j}>0,\quad \int\rho_{0j}\,dx=M,\quad
 \int x\rho_{0j}\,dx=0.
\end{equation*}
Replacing $u_{0j}$ by
$u_{0j}-\langle u_{0j}\rangle_{\rho_{0j}}$, we have
$\int\rho_{0j}u_{0j}\,dx=0$ and
\begin{equation}\label{ex:init}
\begin{aligned}
\|\bar x^{a_0}(\rho_{0j}-\rho_0)\|_{L^1\cap H^1\cap W^{1,q}}
 +\|\nabla(u_{0j}-u_0)\|_{L^2}
+\|\sqrt{\rho_{0j}}(u_{0j},\theta_{0j})
 -\sqrt{\rho_0}(u_0,\theta_0)\|_{L^2}\longrightarrow0.
\end{aligned}
\end{equation}
Since $\rho_{0j}>0$ and $\nabla u_{0j}$ and $\theta_{0j}$
have compact support, \eqref{lctcomp} holds for some
$g_j\in L^2$.
Moreover, by \eqref{ex:init}, we have
\begin{equation*}
 \theta_{\infty,j}\longrightarrow\theta_\infty>0,\quad
 L_{\rho,j}\longrightarrow L_\rho.
\end{equation*}
Thus, $\nu_1$ can be chosen independently of all sufficiently
large $j$. By Proposition~\ref{ex:compatible}, for
$\nu\geq\nu_1$, there exists a global strong solution
$(\rho_j,u_j,\theta_j)$ satisfying the estimates in
Section~\ref{sec:vacuum-four} uniformly in $j$.
Passing to the limit as $j \rightarrow \infty$ and applying standard compactness arguments (see \cite{HuangLi2018}), we conclude that the problem (\ref{fns})--(\ref{v4:far}) has a global strong solution $(\n,u,\theta)$ satisfying (\ref{v4:spaces}).
The uniqueness of the strong solution $(\n,u,\theta)$ satisfying (\ref{v4:spaces}) can be obtained follows from arguments analogous to those in \cite{ChoKim2006,LZ}.

Next, we prove \eqref{main:far-velocity} and
\eqref{main:far-theta}. We use the notation in
\eqref{tr:definitions} and \eqref{tr:velocity}.
Noticing that
\begin{equation*}
 (\mathbb S-PI)u
 =\mu\nabla|u|^2
 +\mu\big(\nabla u-(\nabla u)^{\mathsf T}\big)u
 +(G-2\mu\div u)u,
\end{equation*}
we deduce from the total energy equation
\begin{equation*}
 \rho\dot e=\Delta\theta+\div((\mathbb S-PI)u)
\end{equation*}
that
\begin{equation}\label{far:total}
 \Delta(\theta+\mu|u|^2)
 =\div\left(\frac{2\mu R\theta_\infty}{\nu}\rho u+\mathbf H\right),
\end{equation}
where
\begin{equation*}
 \mathbf H=\mathcal B[\rho\dot e]
 +(2\mu\div\widetilde u-G)u
 -\mu\big(\nabla u-(\nabla u)^{\mathsf T}\big)u.
\end{equation*}

Since $\int\rho\dot e\,dx=0$ and
$\dot e=\dot\theta+u\cdot\dot u$, it follows from
Lemma~\ref{pre:newton}(i), \eqref{v4:lim-strong-reg},
\eqref{eq:flux-low} and \eqref{v4:velocity-basic} that,
for any $0<\delta<T$ and a.e. $t\in[\delta,T]$,
\begin{equation*}
 \|(\nabla u,\rho u,\mathbf H)\|_{L^{4/3}\cap L^4}
 +\|u\|_{L^\infty}\leq C(\delta,T,\nu).
\end{equation*}
Thus, by \eqref{far:total} and the standard elliptic estimates,
\begin{equation*}
 \|(\nabla u,\nabla\theta)\|_{L^{4/3}\cap L^4}
 \leq C(\delta,T,\nu),
\end{equation*}
which holds for every $t\in[\delta,T]$ by weak compactness and
the continuity of $(\nabla u,\nabla\theta)$ in $L^2$.

Applying Lemma~\ref{pre:newton}(ii) with $j=4/3$ to $f=u^1,u^2,\theta$, we obtain
\begin{equation*}
 f-f_{\text{far}}\in L^4\cap C_0(\mathbb R^2),\quad
 M f_{\text{far}}=\int\rho f\,dx
 +\int\mathcal B[\rho]\cdot\nabla f\,dx.
\end{equation*}
This, together with \eqref{v4:basic}, gives
\eqref{main:far-velocity} and \eqref{main:far-theta}.
Moreover, as in the proof of Lemma~\ref{lem:theta-positive},
$(u,\theta)\in C([\delta,T];L^\infty)$ by \eqref{eq:split}.
In particular, $u_{\text{far}}$, $\theta_{\text{far}}$ and
$K=M(\theta_\infty-m)$ are continuous for $t>0$.

Finally, we prove
\eqref{main:rho-decay-1}--\eqref{main:uniform-decay-4}.
By \eqref{lt:rho}, \eqref{tr:scale}, and
Fatou's lemma, we obtain \eqref{main:rho-decay-1} and
\eqref{main:rho-decay-2}.
Since $\theta_{\infty,j}\to\theta_\infty$ and
\begin{equation*}
 \|\mathcal B[\rho_j-\rho]\|_{L^\infty}
 +\|\nabla\mathcal B[\rho_j-\rho]\|_{L^2}
 \leq C\|\rho_j-\rho\|_{L^1\cap L^\infty}\longrightarrow0,
\end{equation*}
passing to the limit in \eqref{tr:rates-1}--\eqref{tr:rates-3}
gives \eqref{main:uniform-decay-1}--\eqref{main:uniform-decay-3},
where we have used
\begin{equation*}
 |u_{\text{far}}(t)|
 =\lim_{|x|\to\infty}|\widetilde u(t,x)|
 \leq\|\widetilde u(t)\|_{L^\infty}
\end{equation*}
due to $\mathcal B[\rho(t)]\in C_0(\mathbb R^2)$.
The lower bound for $\theta$ follows immediately from
\eqref{main:uniform-decay-2} and $\theta_\infty>0$.

It remains to prove \eqref{main:uniform-decay-4}.
Applying \eqref{pre:far-mean} to \eqref{far:total} and using
\eqref{v4:basic} and the definition of $\widetilde u$, we obtain
\begin{equation}\label{far:identity}
\begin{aligned}
 &M(\theta_{\text{far}}-\theta_\infty)+\mu M|u_{\text{far}}|^2\\
 &\quad=(2\mu-1)K+2\mu\int\rho(u-\widetilde u)\cdot u\,dx
 +\int\mathcal B[\rho]\cdot\mathbf H\,dx\\
 &\quad=(6\mu-1)K-2\mu\int\rho u\cdot\widetilde u\,dx
 +\int\mathcal B[\rho]\cdot\mathbf H\,dx.
\end{aligned}
\end{equation}

On the other hand, by \eqref{lt:rho}, \eqref{tr:scale} and
the Hardy--Littlewood--Sobolev inequality, we have
\begin{equation*}
 \|\mathcal B[\rho]\|_{L^4}
 \leq C\|\rho\|_{L^{4/3}}\leq C\ell^{-1/2},\quad
 \int|x|\rho\,dx\leq C\ell.
\end{equation*}
Moreover, passing to the limit in \eqref{tr:mid} and
\eqref{tr:thermal-tail} by weak$^*$ compactness, we have,
for a.e. $t\geq1$,
\begin{equation*}
 \|\sqrt\rho\dot u\|_{L^2}\leq C(e^{-ct}+h^2/\ell),\quad
 \|\sqrt\rho\dot\theta\|_{L^2}\leq C(e^{-ct}+h^3/\ell).
\end{equation*}
Noticing that $\nu\div\widetilde u=G+R\rho(\theta-\theta_\infty)$,
we deduce from Lemma~\ref{pre:newton}(i), \eqref{eq:flux-low}
and \eqref{main:uniform-decay-1}--\eqref{main:uniform-decay-2}
that
\begin{equation*}
\begin{aligned}
 \left|\int\mathcal B[\rho]\cdot\mathbf H\,dx\right|
 &\leq C\ell^{-1/2}\|\mathbf H\|_{L^{4/3}}\\
 &\leq C\|\sqrt\rho\dot\theta\|_{L^2}
 +C\|u\|_{L^\infty}\left(\|\sqrt\rho\dot u\|_{L^2}
 +h\|\theta-\theta_\infty\|_{L^\infty}\right)\\
 &\leq C(e^{-ct}+h^3/\ell+h^4)
 \leq C(e^{-ct}+h^3/\ell),
\end{aligned}
\end{equation*}
where we have used $h\ell=1/\nu$.
Substituting this into \eqref{far:identity} and using
\eqref{main:uniform-decay-1} and \eqref{main:uniform-decay-3},
we arrive at
\begin{equation*}
\begin{aligned}
 &\left|M(\theta_{\text{far}}-\theta_\infty)-(6\mu-1)K\right|\\
 &\quad\leq C|u_{\text{far}}|^2
 +C\|u\|_{L^\infty}\|\widetilde u\|_{L^\infty}
 +C(e^{-ct}+h^3/\ell)\\
 &\quad\leq Ce^{-ct}+\frac{C}{\nu(\nu+t)^2}
\end{aligned}
\end{equation*}
for a.e. $t\geq1$ and hence for all $t\geq1$ by continuity.
This proves \eqref{main:uniform-decay-4} and completes the proof of Theorem~\ref{th:global}.\hfill$\square$

\subsection{Proof of Theorem~\ref{th:incompressible}}
\label{sec:v4-limit}

By Galilean invariance, we may assume that $\bar u=0$.
Let $I=[\delta,T]$ with $0<\delta<T$ and fix
$1<\sigma<\min\{a_0,2\}$.
By Lemma~\ref{v4:limit-low}, we immediately have
\eqref{v4:limit-div}.

By $(\ref{fns})_1$ and \eqref{v4:lim-mass}, $\rho_t^\nu$ is
bounded in $L^\infty(0,T;H^{-1})$. Moreover, taking $s=\delta/2$
in \eqref{v4:lim-strong-reg} and using \eqref{v4:lim-anchor}
and \eqref{v4:velocity-basic}, we see that $(u_t^\nu,\theta_t^\nu)$
is bounded in $L^2(I;L^2(B_L))$ for any $L>0$.
Since $\omega_t^\nu=\curl u_t^\nu$, it follows from
\eqref{v4:lim-Gomega} and a diagonal
argument that, up to a subsequence independent of $\delta$, $T$
and $L$,
\begin{equation}\label{v4:local-strong}
\begin{aligned}
 \rho^\nu&\to\rho &&\text{in }C([0,T];L^2_{\rm w}),\\
 u^\nu&\rightharpoonup u &&\text{in }L^2(0,T;H^1(B_L)),\\
 u^\nu&\to u &&\text{in }C(I;L^2(B_L)),\\
 \theta^\nu&\to\theta &&\text{in }C(I;H^1(B_L)),\\
 \omega^\nu&\to\curl u &&\text{in }C(I;L^2),\\
 G^\nu&\overset{*}{\rightharpoonup}-\pi
 &&\text{in }L^\infty(I;H^1).
\end{aligned}
\end{equation}
Here $L^2_{\rm w}$ denotes $L^2$ endowed with its weak topology,
and for the convergence of $\omega^\nu$ we have used
$\sup_{t\in I}\int_{|x|>L}|\omega^\nu|^2dx
\leq C(\delta,T)L^{-\sigma/5}$ by \eqref{v4:lim-Gomega}.

Passing to the limit in $(\ref{fns})_1$ and using
\eqref{v4:limit-div}, we have
\begin{equation*}
 \rho_t+\div(\rho u)=0,\quad \div u=0,\quad \rho(0)=\rho_0.
\end{equation*}
Since $\rho^2u\in L^1(0,T;L^1)$ by \eqref{v4:lim-mass},
extending $(\rho,u)$ by $(\rho(s),0)$ to $t<s$ and applying
the renormalization property~\cite{L1}, we obtain, for each $s\geq0$,
$$\|\rho(t)\|_{L^2}=\|\rho(s)\|_{L^2}, \quad \text{ for a.e. } t>s.$$
Hence, by weak continuity, $\rho\in C([0,T];L^2)$ with
$\|\rho(t)\|_{L^2}=\|\rho_0\|_{L^2}$ for all $t\geq0$.
On the other hand, by $(\ref{fns})_1$ and \eqref{v4:limit-div},
\begin{equation*}
 \sup_{0\leq t\leq T}
 \left|\|\rho^\nu(t)\|_{L^2}^2-\|\rho_0\|_{L^2}^2\right|
 \leq\int_0^T\|\rho^\nu\|_{L^4}^2\|\div u^\nu\|_{L^2}dt
 \leq C(T)\nu^{-1/2}.
\end{equation*}
Hence, for any $t_\nu\to t$ in $[0,T]$,
$\rho^\nu(t_\nu)\rightharpoonup\rho(t)$ in $L^2$ with convergence
of the norms. Thus $\rho^\nu\to\rho$ in $C([0,T];L^2)$.
Using the moment bound in \eqref{v4:lim-mass} to control the
$L^1$ tails and interpolating, we obtain
\begin{equation}\label{v4:lim-density}
 \rho^\nu\to\rho\quad\text{in }C([0,T];L^j),\quad 1\leq j<\infty.
\end{equation}

Moreover, by \eqref{v4:limit-div}, \eqref{v4:local-strong}, and \eqref{v4:lim-density}, we have
\begin{equation}\label{v4:lim-mass-velocity}
 \nabla u^\nu\to\nabla u,\quad
 \sqrt{\rho^\nu}u^\nu\to\sqrt\rho u
 \quad\text{in }C(I;L^2),
\end{equation}
where for the second convergence we have used
$\sup_{t\in I}\int_{|x|>L}\rho^\nu|u^\nu|^2dx
\leq C(\delta,T)L^{-\sigma}$.

Since $\nu=2\mu+\lambda$, we have, by \eqref{v4:limit-div},
\eqref{v4:local-strong} and \eqref{v4:lim-mass-velocity},
\begin{equation}\label{v4:lim-heat-strong}
\begin{aligned}
 Q^\nu-P^\nu\div u^\nu
=2\mu|D(u^\nu)|^2+(G^\nu-2\mu\div u^\nu)\div u^\nu
\to 2\mu|D(u)|^2\quad\text{in }L^1(I;L^1).
\end{aligned}
\end{equation}
Thus, passing to the limit in $(\ref{fns})_2$ and $(\ref{fns})_3$
in conservative form and using $\Delta u=\nabla^\perp\curl u$,
we obtain
\begin{equation}\label{v4:lim-system-proof}
\begin{cases}
 (\rho u)_t+\div(\rho u\otimes u)+\nabla\pi=\mu\Delta u,\\
 (\rho\theta)_t+\div(\rho\theta u)-\Delta\theta=2\mu|D(u)|^2
\end{cases}
\end{equation}
in the sense of distributions on $\mathbb R^2\times(0,\infty)$.
Thus, $(\rho,u,\theta,\pi)$ satisfies (\ref{main:slow}).

We now assume that $\div u_0=0$.
From Lemma~\ref{v4:limit-low}, we can conclude that $(\n,u,\theta)$ satisfies (\ref{v4:limit-reg-strong}).
Thus, \cite[Theorem~1.1]{LSZ} implies that $(\rho,u)$ is unique.

It remains to prove the uniqueness of the temperature.
Let $\theta_1$ and $\theta_2$ be two solutions of
$(\ref{v4:lim-system-proof})_2$ in the class of
Theorem~\ref{th:incompressible} with the same initial data.
Set $h=\theta_1-\theta_2$. Then
\begin{equation*}
 (\rho h)_t=\div(\nabla h-\rho uh),\quad
 \rho(t)h(t)\to0\quad\text{in }\mathcal D'(\mathbb R^2)
 \quad\text{as }t\to0^+.
\end{equation*}
Since $u\in L^2(0,T;L^\infty)$, we have
\begin{equation*}
 \int_0^T\|\rho uh\|_{L^2}^2dt
 \leq C\sup_{0<t\leq T}\|\sqrt\rho h\|_{L^2}^2
 \int_0^T\|u\|_{L^\infty}^2dt<\infty.
\end{equation*}
Thus, setting
\begin{equation*}
 F(t)=\int_0^t(\nabla h-\rho uh)\,ds,
\end{equation*}
we obtain by integration in time that
\begin{equation*}
 F\in H^1(0,T;L^2),\quad
 \div F=\rho h,\quad F(0)=0.
\end{equation*}
Approximating $h(t)$ as in Lemma~\ref{lem:solenoidal}
and integrating by parts, we have
\begin{equation*}
\begin{aligned}
 \frac12\frac{d}{dt}\|F\|_{L^2}^2
 &=\int F\cdot(\nabla h-\rho uh)\,dx\\
 &=-\|\sqrt\rho h\|_{L^2}^2-\int\rho hu\cdot F\,dx\\
 &\leq-\frac12\|\sqrt\rho h\|_{L^2}^2
 +C\|u\|_{L^\infty}^2\|F\|_{L^2}^2.
\end{aligned}
\end{equation*}
It follows from Gronwall's inequality that $F=0$ and
$\sqrt\rho h=0$, which together with the definition of $F$
gives $\nabla h=0$. Since $M>0$, we conclude that
$\theta_1=\theta_2$.

Thus, by the uniqueness of the limiting solution, the whole
family converges.
This completes the proof of Theorem~\ref{th:incompressible}.
\hfill$\square$

\subsection{Proof of Theorem~\ref{expa:incompressible}}
\label{sec:expanded-limit}

By Galilean invariance, we may assume that $\bar u=0$.
Throughout the proof, we fix $\sigma=(1+\min\{a_0,2\})/2$.
It follows from \eqref{v4:lim-mass}, \eqref{lt:rho},
\eqref{tr:scale}, and Fatou's lemma that
\begin{equation}\label{match:bounds}
 \sup_{t\geq0}\left(\|\rho(t)\|_{L^\infty}
 +\int\rho(t)\langle x\rangle^\sigma dx\right)\leq C.
\end{equation}

First, by Theorem~\ref{th:incompressible}, letting $\nu\to\infty$
in \eqref{tr:rates-1} and \eqref{tr:rates-2} with $j=2$
and using lower semicontinuity, we obtain \eqref{tr:limit}.

Next, for any $0<\delta<T<\infty$ and $L>0$, it follows from
\eqref{v4:lim-anchor} and \eqref{v4:lim-strong-reg} with
$s=\delta/2$ that $(\dot u^\nu,\dot\theta^\nu)$ is bounded in
$L^2(\delta,T;H^1(B_L))$. Thus, by \eqref{v4:local-strong},
\eqref{v4:lim-density} and \eqref{v4:lim-mass-velocity}, we have,
up to a subsequence,
\begin{equation}\label{inc:acc-conv}
\begin{aligned}
 \nabla\dot u^\nu&\rightharpoonup\nabla\dot u
 &&\text{in }L^2(\delta,T;L^2),\\
 \sqrt{\rho^\nu}(\dot u^\nu,\dot\theta^\nu)
 &\overset{*}{\rightharpoonup}\sqrt\rho(\dot u,\dot\theta)
 &&\text{in }L^\infty(\delta,T;L^2).
\end{aligned}
\end{equation}
Consequently, letting $\nu\to\infty$ in \eqref{tr:mid} and
\eqref{tr:thermal-tail}, we obtain \eqref{inc:theta-dot}.

It remains to prove \eqref{expa:inc-mass}.
By \eqref{v4:lim-diss}, \eqref{v4:lim-Wt} and
\eqref{inc:acc-conv}, we have
\begin{equation*}
 \int_0^1\left(\|\nabla u\|_{L^2}^2
 +t\|\sqrt\rho\dot u\|_{L^2}^2\right)dt\leq C.
\end{equation*}
On the other hand, applying the standard Stokes estimates to
\begin{equation*}
 -\mu\Delta u+\nabla\pi=-\rho\dot u,\quad \div u=0,
\end{equation*}
we obtain
\begin{equation*}
 \|\nabla^2u\|_{L^2}+\|\nabla\pi\|_{L^2}
 \leq C\|\rho\dot u\|_{L^2}
 \leq C\|\sqrt\rho\dot u\|_{L^2}.
\end{equation*}
This, together with \eqref{tr:limit} and \eqref{inc:theta-dot},
yields, for some positive constants $c_0$ and $C_0$,
\begin{equation}\label{inc:grad-moment}
 \int_0^\infty e^{c_0t}\left(\|\nabla u\|_{L^2}^2
 +t\|\nabla^2u\|_{L^2}^2\right)dt\leq C_0.
\end{equation}
Moreover, by \eqref{mass-abstract}, \eqref{match:bounds}
and the Stokes estimates,
\begin{equation*}
 \|\nabla^2u\|_{L^4}
 \leq C\|\rho\dot u\|_{L^4}
 \leq C\left(\|\sqrt\rho\dot u\|_{L^2}
 +\|\nabla\dot u\|_{L^2}\right).
\end{equation*}
It follows from \eqref{inc:acc-conv} and the Sobolev inequality
that $\nabla u\in L^1(\delta,T;L^\infty)$ for any $0<\delta<T$.

Let $X(s;t,x)$ be the flow of $u$ satisfying
\begin{equation*}
 \frac{d}{ds}X(s;t,x)=u(s,X(s;t,x)),\quad X(t;t,x)=x.
\end{equation*}
Since $\div u=0$, we have, for $0<s\leq t$,
\begin{equation}\label{inc:flow}
 \det\nabla_xX(s;t,x)=1,\quad
 \rho(t,x)=\rho(s,X(s;t,x)).
\end{equation}

We first estimate the distance between two particle paths.
For any $0\leq a<b<\infty$, set
\begin{equation*}
 \mathcal E(a,b)=\int_a^b e^{c_0s}
 \left(\|\nabla u\|_{L^2}^2+s\|\nabla^2u\|_{L^2}^2\right)ds.
\end{equation*}
Recall that, by the Hausdorff--Young and H\"older inequalities,
for any $4\leq p<\infty$,
\begin{equation*}
 \|f\|_{L^p}
 \leq C\|\langle\xi\rangle^{-1}\|_{L^{\frac{2p}{p-2}}}
 \|f\|_{H^1}
 \leq C\sqrt p\,\|f\|_{H^1}.
\end{equation*}
Applying the above inequality to $\nabla u(s,\sqrt s\,\cdot)$,
we obtain
\begin{equation*}
 \|\nabla u\|_{L^p}
 \leq C\sqrt p\,s^{-\frac12+\frac1p}
 \left(\|\nabla u\|_{L^2}
 +\sqrt s\|\nabla^2u\|_{L^2}\right).
\end{equation*}
Thus, by H\"older's inequality,
\begin{equation}\label{inc:grad-p}
\begin{aligned}
 \frac1p\int_a^b\|\nabla u\|_{L^p}ds
 &\leq\frac C{\sqrt p}\mathcal E(a,b)^{1/2}
 \left(\int_0^\infty e^{-c_0s}s^{-1+\frac2p}ds\right)^{1/2}\\
 &\leq\frac C{\sqrt p}\mathcal E(a,b)^{1/2}
 \left(\frac p2+C\right)^{1/2}\\
 &\leq C\mathcal E(a,b)^{1/2},
\end{aligned}
\end{equation}
where $C$ is independent of $a$, $b$ and $p$.

For any $\tau\geq t\geq1$ and $x\in\mathbb R^2$, set
\begin{equation*}
 d(s)=|X(s;\tau,x)-X(s;t,x)|,\quad 0<s\leq t.
\end{equation*}
By \eqref{tr:limit},
\begin{equation}\label{inc:dist-end}
 d(t)\leq\int_t^\tau\|u(s)\|_{L^\infty}ds
 \leq Ce^{-ct}.
\end{equation}
We may assume that $d(t)>0$, since otherwise $d(s)=0$ for
all $0<s\leq t$ by the uniqueness of particle paths.
Noticing that, for $r=|x-y|>0$ and $p\geq4$,
\begin{equation*}
\begin{aligned}
 |u(s,x)-u(s,y)|
 &\leq Cr^{1/2}\|\nabla u(s)\|_{L^4(B_{2r}(x))}\\
 &\leq Cr^{1-\frac2p}\|\nabla u(s)\|_{L^p}
\end{aligned}
\end{equation*}
by Morrey's and H\"older's inequalities, we have
\begin{equation*}
 \left|\frac{d}{ds}d(s)^{\frac2p}\right|
 \leq\frac Cp\|\nabla u(s)\|_{L^p}.
\end{equation*}
Integrating the above inequality over $(a,b)\subset(0,t)$
and using \eqref{inc:grad-p}, we obtain
\begin{equation}\label{inc:dist-local}
 d(a)^{\frac2p}
 \leq d(b)^{\frac2p}+C_1\mathcal E(a,b)^{1/2},
\end{equation}
where $C_1$ is independent of $a$, $b$, $p$, $t$ and $\tau$.

Choose a positive integer $N$ sufficiently large such that
\begin{equation*}
 C_1\left(\frac{C_0}{N}\right)^{1/2}
 \leq e^{-1}-e^{-2}.
\end{equation*}
For any $0<s<t$, by \eqref{inc:grad-moment}, we may choose
\begin{equation*}
 s=t_0<t_1<\cdots<t_N=t,\quad
 \mathcal E(t_{i-1},t_i)\leq\frac{C_0}{N},
 \quad 1\leq i\leq N.
\end{equation*}
Whenever $d(t_i)\leq e^{-4}$, taking $p=-\log d(t_i)\geq4$
in \eqref{inc:dist-local} gives
\begin{equation*}
 d(t_{i-1})^{\frac2p}
 \leq e^{-2}+C_1\left(\frac{C_0}{N}\right)^{1/2}
 \leq e^{-1},
\end{equation*}
which yields
\begin{equation*}
 d(t_{i-1})\leq e^{-p/2}=d(t_i)^{1/2}.
\end{equation*}
By \eqref{inc:dist-end}, we have $d(t)\leq e^{-4\cdot2^N}$
for all sufficiently large $t$. Thus, iterating the above
inequality, we obtain
\begin{equation}\label{inc:dist}
 d(s)\leq d(t)^{2^{-N}}\leq Ce^{-ct},
 \quad 0<s\leq t\leq\tau.
\end{equation}
Here we have decreased $c$ if necessary and used the fact that
$N$ depends only on the initial data and the fixed physical
parameters.

Finally, since $\rho_0\in W^{1,q}$ with $q>2$, it follows from
\eqref{inc:flow}, \eqref{inc:dist} and Morrey's inequality that,
for all sufficiently large $t$,
\begin{equation*}
\begin{aligned}
 |\rho(\tau,x)-\rho(t,x)|
 &\leq|(\rho(s)-\rho_0)(X(s;\tau,x))|\\
 &\quad+|(\rho(s)-\rho_0)(X(s;t,x))|\\
 &\quad+C|X(s;\tau,x)-X(s;t,x)|^{1-\frac2q}\\
 &\leq|(\rho(s)-\rho_0)(X(s;\tau,x))|\\
 &\quad+|(\rho(s)-\rho_0)(X(s;t,x))|+Ce^{-ct}.
\end{aligned}
\end{equation*}
Hence, by \eqref{inc:flow},
\begin{equation*}
 \left\|(|\rho(\tau)-\rho(t)|-Ce^{-ct})_+\right\|_{L^2}
 \leq2\|\rho(s)-\rho_0\|_{L^2}.
\end{equation*}
Letting $s\to0^+$ and using $\rho\in C([0,T];L^2)$,
we obtain
\begin{equation*}
 \|\rho(\tau)-\rho(t)\|_{L^\infty}\leq Ce^{-ct}.
\end{equation*}
Moreover, by \eqref{match:bounds}, for any $L\geq1$,
\begin{equation*}
\begin{aligned}
 \|\rho(\tau)-\rho(t)\|_{L^1}
 &\leq CL^2\|\rho(\tau)-\rho(t)\|_{L^\infty}
 +L^{-\sigma}\int(\rho(\tau)+\rho(t))\langle x\rangle^\sigma dx\\
 &\leq CL^2e^{-ct}+CL^{-\sigma}.
\end{aligned}
\end{equation*}
Taking $L=e^{ct/(2+\sigma)}$ and decreasing $c$ if necessary,
we arrive at
\begin{equation*}
 \|\rho(\tau)-\rho(t)\|_{L^1}
 +\|\rho(\tau)-\rho(t)\|_{L^\infty}\leq Ce^{-ct},
 \quad \tau\geq t\geq1.
\end{equation*}
Consequently, there exists a nonnegative function
$\rho_\infty\in L^1\cap L^\infty$ with $\int\rho_\infty\,dx=M$
such that
\begin{equation*}
 \|\rho(t)-\rho_\infty\|_{L^1}
 +\|\rho(t)-\rho_\infty\|_{L^\infty}\leq Ce^{-ct}.
\end{equation*}
This gives \eqref{expa:inc-mass} by interpolation.
Returning to the original coordinates completes the proof of
Theorem~\ref{expa:incompressible}.\hfill$\square$

\section*{Statements of AI assistance}

The mathematical ideas and arguments presented in this paper were developed through discussions between the authors and ChatGPT (OpenAI), with the authors directing the research and critically evaluating the arguments.
ChatGPT also assisted in drafting and revising the manuscript, performing mathematical calculations, editing the language, and searching the literature.
The authors take full responsibility for all mathematical arguments and the final content of this paper.


\begin {thebibliography} {99}








\bibitem{BKM} J.~T. Beale, T. Kato and A.~J. Majda,
Remarks on the breakdown of smooth solutions for the $3$-D Euler equations,
Comm. Math. Phys. {\bf 94} (1984), no.~1, 61--66.



\bibitem{BreschDesjardins2007}
D. Bresch, B. Desjardins,
On the existence of global weak solutions to the Navier--Stokes equations for viscous compressible and heat conducting fluids,
J. Math. Pures Appl. (9) 87 (2007), pp.~57--90.











\bibitem{ChoKim2006}
Y. G. Cho, H. S. Kim,
Existence results for viscous polytropic fluids with vacuum,
J. Differential Equations 228 (2006), pp.~377--411.



\bibitem{CZ} Z.~M. Chen and X. Zhai,
Global large solutions and incompressible limit for the compressible Navier-Stokes equations,
J. Math. Fluid Mech. {\bf 21} (2019), no.~2, Paper No. 26, 23 pp.



\bibitem{CLMS} R.~R. Coifman, Lions, P. L, Meyer, Y, Semmes, S.,
Compensated compactness and Hardy spaces,
J. Math. Pures Appl. (9) {\bf 72} (1993), no.~3, 247--286.







\bibitem{DM3} R. Danchin and P.~B. Mucha,
Compressible Navier-Stokes system: large solutions and incompressible limit,
Adv. Math. {\bf 320} (2017), 904--925.







\bibitem{DM4} R. Danchin and P.~B. Mucha,
From compressible to incompressible inhomogeneous flows in the case of large data, Tunis. J. Math. {\bf 1} (2019), no.~1, 127--149.


\bibitem{DM} R. Danchin and P.~B. Mucha,
Compressible Navier-Stokes equations with ripped density,
Comm. Pure Appl. Math. {\bf 76} (2023), no.~11, 3437--3492.


\bibitem{DW} R. Danchin and S. Wang,
Exponential decay for inhomogeneous viscous flows on the torus, Z. Angew. Math. Phys. {\bf 75} (2024), no.~2, Paper No. 62, 33 pp.










\bibitem{FLW} X. Fan, B. L\"u and X. Wang,
Hardy Space and Exponential Decay of Inhomogeneous Navier-Stokes System in the 2D Global domain, arXiv:2610.04884.




\bibitem{FSW} X. Fan, X. Song and X. Wang,
The global well-posedness and large time behavior of two-dimensional full compressible Navier--Stokes systems with the far-field vacuum,
arXiv:2611.36125.










\bibitem{Feireisl2004}
E. Feireisl,
On the motion of a viscous, compressible, and heat conducting fluid,
Indiana Univ. Math. J. 53 (2004), pp.~1707--1740.









\bibitem{H4} D. Hoff,
Global existence for 1D, compressible, isentropic Navier-Stokes equations with large initial data,
Trans. Amer. Math. Soc. {\bf 303} (1987), no.~1, 169--181.







\bibitem{Hoff1997}
D. Hoff,
Discontinuous solutions of the Navier--Stokes equations for multidimensional flows of heat-conducting fluids,
Arch. Ration. Mech. Anal. 139 (1997), pp.~303--354.







\bibitem{HuangLi2018} X. Huang and J. Li,
Global classical and weak solutions to the three-dimensional full compressible Navier-Stokes system with vacuum and large oscillations,
Arch. Ration. Mech. Anal. {\bf 227} (2018), no.~3, 995--1059.






\bibitem{KS}
A. V. Kazhikhov, V. V. Shelukhin,
Unique global solution with respect to time of initial-boundary value problems for one-dimensional equations of a viscous gas,
J. Appl. Math. Mech. 41 (1977), pp.~273--282.

\bibitem{K} T. Kato,
Remarks on the Euler and Navier-Stokes equations in ${\bf R}^2$,
Proc. Sympos. Pure Math., {\bf 45}, (1986),1--7.



\bibitem{LXZthermal} S. Lai, H. Xu and J.~W. Zhang,
Well-posedness and exponential decay for the Navier-Stokes equations of viscous compressible heat-conductive fluids with vacuum,
Math. Models Methods Appl. Sci. {\bf 32} (2022), no.~9, 1725--1784.






\bibitem{LL} Q. Lei and W. Liang,
Global existence and incompressible limit for the two-dimensional compressible Navier-Stokes equations in a half-space with large initial data and vacuum, J. Differential Equations {\bf 491} (2027), Paper No. 114971.



\bibitem{LSbulk} Q. Lei and X. Song,
Global Existence and Incompressible Limit of Strong Solutions for Two-Dimensional Full Compressible Navier-Stokes Equations with Large Bulk Viscosity and Large Initial Data, arXiv:2612.35437.



\bibitem{LeXi1} Q. Lei and C. Xiong,
Global Existence and Incompressible Limit for Compressible Navier-Stokes Equations with Large Bulk Viscosity Coefficient and Large Initial Data, arXiv:2507.01432.



\bibitem{LeXi2} Q. Lei and C. Xiong,
Global Existence and Incompressible Limit for Compressible Navier-Stokes Equations in Bounded Domains with Large Bulk Viscosity Coefficient and Large Initial Data, arXiv:2507.02462.



\bibitem{LeXi3} Q. Lei and C. Xiong,
Global Existence and Incompressible Limit of the Cauchy Problem for 2D Compressible Navier-Stokes Equations with Large Bulk Viscosity and Large Initial Data, arXiv:2507.02497.



\bibitem{LS} H. Li and Z.~Y. Shang,
Global strong solution to the two-dimensional full compressible Navier-Stokes equations with large viscosity,
J. Math. Fluid Mech. {\bf 24} (2022), no.~1, Paper No. 7, 29 pp.



\bibitem{LiLiLu2025}
J. X. Li, J. Li, B. Q. L\"u,
Global classical solutions to the full compressible Navier--Stokes system in 3D exterior domains,
SIAM J. Math. Anal. 57 (2025), pp.~5854--5905.



\bibitem{Li2020}
J. K. Li,
Global small solutions of heat conductive compressible Navier--Stokes
equations with vacuum: smallness on scaling invariant quantity,
Arch. Ration. Mech. Anal. 237 (2020), pp.~899--919.



\bibitem{LZ}
J. Li and Y. Zheng,
Local existence and uniqueness of heat conductive compressible Navier-Stokes equations in the presence of vacuum without initial compatibility conditions,
J. Math. Fluid Mech. {\bf 25} (2023), no.~1, Paper No. 14, 42 pp.






\bibitem{LLW} J. Li, B. L\"u{} and X. Wang,
Global Existence of Classical Solutions to Full Compressible Navier-Stokes System with Large Oscillations and Vacuum in 3D Bounded Domains, arXiv:2207.00441.



\bibitem{LZ2} X. Liao and S.~M. Zodji,
Global-in-time well-posedness of the compressible Navier-Stokes equations with striated density,
Rev. Mat. Iberoam. {\bf 41} (2025), no.~6, 2167--2214.



\bibitem{LiuZhang}
S. Liu and J. Zhang,
Global regularity and incompressible limit of 2D compressible
Navier--Stokes equations with large bulk viscosity,
Sci. China Math. (2026).

\bibitem{L1}  P.L. Lions,
Mathematical Topics in Fluid Mechanics. Vol. 1: Incompressible Models,
Oxford University Press, New York, 1996.



\bibitem{LSZ} B. L\"u, X. Shi and X. Zhong,
Global existence and large time asymptotic behavior of strong solutions to the Cauchy problem of 2D density-dependent Navier-Stokes equations with vacuum, Nonlinearity {\bf 31} (2018), no.~6, 2617--2632.



\bibitem{MatsumuraNishida1980}
A. Matsumura, T. Nishida,
The initial value problem for the equations of motion of viscous and
heat-conductive gases,
J. Math. Kyoto Univ. 20 (1980), pp.~67--104.






\bibitem{N} J. Nash,
Le probl\`{e}me de Cauchy pour les \'{e}quations diff\'{e}rentielles d'un fluide g\'{e}n\'{e}ral,
Bull. Soc. Math. France {\bf 90} (1962), 487--497 (French).












\bibitem{S1} D. Serre,
Solutions faibles globales des \'equations de Navier-Stokes pour un fluide compressible,
C. R. Acad. Sci. Paris S\'er. I Math. {\bf 303} (1986), no.~13, 639--642.



\bibitem{S2} D. Serre,
Sur l'\'equation monodimensionnelle d'un fluide visqueux, compressible et conducteur de chaleur,
C. R. Acad. Sci. Paris S\'er. I Math. {\bf 303} (1986), no.~14, 703--706.



\bibitem{S} J. Serrin,
On the uniqueness of compressible fluid motions,
Arch. Rational Mech. Anal. {\bf 3} (1959), 271--288.



\bibitem{ShangZY}
Z.~Y. Shang, Global strong solutions to the two-dimensional full compressible Navier-Stokes equations with vacuum, J. Math. Anal. Appl. {\bf 481} (2020), no.~1, 123459, 27 pp.



\bibitem{ShenXuZhang2025}
L. X. Shen, H. Xu, J. W. Zhang,
Global well-posedness and large-time behavior for the 3D full compressible Navier--Stokes equations with density-dependent viscosity and vacuum,
J. Differential Equations 426 (2025), pp.~466--494.










\bibitem{WWZ} S. Wang, G. Wu, X. Zhong,
Global weak solutions and incompressible limit to the isentropic compressible Navier-Stokes equations in the half-plane with ripped density and large initial data, arXiv:2507.03505.



\bibitem{WX} X. Wang,
On Existence and Blowup Criterion of Strong Solutions to Cauchy Problem of 2D Full Compressible Navier-Stokes System with Vacuum, arXiv:2212.13343.





\bibitem{Wen2025}
H. Y. Wen,
Global wellposedness of compressible Navier--Stokes equations with vacuum
and smallness on scaling invariant quantity in $\mathbb{R}^3$,
Adv. Math. 482 (2025), article 110628.



\bibitem{WenZhu2017}
H. Y. Wen, C. J. Zhu,
Global solutions to the three-dimensional full compressible
Navier--Stokes equations with vacuum at infinity in some classes of large data,
SIAM J. Math. Anal. 49 (2017), pp.~162--221.

















\end {thebibliography}
\end{document}